\documentclass{monograph}

\usepackage[utf8]{inputenc}

\usepackage{amsmath,bm}
 \usepackage{amsfonts}
\usepackage{color}

\usepackage{mathrsfs}
\usepackage{graphicx} 
\usepackage{subcaption}
\usepackage{float}
\usepackage[english]{babel}

\usepackage{tcolorbox}
\usepackage{enumerate}
\usepackage{bm}
\usepackage{url}
\usepackage{algorithm} 
\usepackage{algorithmic} 
\usepackage{mathtools}
\usepackage[mathcal]{euscript}
\usepackage{amssymb}

\DeclareFontFamily{OT1}{pzc}{}
\DeclareFontShape{OT1}{pzc}{m}{it}{<-> s * [1.200] pzcmi7t}{}
\DeclareMathAlphabet{\mathpzc}{OT1}{pzc}{m}{it}

\newcommand{\ba}{\begin{array}}
\newcommand{\ea}{\end{array}}
\newcommand{\BIT}{\begin{itemize}}
\newcommand{\EIT}{\end{itemize}}
\newcommand{\eg}{{e.g.}}

\newcommand{\ts}{\top}

\newcommand{\bfx}{\mathbf{x}}
\newcommand{\bfy}{\mathbf{y}}

\newcommand{\MO}{\mathcal{O}}

\newcommand{\sigm}{\sigma_{\rm m}}
\newcommand{\sigsecm}{\sigma_{\rm 2}}
\newcommand{\mU}{\mathscr{U}}
\newcommand{\Hl}{\overline{\mathcal{H}}}
\newcommand{\ych}{\mathbf{\overline{y}}_{\perp}}
\newcommand{\ypi}{\mathbf{\overline{y}}_{\parallel}}
\newcommand{\ychd}{\mathbf{\dot{\overline{y}}}_{\perp}}
\newcommand{\ypid}{\mathbf{\dot{\overline{y}}}_{\parallel}}
\newcommand{\onb}{\mathbb{I}}
\newcommand{\R}{\mathbb{R}}
\newcommand{\Ss}{\mathbb{S}}

\newcommand{\A}{\mathbf{A}}
\newcommand{\B}{\mathbf{B}}
\newcommand{\CC}{\mathbf{C}}
\newcommand{\X}{\mathbf{X}}

\newcommand{\x}{\mathbf{x}}
\newcommand{\w}{\mathbf{w}}

\newcommand{\y}{\mathbf{y}}

\newcommand{\ee}{\mathbf{e}}

\newcommand{\Hc}{\mathcal{H}}

\newcommand{\J}{\mathbf{J}}
\newcommand{\Q}{\mathbf{Q}}
\newcommand{\I}{\mathbf{I}}
\newcommand{\G}{\mathrm{G}}
\newcommand{\N}{\mathrm{N}}
\newcommand{\Pp}{\mathcal{P}}

\newcommand{\E}{\mathcal{E}}

\newcommand{\V}{\mathrm{V}}

\newcommand{\mubt}{\tilde{\bm \mu}}
\newcommand{\rhob}{{\bm \rho}}
\newcommand{\0}{\mathbf{0}}
\newcommand{\1}{\mathbf{1}}
\newcommand{\LL}{\mathbf{L}}
\newcommand{\Hh}{\mathbf{H}}
\newcommand{\Fb}{\mathbf{F}}

\newcommand{\Lc}{\mathcal{L}}

\newcommand{\Sbb}
{\mathbb{S}}
\newcommand{\Sb}
{\mathbf{S}}
\newcommand{\sbf}{\mathbf{s}}
\newcommand{\rank}{\mathrm{rank}}

\newcommand{\Tb}{\mathbf{T}}
\newcommand{\diag}{\mathrm{diag}}
\newcommand{\col}{\mathrm{col}}
\newcommand{\vvec}{\mathrm{vec}}

\newcommand{\calX}{\mathcal{X}}

\newcommand{\Fl}{\tilde{\mathbf{F}}}
\newcommand{\xl}{\overline{\xb}}
\newcommand{\xhl}{\overline{\xb}_c}
\newcommand{\vl}{\overline{\vb}}

\newcommand{\xch}{\mathbf{\overline{x}}_{\perp}}
\newcommand{\xpi}{\mathbf{\overline{x}}_{\parallel}}
\newcommand{\vch}{\mathbf{\overline{v}}_{\perp}}

\newcommand{\xchc}{\mathbf{\overline{x}}_{\perp}}
\newcommand{\xpic}{\mathbf{\overline{x}}_{\parallel}}
\newcommand{\vchc}{\mathbf{\overline{v}}_{\perp}}
\newcommand{\vpic}{\mathbf{\overline{v}}_{\parallel}}

\newcommand{\BEAN}{\begin{eqnarray*}}
\newcommand{\EEAN}{\end{eqnarray*}}
\newcommand{\BEA}{\begin{eqnarray}}
\newcommand{\EEA}{\end{eqnarray}}
\newcommand{\BEQ}{\begin{equation}}
\newcommand{\EEQ}{\end{equation}}

\usepackage{nicefrac}

\usepackage{color}
\def\mathcolor#1#{\mathcoloraux{#1}}
\newcommand*{\mathcoloraux}[3]{%
  \protect\leavevmode
  \begingroup
    \color#1{#2}#3%
  \endgroup
}

\newcommand{\yl}{\overline{\mathbf{y}}}
\newcommand{\bb}{\mathbf{b}}
\newcommand{\hb}{\mathbf{h}}
\newcommand{\kb}{\mathbf{k}}
\newcommand{\ub}{\mathbf{u}}
\newcommand{\vb}{\mathbf{v}}

\newcommand{\xb}{\mathbf{x}}
\newcommand{\yb}{\mathbf{y}}
\newcommand{\zb}{\mathbf{z}}
\newcommand{\alphab}{\bm{\alpha}}
\newcommand{\betab}{\bm{\beta}}
\newcommand{\etab}{\bm{\eta}}
\newcommand{\deltab}{\bm{\delta}}
\newcommand{\Hb}{\mathbf{H}}
\newcommand{\Kc}{\mathcal{K}}
\newcommand{\Lb}{\mathbf{L}}
\newcommand{\Ib}{\mathbf{I}}
\newcommand{\Ibb}{\mathbb{I}}
\newcommand{\Mb}{\mathbf{M}}
\newcommand{\Omegab}{\mathbf{\Omega}}

\newcommand{\Tc}{\mathcal{T}} 

\newtheorem{assumption}{Assumption}[chapter]

\newenvironment{mybox}[1]{%
\tcolorbox[savedelimiter=mybox,
savelowerto=\jobname_bspsave2.tex,
lowerbox=ignored,
colback=red!5,colframe=red!75!black,fonttitle=\bfseries,title=#1]}%
{\endtcolorbox}

\title{Distributed Flow Computing}

\maintitleauthorlist{
Lei Wang \\
Zhejiang University \\
lei.wangzju@zju.edu.cn
\and
Guodong Shi\\
The University of Sydney \\
guodong.shi@sydney.edu.au
}

\usepackage[backend=bibtex,style=authoryear,dashed=false,natbib=true,giveninits,
            uniquename=false,uniquelist=false,maxcitenames=2]{biblatex}
\usepackage{monograph-biblatex}
\usepackage{mwe}

\author[1]{Wang,Lei}
\author[2]{Shi,Guodong}
\affil[1]{Zhejiang University; lei.wangzju@zju.edu.cn}
\affil[2]{The University of Sydney; guodong.shi@sydney.edu.au}

\begin{document}

\makeabstracttitle

\begin{abstract}
Distributed computing seeks to solve global problems without a central coordinator, for physically decentralized agents holding local and private data over a communication network. This monograph provides an overview of continuous flows as distributed solvers for linear algebraic equations, linear matrix equations, constrained convex optimization, and Nash equilibrium seeking, highlighting the interface between graph theory, control systems, and optimization. 
\end{abstract}

\chapter{Introduction}

\section{Distributed Computing}
Network systems of interconnected agents arise from several important applications such as smart power grids, swarm robotics, autonomous driving and intelligent transportation, and machine learning. Each agent in such systems may represent a renewable power generator,  an autonomous vehicle, or a local data center. The agents possess local decisions and objectives and communicate with each other via wired or wireless communications.  Distributed algorithms seek to compute a system-level solution defined at the network level through coordinated decisions over the communication network. The promise is drastically improved scalability, robustness, and resilience for optimization and computation in large-scale systems.

A network system is typically represented by a graph $\mathrm{G}=(\mathrm{V}, \mathrm{E})$, where $\mathrm{V}=\{1,\dots,n\}$ is a set of nodes representing agents, and $\mathrm{E}$ is a set of links representing agent communications. There are a few foundational computing and optimization problems over $\mathrm{G}$. 

\begin{itemize}
\item {\bf Linear equation. } Each node $i$ holds a local  linear algebraic equation $$
\mathcal{E}_i: \ \mathbf{A}_i^\top \mathbf{x}=\mathbf{b}_i
$$
 where   $\mathbf{x} \in\mathbb{R}^m$ is an unknown decision variable, and $\mathbf{A}_i \in\mathbb{R}^{m}$ and $\mathbf{b}_i\in \mathbb{R}$ are known to node $i$ only. 
The  goal of the network is to compute a solution to the system of  linear   equations $$
\mathcal{E}:  \ \mathbf{A} \mathbf{x} =\mathbf{b}
$$
at each node, with $\mathbf{A}\in\mathbb{R}^{n\times m}$ and $\mathbf{b}\in\mathbb{R}^n$ being the   stack of $\mathbf{A}_i^\top$ and $b_i$ for $i=1,2,...,n$, respectively. 
    \item {\bf Convex optimization.}  Each node $i\in\mathrm{V}$ holds $f_i(\cdot):\mathbb{R}^m \rightarrow \mathbb{R}$ as a private and convex function to agent $i$. The goal   is to solve the following network-level optimization problem at each node
      \begin{equation*} 
\min_{\mathbf{x}\in\mathcal{X} } f(\mathbf{x}):=\sum_{i=1}^n f_i(\mathbf{x}). 
\end{equation*}
where $\mathcal{X}\subseteq\mathbb{R}^m$ is the decision space. 
\item{\bf Nash equilibrium seeking.} Each node $i$ holds a local decision $\mathbf{x}_i \in \mathcal{X}\subseteq\mathbb{R}^m$ and receives a payoff $f_i(\mathbf{x})$ that depends on all agent decisions $\mathbf{x}=(\mathbf{x}_1,\dots,\mathbf{x}_n)$, where $f_i(\cdot): \mathbb{R}^{mn}\to \mathbb{R}$ is the local cost function of node $i$. A decision profile $\mathbf{x}^\star=(\mathbf{x}_1^\star,\dots,\mathbf{x}_n^\star)$ is a Nash equilibrium  if it holds\footnote{If each $f_i(\cdot)$ is interpreted as a payoff for player $i$, the agents will aim to maximize their payoffs, and the Nash equilibrium can be defined by altering the direction of the inequality. This interpretation is more common in the literature.   }
$$
f_i(\mathbf{x}^\star) \leq f_i(\mathbf{x}_i,\mathbf{x}_{-i}^\star)
$$
for all $i$ and all $\mathbf{x}_{i}\in \mathcal{X}$. Here $\mathbf{x}_{-i}$ is the vector of $\mathbf{x}$ excluding $\mathbf{x}_i$. At a Nash equilibrium, no agent will be able to decrease its cost by unilaterally changing its decision. The goal of the network is to compute a Nash equilibrium $\mathbf{x}^\star$ at each node. 
\end{itemize}

\section{Distributed Algorithms}

The paradigm of discrete-time distributed algorithms can be described as follows. Time is sampled and labeled as a discrete sequence $t=0,\dots,T$. At each time $t$, each node $i$ holds a dynamical state $\mathbf{x}_i(t)$, and shares the state with its neighbors over the graph $\mathrm{G}$, i.e., nodes in $\mathrm{V}$ that admit a communication link with node $i$. Then, node $i$ updates its state to $\mathbf{x}_i(t+1)$ via local computing based on the received neighbor states and its local problem (data). A distributed algorithm in turn is the combination of the communication protocols (determining what information is shared over the communication network) and the local computing rules (determining how agent states are updated iteratively).  The algorithm aims to have all $\mathbf{x}_i(t)$ converging to a solution of the network-level problem. Arguably the simplest yet most fundamental distributed algorithm is the following distributed averaging algorithm.

\medskip

\begin{mybox}{\bf Distributed Averaging Algorithm}

{\em Graph Assumption}. Let the graph $\mathrm{G}$ be an undirected and connected graph, where each element in $\mathrm{E}$ is an unordered pair of two distinct nodes in $\mathrm{V}$. 

\medskip

{\em Weights Rule}. For  each   edge $\{i,j\}\in \mathrm{E}$, we  assign a weight $\mathbf{W}_{ij}>0$, and $\mathbf{W}_{ij}=0$ for $\{i,j\}\notin \mathrm{E}$.  The   $\mathbf{W}_{ij}$ are taken small enough so that $\sum_{j=1,j\neq i}\mathbf{W}_{ij}<1$ for all $i$.  In this case, $\mathbf{W}_{ii}=1-\sum_{j=1,j\neq i}\mathbf{W}_{ij}$ are positive numbers.  The resulting symmetric matrix $\mathbf{W}$ with non-negative entries is a weight matrix that complies with   $\mathrm{G}$.  

\medskip

{\em The Algorithm}.  Let each node $i$ hold a real-valued state $\mathbf{x}_i(t) \in\mathbb{R}$. Denoting $\mathbf{x}(t)=(\mathbf{x}_1(t) \dots \mathbf{x}_n(t))^\top \in\mathbb{R}^n$, a distributed averaging algorithm is given by 
\begin{align}\label{ave_undirected_vec}
\mathbf{x}(t+1) = \mathbf{W}\mathbf{x}(t).
\end{align}
\end{mybox} 

It is straightforward to verify that the recursion (\ref{ave_undirected_vec}) satisfies the aforementioned distributed computing paradigm since componentwise the algorithm (\ref{ave_undirected_vec}) becomes
\begin{align} 
\mathbf{x}_i(t+1) =\sum_{j=1}^n \mathbf{W}_{ij}\mathbf{x}_j(t), \ \ i\in\mathrm{V}. 
\end{align}
Clearly, in this  algorithm, each agent $i$ communicates only with agents in the set $\mathrm{N}_i:=\{j:\{i,j\}\in \mathrm{E}\}$. To understand the convergence of the algorithm, it is useful to consider the following Laplacian of the graph $\mathrm{G}$
$$
\mathbf{L}_\mathrm{G}=\mathbf{D}_\mathrm{G} -\mathbf{A}_\mathrm{G} 
$$
where $[\mathbf{A}_\mathrm{G}]_{ij} =\mathbf{W}_{ij}$ for $i\neq j\in\mathrm{V}$, $[\mathbf{A}_\mathrm{G}]_{ii}=0$ for $i\in \mathrm{V}$, and $\mathbf{D}_\mathrm{G} ={\rm diag}(d_1, \dots, d_n)$ with $d_i= \sum_{j=1,j\neq i}^n\mathbf{W}_{ij}$.  From the classical algebraic graph theory, the eigenvalues of $ \mathbf{L}_\mathrm{G}$ can be sorted as 
$$
0=\lambda_1(\mathbf{L}_\mathrm{G})\leq \lambda_2(\mathbf{L}_\mathrm{G})\leq \dots \leq \lambda_n(\mathbf{L}_\mathrm{G})\leq 1
$$
where $\lambda_2(\mathbf{L}_\mathrm{G})>0$ if and only if  $\mathrm{G}$ is a connected graph. The algorithm (\ref{ave_undirected_vec}) can now be rewritten as 
\begin{align} 
\mathbf{x}(t+1) = \mathbf{W}\mathbf{x}(t)=(\mathbf{I}- \mathbf{L}_\mathrm{G}) \mathbf{x}(t).
\end{align}

The convergence of the algorithm can then be established by investigating 
$\mathbf{y}(t)=\mathbf{x}(t) -\mathbf{x}_{\rm ave}(0) \mathbf{1}$ where 
$\mathbf{x}_{\rm ave}(0):=\sum_{j=1}^n x_j(0)/n $. Here $\mathbf{1}$ is the all-one vector, and thus,  $\mathbf{y}(t)$ is the vector of residuals between the local state $\mathbf{x}_i(t)$ and the global average $\mathbf{x}_{\rm ave}(0)$. Elementary matrix algebra allows us to establish 
\begin{align} 
\mathbf{y}(t+1) =(\mathbf{I}- \mathbf{L}_\mathrm{G} -\mathbf{J}) \mathbf{y}(t)
\end{align}
where $\mathbf{J}=\mathbf{1} \mathbf{1}^\top/n$. The spectrum of $\mathbf{L}_\mathrm{G}$ and the  commuting property between $\mathbf{L}_\mathrm{G}$ and $\mathbf{J}$ lead to the fact that $\mathbf{I}- \mathbf{L}_\mathrm{G} -\mathbf{J}$ is a stable matrix in the sense that its spectral radius is strictly less than one, with the spectral gap being exactly $1-\lambda_2(\mathbf{L}_\mathrm{G})$. As a result, there holds along the algorithm (\ref{ave_undirected_vec}) that
$$
\Big\|\mathbf{x}(t) -\mathbf{x}_{\rm ave}(0)  \mathbf{1}\Big\| \leq  c(\mathbf{x}(0))e^{- t \log\big(1-\lambda_2(\mathbf{L}_\mathrm{G})\big)^{-1}}, \ \ t\geq 0
$$
for some constant $c(\mathbf{x}(0))>0$. This is to say, asymptotically at an exponential rate, the network-level average $\mathbf{x}_{\rm ave}(0)$ is computed at each agent $i\in\mathrm{V}$.

\section{Continuous Flows for Computation and Optimization}
In today's digital era, any algorithm implementable on computers will have to be discrete.  Historically, continuous flows as trajectories along differential equations have also been proposed as algorithms for various computation and optimization problems, and there is deep connection between the theories of optimization and dynamical systems (\cite{Uwe}). The motivation for developing continuous flows for optimization and computing problems can be explained from the following two aspects.  
\begin{itemize}
\item[(i)] Continuous flows can serve as models or approximate representations for discrete algorithms. For example, a recursive discrete algorithm with an infinitesimal parameter can be approximated well by a differential equation.  Then classical system theory and control theory applying to the continuous flows may provide deep insights into convergence conditions and fundamental limitations of the discrete algorithms they represent, which may be difficult to gain from the discrete domain only.  This school of thought has resulted in, for example, the celebrated ODE method for stochastic approximation algorithms in the 1970s (\cite{Ljung1977}),  and the differential equation modeling of the fast gradient algorithm   (\cite{Boyd2016}) and the heavy-ball optimization method (\cite{Valeri2023}) in recent years.
\item[(ii)] Provably useful continuous flows for computing and optimization tasks can always be discretized leading to potentially new discrete algorithms. Or, one can rely on the existing differential equation solvers that have been extensively developed and advanced, to solve the continuous flows and obtain end-to-end solutions. For example, the observer theory in dynamical systems has inspired the design of globally convergent flows for visual SLAM problems in robotic applications, leading to new discrete algorithms by discretization which are otherwise difficult to come up with, e.g., \cite{Mahony2021,Bowen2024}. 
\end{itemize}

 \subsection{Gradient Flow}
 Let $f(\cdot)$ be a continuously differentiable function mapping from $\mathbb{R}^m$ to $\mathbb{R}$. Let $\nabla f$ denote the gradient of the function $f$. Then a standard  gradient flow is described by the differential equation  
\begin{align}\label{gradient-flow}
\dot{\mathbf{x}}=- \nabla f(\mathbf{x})
\end{align}
where $\mathbf{x}\in \mathbb{R}^m$. Since the gradient is the steepest ascent direction of the function $f$ in $\mathbb{R}^m$, the intuition behind the differential equation (\ref{gradient-flow}) is that $\mathbf{x}(t)$ will always follow the steepest descent direction in the decision space for the function $f$.  Therefore, it is reasonable to believe that such a flow  should converge to a local minimum of the function $f$. 

Indeed, along the Gradient Flow (\ref{gradient-flow}) there holds
$$
\frac{d}{dt} f(\mathbf{x}(t))=- \nabla f(\mathbf{x})^\top  \nabla f(\mathbf{x})=-\Big\| \nabla f(\mathbf{x}(t)) \Big\|^2 \leq 0.
$$
Let us take a positive number $h>0$ and define $\Omega:= \{\mathbf{x}: f(\mathbf{x}) \leq h\}$. Assuming that $\Omega$ is nonempty and compact, any trajectory of (\ref{gradient-flow}) starting from $\Omega$ at $t=0$ will stay in $\Omega$ for all $t\geq 0$. By LaSalle's Invariance Principle (Theorem 4.4, \cite{Khalil2002}), all such trajectories of (\ref{gradient-flow}) starting from $\Omega$ will converge to the largest invariant set in 
$$
E:=\{\mathbf{x}: \nabla f(\mathbf{x})=0 \}. 
$$
The set $E$ is the set of all the critical points of the function $f$, i.e., any local maximum or minimum of $f$ will belong to $E$. Furthermore, if the function $f$ is convex, the set $E$ contains all the points admitting a minimal value of $f$.

\subsection{Saddle-point Flow}
Consider a constrained optimization problem as
\begin{equation} \label{eq:wang_opt}
\begin{aligned}
\min_{\xb}\qquad &  f(\xb) \\
{\rm s.t.} \qquad  &   \mathbf{F}\xb=\bb
\end{aligned}
\end{equation}
where $f:\R^m\to\R$ is a differentiable function, $\mathbf{F}\in\R^{n\times m}$ and $\bb\in\R^n$. The   Arrow-Hurwicz-Uzawa (A-H-U) flow introduced in (\cite{arrow:58})  provides  a continuous solver for this problem:
\begin{equation}
\begin{aligned} 
\dot{\xb} &= -\nabla f(\xb)-\mathbf{F}^\top \vb \\
\dot{\vb} &= \mathbf{F}\xb - \bb. \label{eq:wang_model}
\end{aligned}
\end{equation}
In particular, if $f$ is strictly convex and $\mathbf{F}$ has full row rank, then (see (\cite{arrow:58}) and (\cite{wang:elia:11})) along the flow (\ref{eq:wang_model}), $\xb(t)$ will converge to the unique minimizer of (\ref{eq:wang_opt}) and $\vb(t)$ will converge to a Lagrangian multiplier of (\ref{eq:wang_opt}).

The Arrow-Hurwicz-Uzawa falls into the more general class of saddle-point flows. When optimization of a convex function $f(\mathbf{x})$ involves an additional equality constraint $g(\mathbf{x})=0$, a common treatment  is to introduce one additional variable to serve as the so-called Lagrange multiplier, and consider the Lagrangian function 
\begin{equation}\label{eq_FLag}
    F(\mathbf{x},\mathbf{z})=f(\mathbf{x})+\mathbf{z}^\top g(\mathbf{x}). 
\end{equation} The minimization problem of $f(\mathbf{x})$ subject to $g(\mathbf{x})=0$ can be achieved by solving its Lagrangian dual problem with respect to $F(\mathbf{x},\mathbf{z})$ in (\ref{eq_FLag}) without any constraint, namely, minimizing $F$ with respect to $\mathbf{x}$ and maximizing $F$ with respect to $\mathbf{z}$. By a combination of gradient-descent along $\mathbf{x}$ and gradient-ascent along $\mathbf{z}$, one has the following flow:
\begin{equation}
\begin{aligned}
\dot{\mathbf{x}}&=-\nabla _{\mathbf{x}}F(\mathbf{x},\mathbf{z})\\
\dot{\mathbf{z}}&=\nabla _{\mathbf{z}}F(\mathbf{x},\mathbf{z}). 
\end{aligned}
\end{equation}
A critical point of this flow tends to be a minimum along $\mathbf{x}$ direction while a maximum along $\mathbf{z}$ direction, i.e., a saddle point. 

\subsection{Consensus Flow}
The continuous counterpart of the distributed averaging algorithm (\ref{ave_undirected_vec}) is the following consensus flow
\begin{align} \label{consensus-flow-origin}
 \dot{\mathbf{x}}_i =  \sum_{j=1}^{n}\mathbf{W}_{ij}\big(\mathbf{x}_j-\mathbf{x}_i\big),\ \  i\in\mathrm{V};
\end{align}
or, in a compact form
\begin{align}\label{consensus-flow}
\dot{\mathbf{x}}= -\mathbf{L}_\mathrm{G} \mathbf{x}(t)
\end{align}
where $\mathbf{L}_\mathrm{G}$ is the Laplacian of the graph $\mathrm{G}$. In this continuous flow, the restriction that the off-diagonal entries of $-\mathbf{L}_\mathrm{G}$, namely the $\mathbf{W}_{ij}$, should satisfy $\sum_{j=1,j\neq i}\mathbf{W}_{ij}<1$, can be dropped. The $\mathbf{W}_{ij}$ for each edge $\{i,j\}\in \mathrm{E}$ can be any positive number. By a similar analysis, one can show from the eigenvalues of $\mathbf{L}_\mathrm{G}$ satisfy
$$
0=\lambda_1(\mathbf{L}_\mathrm{G})\leq \lambda_2(\mathbf{L}_\mathrm{G})\leq \dots \leq \lambda_n(\mathbf{L}_\mathrm{G}) 
$$
and  $\lambda_2(\mathbf{L}_\mathrm{G})>0$ if and only if the graph $\mathrm{G}$ is a connected graph. By a similar analysis, one can show that the Consensus Flow (\ref{consensus-flow}) guarantees 
$$
\Big\|\mathbf{x}(t) -\mathbf{x}_{\rm ave}(0)  \mathbf{1}\Big\| \leq  c(\mathbf{x}(0))e^{- t\lambda_2(\mathbf{L}_\mathrm{G})}, \ \ t\geq 0. 
$$

\section{Network Flows for Distributed Computing}
The past few years have witnessed significant research interests in developing continuous network flows for distributed computing and optimization. The consensus flow integrated with different types of gradient flows and saddle-point flows has led to distributed flows that comply with a given network structure and asymptotically solve a network-level computation or optimization problem.  The literature has grown to a considerable volume with new results emerging every day.  Some selected works are summarized as follows.

\medskip

\noindent{\em Distributed Linear Equation Flows}.   In \cite{brian15}, first-order flows were proposed for solving linear algebraic equations over a network. They combine the consensus flow with projections onto the affine subspaces of the solution sets for each local linear equation. Those affine projections are essentially the gradients of the squared Euclidean distance functions. Convergence is achieved when the network linear equation admits exact solutions and the flows start from selected initial conditions.   Upon the observation that solving linear equations is equivalent to computing a point in the intersection of the affine subspaces formed by individual linear equations, a problem previously studied for continuous flows that compute the intersection of general convex sets (\cite{6286998}). Then \cite{shi2017networkTAC} presented modified flows that combine the projection and consensus flows in more structured manners with more general convergence guarantees. Such flows may sometimes be viewed as the Riemannian gradient flow over the union of the local affine solution manifolds. Network flows that derive least-squares solutions were further developed in \cite{liuyang2019,liuyang2020,WangLS}, where the idea was to use diminishing stepsize in first-order gradient flows or second-order saddle-point flows. 

\vspace{2mm}

\noindent {\em  Distributed Matrix Equation Flows}.  Linear matrix equations are special linear algebraic equations. When the elements of a matrix equation are allocated to decentralized agents in a network, diverse information structures arise. In \cite{zengtc}, several matrix equation flows were developed for the linear matrix equation in the form of
$$
\mathbf{A}\mathbf{X}\mathbf{B}=\mathbf{F}
$$ 
where columns and rows of $\mathbf{A}$, $\mathbf{B}$, and $\mathbf{F}$ are held by decentralized agents. The idea was to transform the linear network matrix equation into distributed constrained optimization problems with substitutional variables. Then distributed flows of primal and dual variables in the spirit of the saddle-point flow ensure exponential convergence.  This line of research was further extended in \cite{zengTSMC} for network Riccati equations, and in \cite{dengSyl} for network Sylvester equations.

\vspace{2mm}

\noindent {\em Distributed Convex Optimization Flows}. In \cite{Wang_Elia_2010}, a saddle-point flow was proposed to solve distributed constrained convex optimization problems over a network. This result extended the classical Arrow-Hurwicz-Uzawa Flow to a network setting, while modern control theory offers a much more direct and refined convergence analysis. Distributed Saddle-point Flows were further developed in \cite{ghacor} and \cite{28} for problems with non-smooth objective functions. In \cite{matcor} and \cite{Yang_2017}, proportional-integral feedback was introduced to the saddle-point flow to deal with additive persistent noise, or problems with general inequality and equality constraints. These saddle-point flows for distributed constrained optimization are closely related to the flows seeking to solve the least squares solutions to network linear equations or linear matrix equations. The information and geometric structures of the linear equations however add
  both convenience and challenges in the flow design and convergence analysis. 
\vspace{2mm}

\noindent{\em  Distributed Nash Equilibrium Flows}.  {In \cite{gadpav},   gradient-play flows were proposed for distributed computing of Nash equilibriums over networks, where convergence was established on the strict monotonicity property of the pseudogradient. The passivity gradient flow was further refined in \cite{persis2019} for distributed Nash equilibrium seeking where several technical conditions were relaxed for the convergence. In \cite{gaopavMCG}, a family of discounted mirror descent flows was proposed for concave continuous-kernel games, where the flows evolved in the space of dual variables. Continuous flows as higher-order learning schemes were also developed  in \cite{gaopavRL} for reinforcement learning and multi-agent finite games.   }

 Discretizing continuous flows so that numerical algorithms may simulate differential equations is a long-standing and well-established topic in scientific computing. The well-known  Euler method is the simplest and most direct way to discretize a differential equation, where derivatives are approximated by forward difference
$$
\frac{d}{dt} \mathbf{x}(t_n)\approx \frac{\mathbf{x}(t_{n+1}) - \mathbf{x}(t_n)}{h}
$$
for a continuous flow $\mathbf{x}(t)$ at the discrete sequence $t_k=kh,k=0,1,\dots$. This first-order approximation of the gradient can also be extended to higher-order methods, resulting in the Runge–Kutta  Methods used in various modern differential equation solvers. See \cite{1973} for a classical exposure to this area and \cite{2017} for a modern treatment. Therefore, we will focus on the system dynamics and control ideas behind continuous flows in the context of distributed computing and optimization, instead of dwelling on their discretized implementations.  
\section{Organization and Scope}
In this monograph, we will put this thriving line of research in network flow solutions for distributed optimization and computation into a unified framework on a simple undirected graph $\mathrm{G}$. The interface between graph theory, dynamical systems, and optimization will be highlighted. 

\begin{mybox}{\bf The Standing Network Setup}

 The communication between the agents is described by an undirected and connected graph $\mathrm{G}$;

(i) Each  each   edge $\{i,j\}\in \mathrm{E}$ is associated with a weight $\mathbf{W}_{ij}>0$, so that $\mathbf{W}_{ij}=\mathbf{W}_{ji}$;

(ii) It holds that $\mathbf{W}_{ij}=0$ for $\{i,j\}\notin \mathrm{E}$.  

\medskip

The resulting weight matrix $\mathbf{W}$ is symmetric and nonnegative, and complies with the graph  $\mathrm{G}$.  The Laplacian of the graph $\mathrm{G}$ is then defined as 
$$
\mathbf{L}_\mathrm{G}=\mathbf{D} - \mathbf{W}
$$
where   $\mathbf{D} ={\rm diag}(\sum_{j=1,j\neq i}^n\mathbf{W}_{1j}, \dots, \sum_{j=1,j\neq i}^n\mathbf{W}_{nj})$. Denote its eigenvalues in an increasing order as $\lambda_1\leq\ldots\leq\lambda_n$ and corresponding eigenvectors as $\ub_1,\ldots,\ub_n$. As $\mathrm{G}$ is connected, we then have  $0=\lambda_1<\lambda_2$ and $\ub_1=\1_n/\sqrt{n}$. Moreover, define $\Sb:=[\ub_2\,\cdots\,\ub_n]\in\mathbb{R}^{n\times(n-1)}$,  implying
\begin{equation}\label{eq-S}
\begin{aligned}
    \Sb^\top\mathbf{1}_n &=0\\
    \mathbf{I}_n &= \Sb\Sb^\top +\mathbf{1}_n\mathbf{1}_n^\top/n \\ \Sb^\top \Sb &= \mathbf{I}_{n-1}\\
    \Sb^\top\mathbf{L}_{\mathrm{G}}\Sb&=\Lambda:=\diag\{\lambda_2,\ldots,\lambda_n\}. 
\end{aligned}
\end{equation}

\end{mybox}

Chapter 2 will present the network flows developed in the literature for distributed linear equations. We will start from simple first-order gradient flows for exact solutions, and then move on to advanced first and second-order flows
for least squares solutions. Chapter 3 will cover the network flows for  matrix equations, and Chapter 4 will turn the attention to network flows for distributed convex optimization problems. Chapter 5 will present  network flows for Nash equilibrium seeking in network games, and Chapter 6 will introduce compressed communication flows. 
 
\chapter{Distributed Linear Equation Flows}
In this chapter, we present flows over the graph $\mathrm{G}
$ that asymptotically solve a system of linear algebraic equations, where each node holds an equation. 

\begin{mybox}
    {\bf Network Linear Equations}  
    
{\em System-level Goal}. The nodes in $\mathrm{V}$ aim   to compute a solution to the system of  linear   equations 
\begin{align}\label{LinearEquation}
 \ \mathbf{A} \mathbf{x} =\mathbf{b}
\end{align}
with respect to $\mathbf{x} \in\mathbb{R}^m$ as the unknown decision variable. 

\medskip

{\em Information Structure}. Each node $i$ holds the $i$-th row of $\mathbf{A}$, denoted $\mathbf{A}_i^\top$,  and the $i$-th element of $\mathbf{b}$, denoted $\mathbf{b}_i$. That is,  the  $i$-th linear algebraic equation \begin{align}
  \ \mathbf{A}_i^\top \mathbf{x}=\mathbf{b}_i
\end{align}
 is a private equation known by node $i$ only. 
\end{mybox}

There are three cases related to the solution(s) to   the equation (\ref{LinearEquation}):

\begin{itemize}
\item[(C.I)] There exists a unique solution $\mathbf{x}_\ast$ satisfying   (\ref{LinearEquation}): ${\rm rank}(\mathbf{A})=m$ and $\mathbf{b}\in {\rm span}(\mathbf{A})$.

\item[(C.II)] There is an infinite set of  solutions  satisfying  (\ref{LinearEquation}): ${\rm rank}(\mathbf{A})<m$ and $\mathbf{b}\in {\rm span}(\mathbf{A})$.

\item[(C.III)] There exists no solution   satisfying    (\ref{LinearEquation}): $\mathbf{b}\notin {\rm span}(\mathbf{A})$.
\end{itemize}

For (C.III), a least squares solution of (\ref{LinearEquation}) can be defined via the following  optimization problem:
\begin{align}\label{least-sqares}
\min_{\mathbf{x}\in\mathbb{R}^m} \big\|\mathbf{A}\mathbf{x}-\mathbf{b}\big\|^2,
\end{align}
which yields a unique solution $\mathbf{x}^\star=(\mathbf{A}^\top\mathbf{A})^{-1}\mathbf{A}\mathbf{b}$ if ${\rm rank}(\mathbf{A})=m$.

\section{Consensus + Projection  Flow}
Let $\mathcal{E}_i:=\{\mathbf{x}:\mathbf{A}_i^\top \mathbf{x} =\mathbf{b}\}$ be the local solution space of the linear equation held by node $i$. Clearly, $\mathcal{E}_i$ is an affine linear subspace in $\mathbb{R}^m$. Define the mapping $\Pp_{\mathcal{E}_i}: \mathbb{R}^m \rightarrow \mathbb{R}^m$ as the projection onto the affine subspace $\mathcal{E}_i$. Then the flow
\begin{align} 
 \dot{\mathbf{x}}_i = \Pp_{\mathcal{E}_i}(\mathbf{x}_i)-\mathbf{x}_i 
\end{align}
asymptotically projects any point $\mathbf{x}_i^\ast$ onto $\mathcal{E}_i$ when the flow starts from $\mathbf{x}_i^\ast$ at $t=0$. 

The  Consensus + Projection Flow  is a combination of the Consensus Flow and the above Projection Flow.

\begin{mybox}{Consensus + Projection  Flow (\cite{shi2017networkTAC})}
          Let $K>0$ be a given constant. 

          \medskip
          
          {\bf Initialize}: $\mathbf{x}_i(0) \in \mathbb{R}^m$ for all $i\in\mathrm{V}$. 

             \medskip
          
      {\bf Flow}: For each $i\in \mathrm{V}$ and all $t\geq 0$, the $\mathbf{x}_i(t)$ is governed by   
\begin{align}\label{1}
 \dot{\mathbf{x}}_i =K\Big( \sum_{j=1}^{n}\mathbf{W}_{ij}\big(\mathbf{x}_j-\mathbf{x}_i\big) \Big)+ \Pp_{\mathcal{E}_i}(\mathbf{x}_i)-\mathbf{x}_i,\ \  i\in\mathrm{V}.
\end{align}
\end{mybox}

The intuition of this Consensus + Projection Flow is quite straightforward. The consensus flow attempts to drive the $\mathbf{x}_i(t)$ to a common state, while the projection flow drives each $\mathbf{x}_i(t)$ to $\mathcal{E}_i$. Therefore, it is reasonable to believe that all $\mathbf{x}_i(t)$ will converge to a point in the intersection of the $\mathcal{E}_i$, which is the solution space of the network linear equation (\ref{LinearEquation}). In fact,  the  Consensus + Projection Flow  is a gradient flow  in the form of
$$
\dot{\mathbf{x}}_i=-\nabla_{\mathbf{x}_i} \mathpzc{D}_K(\mathbf{x}),\ \ i=1,\dots,n
$$
where
\begin{align}
\mathpzc{D}_K(\mathbf{x}):=\frac{1}{2}\sum_{i=1}^n \big \|\mathbf{x}_i\big\|_{\mathcal{E}_i}^2+ \frac{K}{2}\sum_{\{i,j\}\in\mathcal{E}}\mathbf{W}_{ij}\big\|\mathbf{x}_j-\mathbf{x}_i\big\|^2.
\end{align}

\begin{remark}
We should note that 
$$
\sum_{i=1}^n \big \|\mathbf{x}_i\big\|_{\mathcal{E}_i}^2=\sum_{i=1}^n \|\mathbf{A}_i^\top \mathbf{x}_i-\mathbf{b}_i\|^2
$$
only when all $\mathbf{A}_i^\top$ have unit norm. For any fixed point $\mathbf{z}\in \mathbb{R}^m$, the projection of $\mathbf{z}$ onto the affine subspace $\mathcal{E}_i:=\{\mathbf{x}:\mathbf{A}_i^\top \mathbf{x} =\mathbf{b}\}$ can be computed as 
\begin{align}\label{projection-analytical}
\Pp_{\mathcal{E}_i}(\mathbf{z})=\Big( \mathbf{I}- \frac{\mathbf{A}_i\mathbf{A}_i^\top}{\mathbf{A}_i^\top\mathbf{A}_i} \Big)\mathbf{z}+\frac{\mathbf{A}_i}{\mathbf{A}_i^\top\mathbf{A}_i} \mathbf{b}_i. 
\end{align}
This $\Pp_{\mathcal{E}_i}(\mathbf{z})$ is point which lies in the affine subspace $\mathcal{E}_i$ while admitting  the smallest distance to $\mathbf{z}$. This geometric insight indicates that it is the solution to the following constrained optimization problem
\begin{align} 
\min_{\mathbf{y}:\ \mathbf{A}_i^\top \mathbf{y} =\mathbf{b} } \big\| \mathbf{y}-\mathbf{z}\big\|^2 
\end{align}
which leads to the above formula using a simple KKT analysis. We will use the projections $\Pp_{\mathcal{E}_i}(\cdot)$ instead of its explicit and algebraic form (\ref{projection-analytical}) so that the presented flows can be better illustrated from the underlying geometry. 
\end{remark}
\subsection{Convergence results}

We present the results for the Consensus + Projection Flow (\ref{1}) as a solver for (\ref{LinearEquation}). 

\begin{theorem}\label{C2.1-thm1}
Let (C.I) hold. Then  along  the Consensus + Projection Flow (\ref{1}), there holds $$
\lim_{t\to \infty} \mathbf{x}_i(t)=\mathbf{x}_\ast 
$$ for all initial values and all $i\in\mathrm{V}$. 
\end{theorem}

\begin{theorem}\label{C2.1-thm2}
Let (C.II) hold. Then $\mathcal{E}=\cap_{j=1}^n \mathcal{E}_j$ is nonempty. Moreover, along  the Consensus + Projection Flow (\ref{1}) and for any initial value $\mathbf{x}(0)$,   there holds for all $i\in\mathrm{V}$
$$
\lim_{t\to \infty} \mathbf{x}_i(t)=\sum_{i=1}^n\Pp_{\mathcal{E}}\big(\mathbf{x}_i(0)\big)/n. 
$$  
The convergence limit of the node state is always a solution of (\ref{LinearEquation}). 
\end{theorem}

\begin{theorem}\label{C2.1-thm3}
Let (C.III) hold with ${\rm rank}{(\mathbf{H})}=m$ so that the unique least squares solution of (\ref{LinearEquation}) is  $\mathbf{x}^\star=(\mathbf{A}^\top\mathbf{A})^{-1}\mathbf{A}\mathbf{b}$. Suppose $\|\mathbf{A}_i\|=1$ for all $i\in\mathrm{V}$.    Then  along  the flow (\ref{1}), for any $\epsilon>0$, there exists $K_\ast(\epsilon)>0$ such that $\mathbf{x}(\infty):=\lim_{t\to \infty}\mathbf{x}(t)$ exists and
 $$
 \big\|\mathbf{x}_i(\infty)-\mathbf{x}^\star\big\|\leq \epsilon 
$$
for any initial value $\mathbf{x}(0)$ if $K\geq K_\ast(\epsilon)$ and for all $i\in\mathrm{V}$.
\end{theorem}

\subsection{Proofs of Theorem \ref{C2.1-thm1} and Theorem \ref{C2.1-thm2} } Let us take $\mathbf{y}^\sharp$ as an arbitrary exact solution of the linear equation (\ref{LinearEquation}) and define $$
f^\sharp(\mathbf{x}(t)):=\max_{i\in\mathrm{V}}\frac{1}{2}\big\|\mathbf{x}_i(t)-\mathbf{y}^\sharp\big\|^2.
$$
Along    the Consensus + Projection Flow (\ref{1}), one can show that $f^\sharp(\mathbf{x}(t))$ is a non-increasing function over time (see \cite{shi2017networkTAC}). This means any ball centered  at $\mathbf{y}^\sharp$ with a finite radius is positive invariant, which is obviously compact.  We can invoke the LaSalle’s Invariance Principle to conclude that along the  Consensus + Projection  Flow (\ref{1}), all trajectories will converge to the largest invariant set contained in the set
$$
\mathcal{M}:=\{\mathbf{x}: \nabla_{\mathbf{x}} \mathpzc{D}_K(\mathbf{x})=0\}. 
$$ We can have the following statement. 

\noindent {{\bf C1}.} Let (C.I) or  (C.II) hold.  The set $\mathcal{M}$ is equal to $\mathcal{C}\cap \mathcal{S}$, where 
\begin{align*}
\mathcal{C}&:=\{\mathbf{x}\in \mathbb{R}^{mn}: \mathbf{x}_1=\mathbf{x}_2=\dots=\mathbf{x}_n\}\\
\mathcal{S}&:=\{\mathbf{x}\in \mathbb{R}^{mn}:  \mathbf{A} \mathbf{x}_i =\mathbf{b}, i=1,\dots,n\}.
\end{align*}
This statement is true by noting the fact that points in $\mathcal{C}\cap \mathcal{S}$ lead to a zero value, while any point outside implies a positive value,  for $\mathpzc{D}_K(\mathbf{x})$. 

\noindent(i) Theorem \ref{C2.1-thm1} holds immediately since $\mathcal{S}$ contains only one point $\mathbf{x}_\ast$. 

\noindent(ii) Theorem \ref{C2.1-thm2} holds by further noticing 
\begin{align*}
\frac{d}{dt} \sum_{i=1}^n \Pp_{\mathcal{E}}(\mathbf{x}_i(t))=\sum_{i=1}^n \sum_{j=1}^n \mathbf{W}_{ij} (\Pp_{\mathcal{E}}(\mathbf{x}_j(t))-\Pp_{\mathcal{E}}(\mathbf{x}_i(t)))=0
\end{align*}
along the flow, where we have utilized the fact that $\Pp_{\mathcal{E}}$ is an affine projection, and the observation that
$$
\Pp_{\mathcal{E}} (\Pp_{\mathcal{E}_i}(\mathbf{x}_i)-\mathbf{x}_i)= \Pp_{\mathcal{E}}(\mathbf{x}_i)-\Pp_{\mathcal{E}}(\mathbf{x}_i)=0. 
$$

\subsection{Proof of Theorem \ref{C2.1-thm3}}
The intuition of the  theorem is to recognize the fact that 

\begin{align}
\mathpzc{D}_K(\mathbf{x})&=\frac{1}{2}\sum_{i=1}^n \big \|\mathbf{x}_i\big\|_{\mathcal{E}_i}^2+ \frac{K}{2}\sum_{\{i,j\}\in\mathrm{E}}\mathbf{W}_{ij}\big\|\mathbf{x}_j-\mathbf{x}_i\big\|^2\\
&= \frac{1}{2}\sum_{i=1}^n \|\mathbf{A}_i^\top \mathbf{x}_i-\mathbf{b}_i\|^2 + \frac{K}{2} \mathbf{x}^\top (\mathbf{L}_{\mathrm{G}}\otimes \mathbf{I}_n)\mathbf{x}
\end{align}
with normalized $\mathbf{A}_i$. As a gradient flow of the potential $\mathpzc{D}_K(\mathbf{x})$, the trajectory will attempt to asymptotically minimize $\mathpzc{D}_K(\mathbf{x})$. For large $K$, the $\mathbf{x}_i$'s will tend to be close to a common value $\tilde{\mathbf{x}}$ in order to drive $\mathpzc{D}_K(\mathbf{x})$ small. In turn, we have 
$$
 \sum_{i=1}^n \|\mathbf{A}_i^\top \mathbf{x}_i-\mathbf{b}_i\|^2 \approx 
\|\mathbf{A} \tilde{\mathbf{x}} -\mathbf{b} \|^2
$$
which is the least-squares cost of the linear equation (\ref{LinearEquation}). To establish a formal proof along this intuition, one needs to carefully examine the set $
\mathcal{Z}_K:= \big\{\mathbf{x}: \nabla  \mathpzc{D}_K(\mathbf{x})=0 \big\}$. The following statements can be established. 

\noindent{{\bf C2}.} Let C. (III) hold. Then (i) each $\mathcal{Z}_K$ for a fixed $K>0$ is a singleton;  (ii) All $\mathcal{Z}_K$ are in a bounded set. 

With these understandings in place, we can effectively prove the theorem by estimating the difference between $\mathbf{x}_i(\infty)$ and $\mathbf{x}^\star$. The detailed proof can be found in \cite{shi2017networkTAC} (proof of Theorem 6).

\section{Projection Consensus  Flow}
The consensus flow can also be composited with the project flow in a more intrinsic manner, instead of being simply added together. This idea leads to the following Projection Consensus Flow. 
\begin{mybox}{Projection Consensus  Flow (\cite{shi2017networkTAC})}
          \medskip
          
          {\bf Initialize}: $\mathbf{x}_i(0) \in \mathcal{E}_i$ for all $i\in\mathrm{V}$. 

             \medskip
          
      {\bf Flow}: For each $i\in \mathrm{V}$ and all $t\geq 0$, the $\mathbf{x}_i(t)$ is governed by   
\begin{align}\label{2}
 \dot{\mathbf{x}}_i =  \sum_{j=1}^{n}\mathbf{W}_{ij}\big(\Pp_{\mathcal{E}_i}(\mathbf{x}_j)-\Pp_{\mathcal{E}_i}(\mathbf{x}_i)\big),\ \  i\in\mathrm{V}.
\end{align}
\end{mybox}
The vector field of the flow (\ref{2}) is essentially the Riemannian gradient of the  consensus potential 
$$
V(\mathbf{x})=\frac{1}{2}\sum_{\{i,j\}\in\mathrm{E}} \mathbf{W}_{ij} \big(\mathbf{x}_i-\mathbf{x}_j \big)^2
$$
over the manifold $\cup_{j=1}^n \mathcal{E}_i$.  We now present the results for the Projection Consensus Flow (\ref{2}) as a solver for (\ref{LinearEquation}).

\begin{theorem}\label{C2.2-thm1}
Let (C.I) hold.   Then  along  the  Projection Consensus Flow (\ref{2}), there holds for any initial value $\mathbf{x}(0)\in \mathcal{E}_1\times\dots\times \mathcal{E}_n$
$$
\lim_{t\to \infty} \mathbf{x}_i(t)=\mathbf{x}_\ast 
$$
for all $i\in\mathrm{V}$. 
\end{theorem}

\begin{theorem}\label{C2.2-thm2}
Let (C.II) hold.   Then   along  the Projection Consensus Flow (\ref{2}) and for any initial value $\mathbf{x}(0)\in \mathcal{E}_1\times\dots\times \mathcal{E}_n$,   there holds   $$
\lim_{t\to \infty} \mathbf{x}_i(t)=\sum_{i=1}^n\Pp_{\mathcal{E}}\big(\mathbf{x}_i(0)\big)/n
$$  
for all $i\in\mathrm{V}$. 
\end{theorem}

\begin{theorem}\label{C2.2-thm3}
Let (C.III) hold with ${\rm rank}{(\mathbf{H})}=m$ so that the unique least squares solution of (\ref{LinearEquation}) is  $\mathbf{x}^\star=(\mathbf{A}^\top\mathbf{A})^{-1}\mathbf{A}\mathbf{b}$. Suppose $\mathrm{G} $ is the complete graph with $\mathbf{W}_{ij}=a$ for all $i\neq j \in \mathrm{V}$. Suppose $\|\mathbf{A}_i\|=1$ for all $i\in\mathrm{V}$.  
Then    for any  initial value  $\mathbf{x}(0)\in \mathcal{E}_1\times\cdots \times \mathcal{E}_n$, there holds
\begin{align}
\lim_{t \to \infty} \frac{\sum_{i=1}^n \mathbf{x}_i(t)}{n} =\mathbf{x}^\star
\end{align}
along  the Projection Consensus Flow (\ref{2}).
\end{theorem}

\subsection{Proofs of Theorem \ref{C2.2-thm1} and Theorem \ref{C2.2-thm2}}
Again take $\mathbf{y}^\sharp$ as an arbitrary exact solution of the linear equation (\ref{LinearEquation}) and define $$
f^\sharp(\mathbf{x}(t)):=\max_{i\in\mathrm{V}}\frac{1}{2}\big\|\mathbf{x}_i(t)-\mathbf{y}^\sharp\big\|^2.
$$
Along  the   Projection Consensus Flow, one can continue to show that $f^\sharp(\mathbf{x}(t))$ is a non-increasing function. Moreover, the set $\mathcal{E}_1\times \dots \times \mathcal{E}_n$ is positive invariant along the Projection Consensus Flow. This means that there is a positive value $h^\dagger \geq 0$ which depends on the initial value, such that along the flow there holds 
$$
\lim_{t\to \infty} f^\sharp(\mathbf{x}(t)) =h^\dagger. 
$$

There can be two ways of proving convergence to a consensus from this point. First, with the connectivity of $\mathrm{G}$, a contradiction argument leads to the fact that all $\frac{1}{2}\big\|\mathbf{x}_i(t)-\mathbf{y}^\sharp\big\|^2$ converge to $h^\dagger$. Since $\mathbf{y}^\sharp$ is selected arbitrarily, the only possible way for this to happen is that all agent states asymptotically converge, and indeed they converge to a consensus, if $h^\dagger>0$ (see \cite{shi2017networkTAC}). Second, one may notice that the Project Consensus Flow can be written as 
$$
\dot{\mathbf{x}}(t) ={\rm grad} (V(\mathbf{x}))
$$
where $V(\mathbf{x})=\frac{1}{2}\sum_{\{i,j\}\in\mathrm{E}} \mathbf{W}_{ij} \big(\mathbf{x}_i-\mathbf{x}_j \big)^2$ is the Laplacian potential and {\rm grad} is the Riemannian gradient on the manifold $\mathcal{E}_1\times \dots \times \mathcal{E}_n$. This gradient flow must converge to a stationary point of the Laplacian potential, which admits a consensus limit. In turn, this limit has to be in the set $\mathcal{E}$. 

Finally, one can similarly invoke 
\begin{align*}
\frac{d}{dt} \sum_{i=1}^n \Pp_{\mathcal{E}}(\mathbf{x}_i(t))=\sum_{i=1}^n \sum_{j=1}^n \mathbf{W}_{ij} (\Pp_{\mathcal{E}}(\mathbf{x}_j(t))-\Pp_{\mathcal{E}}(\mathbf{x}_i(t)))=0
\end{align*}
to show the convergence limit, from which we establish the two theorems.
\subsection{Proof of Theorem \ref{C2.2-thm3}}

With a complete graph, we can show that 
\begin{align}
\frac{d}{dt}\frac{\sum_{i=1}^n \mathbf{x}_i}{n} &=\sum_{i=1}^n \sum_{j=1}^n \mathbf{W}_{ij}\big(\mathpzc{P}_{\mathcal{E}_i}(\mathbf{x}_j)-\mathpzc{P}_{\mathcal{E}_i}(\mathbf{x}_i)\big)/n \nonumber\\
&=\sum_{i=1}^n  \sum_{j=1}^n \mathbf{W}_{ij} \big(\mathpzc{P}_{\mathcal{E}_i}(\mathbf{x}_j)-\mathbf{x}_i\big)/n \nonumber\\
&=a\sum_{i=1}^n \bigg[\frac{\sum_{j=1}^n \mathpzc{P}_{\mathcal{E}_i}(\mathbf{x}_j)}{n}   -  \frac{\sum_{j=1}^n \mathbf{x}_j} {n}\bigg] \nonumber\\
&=a  \sum_{i=1}^n \bigg[\mathpzc{P}_{\mathcal{E}_i}\Big(\frac{ \sum_{j=1}^n\mathbf{x}_j}{n}\Big)   -\frac{\sum_{j=1}^n \mathbf{x}_j}{n}\bigg]
\end{align}
for any  initial value  $\mathbf{x}(0)\in \mathcal{A}_1\times\cdots \times \mathcal{A}_N$.  The desired result follows straightforwardly. 
 \section{Consensus + Diminishing Gradient  Flow}
The Consensus + Projection Flow and the Projection Consensus Flow cannot guarantee convergence to least-squares solutions simply because a least-squares solution is not a stationary point of the flows. When the linear equation (\ref{LinearEquation}) is not exactly solvable, there is a mismatch between the steady points of the consensus flow and the projection flow. One way to deal with this mismatch is via a diminishing stepsize for the projections, which are gradients of the local residual functions
$$
\Big|\mathbf{A}_i^\top\mathbf{x}_i-\mathbf{b}_i \Big|^2.
$$

Given this, an immediate idea inspired by classical gradient algorithms is to introduce a diminishing stepsize $\alpha(t)$ that satisfies the following conditions:
 \begin{assumption}\label{ass1}
(i) $\int_{0}^\infty \alpha(t)dt =\infty$; (ii) $\lim\limits_{t\to\infty}\alpha(t)=0$. 
\end{assumption}

 \begin{mybox}{Consensus + Diminishing Gradient  Flow (\cite{liuyang2020})}

          Let $K>0$ be a given constant and $\alpha(t):t\geq0$ be a time-varying stepsize. 

          \medskip
          
          {\bf Initialize}: $\mathbf{x}_i(0) \in \mathbb{R}^m$ for all $i\in\mathrm{V}$. 

             \medskip
          
      {\bf Flow}: For each $i\in \mathrm{V}$ and all $t\geq 0$, the $\mathbf{x}_i(t)$ is governed by   
\begin{align}\label{1.diminishing}
 \dot{\mathbf{x}}_i =K\Big( \sum_{j=1}^{n}\mathbf{W}_{ij}\big(\mathbf{x}_j-\mathbf{x}_i\big) \Big)+ \alpha(t)\Big(\mathbf{A}_i\mathbf{A}_i^\top\xb_i(t)-\mathbf{b}_i\mathbf{A}_i\Big),\ \  i\in\mathrm{V}.
\end{align}
\end{mybox}
\begin{theorem}\label{C2.3-thm1}
Let (C.III) hold with ${\rm rank}{(\mathbf{A})}=m$ so that the unique least squares solution of (\ref{LinearEquation}) is  $\mathbf{x}^\star=(\mathbf{A}^\top\mathbf{A})^{-1}\mathbf{A}\mathbf{b}$. Assume that Assumption \ref{ass1}   holds. 
Then    for any  initial value  $\mathbf{x}(0)\in \mathbb{R}^m\times\cdots \times \mathbb{R}^m$, there holds
\begin{align}
\lim_{t \to \infty}  \mathbf{x}_i(t)  =\mathbf{x}^\star
\end{align}
along  the Consensus + Diminishing Gradient Flow. 
\end{theorem}

Let $\sigm(\cdot)$ and $\sigsecm(\cdot)$ denote the smallest and the second smallest eigenvalue of a real symmetric matrix, respectively. For two functions $g,h:\R^{\ge t_0}\to\R^+$, we say $g(t)=\MO(h(t))$ if there exist $c>0$ and $\tau>t_0$ such that $g(t) \le c\cdot h(t)$ for all $t\ge\tau$.
 The following result holds. 

\begin{theorem}\label{C2.3-thm2}
Let (C.III) hold with ${\rm rank}{(\mathbf{A})}=m$ so that the unique least squares solution of (\ref{LinearEquation}) is  $\mathbf{x}^\star=(\mathbf{A}^\top\mathbf{A})^{-1}\mathbf{A}\mathbf{b}$. 
\begin{enumerate}[(i)]
\item Let $\alpha(t)=\mathcal{O}({\frac{1}{t}})$. Then along Consensus + Diminishing Gradient Flow, there holds for any $0<\epsilon<1$ that
$$\bigg\|\sum\limits_{i=1}^n \xb_i(t)/n-\mathbf{x}^\star\bigg\| = \mathcal{O}\bigg(\frac{1}{t^{\min(1-\epsilon,\frac{\sigm(\mathbf{A}^\top\mathbf{A})}{n})}}\bigg).$$
\item Let $\alpha(t)=\mathcal{O}({\frac{1}{t^\lambda}})$ for some $\lambda\in(0,1)$. Then along Consensus + Diminishing Gradient Flow, there holds  for any $0<\epsilon<\lambda$ that
$$
\bigg\|\sum\limits_{i=1}^n \xb_i(t)/n-\mathbf{x}^\star\bigg\| = \mathcal{O}\bigg(\frac{1}{t^{\lambda-\epsilon}}\bigg).
$$
\end{enumerate}
\end{theorem}

It is worth emphasizing that Theorem \ref{C2.3-thm2} reveals that $\alpha(t)=\mathcal{O}({\frac{1}{t}})$ leads to faster convergence for the Consensus + Diminishing Gradient Flow than the case $\alpha(t)=\mathcal{O}({\frac{1}{t^\lambda}})$ for $\lambda\in(0,1)$. The idea behind the proof is that the diminishing gradient will dominate the convergence of the overall flow, despite the consensus flow exhibiting linear convergence.

\subsection{Proof of Theorem \ref{C2.3-thm1}}
The proof mainly relies on the following technical lemma. 
\begin{lemma}\label{lem2}
Consider a continuously differentiable function $g:\R^{\ge t_0}\to\R^{\ge 0}$ for some $t_0>0$. If there exist continuous functions $\gamma:\R^{\ge t_0}\to\R^+$ and $\beta:\R^{\ge t_0}\to\R^+$ satisfying $\dot{g}(t)\le -\gamma(t)g(t)+\beta(t)$, then
$
g(t)\le e^{-\int_{t_0}^{t}\gamma(s)\mathrm{ds}}g(t_0)+\int_{t_0}^{t}e^{-\int_s^t \gamma(r)\mathrm{dr}}\beta(s)\mathrm{ds}.
$
Furthermore, if $\int_{t_0}^\infty \gamma(t)\mathrm{dt} =\infty$ holds, the following statements hold:
\begin{enumerate}[(i)]
\item $\lim\limits_{t\to\infty}\frac{\beta(t)}{\gamma(t)}=0$ implies $\lim\limits_{t\to\infty}g(t)=0$.
\item $\limsup\limits_{t\to\infty}\frac{\beta(t)}{\gamma(t)}<\infty$ implies that $\{g(t)\}_{t\geq t_0}$ is bounded.
\end{enumerate}
\end{lemma}
\noindent{\it Proof.}
The proof of the inequality of $g(t)$ follows from Gr\"{o}nwall's Inequality.
Now we prove two cases of $g(t)$ in the following.

\medskip

\noindent (i) Suppose the conditions $\int_{t_0}^\infty\gamma(t)\mathrm{dt}=\infty$ and $\lim\limits_{t\to\infty}\frac{\beta(t)}{\gamma(t)}=0$ hold. Evidently, the term $$u(t):=\exp(-\int_{t_0}^{t}\gamma(s)\mathrm{ds})g(0)$$ goes to zero as $t$ goes to infinity. Then let
$$k(t)=\int_{t_0}^{t}\exp(-\int_s^t \gamma(r)\mathrm{dr})\beta(s)\mathrm{ds}.$$
Since for a sufficiently small $\epsilon>0$, there exists $t^\ast>t_0$ such that $\frac{\beta(t)}{\gamma(t)}<\epsilon$ for all $t>t^\ast$. {Define $\xi:=\max\limits_{t_0\le t\le t^\ast}\frac{\beta(t)}{\gamma(t)}$. Then for all $t>t^\ast$, there holds
\begin{align*}
k(t)
&< \xi\int_{t_0}^{t^\ast}\mathrm{d}(\exp(-\int_s^t \gamma(r)\mathrm{dr}))+\epsilon\int_{t^\ast}^{t}\mathrm{d}(\exp(-\int_s^t \gamma(r)\mathrm{dr}))\\
&= \xi\exp(-\int_{t^\ast}^t \gamma(r)\mathrm{dr})(1-\exp(-\int_{t_0}^{t^\ast}\gamma(r)\mathrm{dr}))+\epsilon(1 - \exp(-\int_{t_0}^t \gamma(r)\mathrm{dr}))\\
&<\xi\exp(-\int_{t^\ast}^t \gamma(r)\mathrm{dr})+\epsilon.
\end{align*}
Since $\exp(-\int_{t^\ast}^t \gamma(r)\mathrm{dr})$ goes to zero as $t$ goes to infinity, one has $\lim\limits_{t\to\infty}k(t)=0$.} Then we have $\lim\limits_{t\to\infty}g(t)=0$.\\
\vspace{0.5em}

\noindent(ii) Suppose $$
\int_{t_0}^\infty\gamma(t)\mathrm{dt}=\infty; \ \ \limsup\limits_{t\to\infty}\frac{\beta(t)}{\gamma(t)}<\infty. 
$$ Then {there exist $B>0$ and $\hat{t}>t_0$ such that} $$\frac{\beta(t)}{\gamma(t)}<B$$ for all $t>\hat{t}$. Similarly, the limit of the term $$u(t)=\exp(-\int_{t_0}^{t}\gamma(s)\mathrm{ds})g(0)$$ is zero as $t$ goes to infinity, i.e., given $B>0$, there exists $t_u>t_0$ such that $u(t)<B$ for all $t>t_u$. Also we have $$k(t) < B\int_{t_0}^{t}\exp(-\int_s^t \gamma(r)\mathrm{dr})\gamma(s)\mathrm{ds}<B$$ for $t>\hat{t}$. Let $t_M:=\max\{\hat{t},t_u\}$. Hence, $g(t)<2B$ for $t>t_M$. Since $g(t)$ is continuous, we have $g(t)<\max\{B_1,2B\}$ for all $t\ge t_0$, where $B_1=\max\limits_{t_0\le t \le t_M}g(t)$, i.e., $\{g(t)\}_{t\geq t_0}$ is bounded. \hfill$\square$

\medskip

Now we proceed to prove the desired theorem. The proof starts by showing that $\xb(t)$ is bounded. Consider $$
Q_K(\xb,t) = \xb^\top\Mb(t)\xb= K\sum\limits_{\{i,j\}\in\mathrm{E}}\mathbf{W}_{ij}\|\xb_j-\xb_i\|^2+\alpha(t)\sum\limits_{i=1}^{N}|\mathbf{A}_i^\top\xb_i|^2.$$
Then
clearly $Q_K(\xb,t)\ge 0$ and the equality holds only if $\xb_i=\xb_j$ for any $i,j$ and $\mathbf{A}_i^\top\xb_i=0$ for all $i$. Because $\rank(\mathbf{A})=m$ by hypothesis, there does not exist $\xb\neq 0$ such that $Q_K(\xb,t)=0$, i.e., $Q_K(\xb,t)>0$ for $\xb\neq 0$. Therefore, $\Mb(t)$ is positive-definite for all $t$. Similarly, $\mathbf{P}:=\mathbf{L}_{\mathrm{G}}\otimes\Ib_m+\tilde{\mathbf{A}}$ is also positive-definite, where $\tilde{\mathbf{A}} = \diag\big(\mathbf{A}_1\mathbf{A}_1^\top,\dots,\mathbf{A}_n\mathbf{A}_n^\top\big)$.

We can conclude now 
\begin{align*}
Q_K(\xb,t)& \ge \alpha(t)\xb^\top \mathbf{P}\xb \\
&\ge \alpha(t)\sigm(\mathbf{P})\|\xb\|^2
\end{align*}
for any $\xb$ and all $t\ge 0$. Let $h(t)=\|\xb(t)\|^2$. Then
\begin{align*}
\frac{\mathrm{d}}{\mathrm{dt}}h(t)
&\le -2\alpha(t)\sigm(\mathbf{P})\|\xb(t)\|^2+2\alpha(t)\|\xb(t)\|\|\mathbf{b}_\mathbf{A}\|
\end{align*}
for $t\ge 0$, where $\mathbf{b}_\mathbf{A} = [
\mathbf{b}_1\mathbf{A}_1^\top\ \cdots\ \mathbf{b}_n\mathbf{A}_n^\top
]^\top.$ Consider
\begin{align}
\quad\frac{\mathrm{d}}{\mathrm{dt}}\sqrt{h(t)} 
\le -\alpha(t)\sigm(\mathbf{P})\sqrt{h(t)}+\alpha(t)\|\mathbf{b}_\mathbf{A}\|,\ t\ge 0. \label{eq:bounded_state_proved}
\end{align}
By Lemma \ref{lem2} (ii), identifying $g(t)$ with $\sqrt{h(t)}$, we have that $\sqrt{h(t)}=\|\xb(t)\|$ is bounded for $t\ge 0$. Due to the continuity of $\xb(t)$, $\|\xb(t)\|$ is bounded for all $t\ge 0$.

For the second step of the proof, we first denote $\bar{\xb}(t) := \frac{1}{n}\sum\limits_{i=1}^{n}\xb_i(t)$ and $\bar{\xb}^\diamond(t) := \mathbf{1}_n\otimes\bar{\xb}(t)$. By simple calculation, one can show
\begin{align}
 \frac{\mathrm{d}}{\mathrm{dt}}\|\xb(t)-\bar{\xb}^\diamond(t)\|^2&= 2\langle\xb(t)-\bar{\xb}^\diamond(t),\ \dot{\xb}(t)-\dot{\bar{\xb}}^\diamond(t)\rangle \notag\\
&= 2\langle\xb(t)-\bar{\xb}^\diamond(t),-K(\mathbf{L}_{\mathrm{G}}\otimes\Ib_m)(\xb(t)-\bar{\xb}^\diamond(t))\rangle + \beta(t) \notag\\
&\le -2\sigsecm(\mathbf{L}_{\mathrm{G}}) K\|\xb(t)-\bar{\xb}^\diamond(t)\|^2+\beta(t),\label{eq:consensus_inequality}
\end{align}
where $\mathbf{b}_\mathbf{A} = [
\mathbf{b}_1\mathbf{A}_1^\top\ \cdots\ \mathbf{b}_n\mathbf{A}_n^\top
]^\top$, $f_i(a)=|\mathbf{A}_i^\top a -\mathbf{b}_i|^2$, and 
$\beta(t)=2\alpha(t)\langle\xb(t)-\bar{\xb}^\diamond(t),\mathbf{b}_\mathbf{A} -\tilde{\mathbf{A}}\xb(t)+\mathbf{1}_N\otimes(\frac{1}{2n}\sum\limits_{i=1}^{n}\nabla f_i(\xb_i(t)))\rangle.
$
 
We know that $\lim\limits_{t\to\infty}\beta(t)=0$ from Assumption \ref{ass1} and the fact that $\|\mathbf{x}(t)\|$ is bounded. By Lemma \ref{lem2} (i), $\lim\limits_{t\to\infty}\|\xb(t)-\bar{\xb}^\diamond(t)\|^2=0$.

Now we turn to the last step of the proof and analyze the relationship between $\bar{\xb}(t)$ and the optimal point $\mathbf{x}^\star$. Define
$$\omega(t)=\frac{\alpha(t)}{n}\Big\langle\bar{\xb}(t)-\mathbf{x}^\star,\nabla f(\bar{\xb}(t))-\sum\limits_{i=1}^{n}\nabla f_i(\xb_i(t))\Big\rangle.$$
It is easy to verify $f(\cdot)=\sum_{i=1}^n|\mathbf{A}_i^\top a -\mathbf{b}_i|^2$ is $2\sigm(\mathbf{A}^\top\mathbf{A})$-strongly convex under the condition C. (III) of the linear equation and ${\rm rank}{(\mathbf{A})}=m$. There holds

\begin{align}
  \frac{\mathrm{d}}{\mathrm{dt}}\|\bar{\xb}(t)-\mathbf{x}^\star\|^2& = 2\langle\bar{\xb}(t)-\mathbf{x}^\star,\dot{\bar{\xb}}(t)\rangle  \notag \\
&= -\frac{\alpha(t)}{n}\langle\bar{\xb}(t)-\mathbf{x}^\star,\nabla f(\bar{\xb}(t))\rangle+\omega(t)\notag\\
&\le  -\frac{\alpha(t)}{n}(f(\bar{\xb}(t))-f(\mathbf{x}^\star)+\sigm(\mathbf{A}^\top\mathbf{A})\|\bar{\xb}(t)-\mathbf{x}^\star\|^2)  + \omega(t)  \nonumber \\
&\le -\frac{2\sigm(\mathbf{A}^\top\mathbf{A})\alpha(t)}{n}\|\bar{\xb}(t)-\mathbf{x}^\star\|^2 + \omega(t).  \label{eq:diff_xbar_yast1}
\end{align}
Since $\lim\limits_{t\to\infty}(\bar{\xb}(t)-\xb_i(t))=0$, namely $$
\lim\limits_{t\to\infty}(\nabla f(\bar{\xb}(t))-\sum\limits_{i=1}^{n}\nabla f_i(\xb_i(t)))=0,
$$
we have $$
\lim\limits_{t\to\infty}\frac{\omega(t)}{\alpha(t)}=\frac{1}{n}\lim\limits_{t\to\infty}\langle\bar{\xb}(t)-\mathbf{x}^\star,\nabla f(\bar{\xb}(t))-\sum\limits_{i=1}^{n}\nabla f_i(\xb_i(t))\rangle=0$$ by the boundedness of $\left\|\xb(t)\right\|$. Therefore, it holds 
$$\lim\limits_{t\to\infty}\|\bar{\xb}(t)-\mathbf{x}^\star\|^2=0
$$ by   Lemma \ref{lem2} (i), which completes the proof.

\subsection{Proof of Theorem \ref{C2.3-thm2}}

We continue to use the definitions of $\beta(t),\bar{\xb}(t),\bar{\xb}^\diamond(t),\omega(t)$ in the previous proof. The proof will rely on the following technical lemma. 

{
\begin{lemma}\label{lem:int_bound}
Let $\mu,\lambda,\theta,t_0>0$. Then
\begin{equation}\label{eq:lem7_1}
\int_{t_0^\theta}^{t^\theta} \MO\bigg(\frac{e^{\mu s}}{s^\lambda}\bigg)\mathrm{ds} = \MO\bigg(\frac{e^{\mu t^\theta}}{t^{\lambda\theta}}\bigg)
\end{equation}
for $t\ge t_0$. Furthermore, for any $\mu^\ast>0$ and $0<\lambda_m\le\lambda_M$, there exist $q>0,T>t_0$ such that for $\mu=\mu^\ast$ and all $\lambda_m\le\lambda\le\lambda_M$, the inequality
$$\int_{t_0}^t \frac{e^{\mu s}}{s^\lambda}\mathrm{ds} < \frac{qe^{\mu t}}{t^\lambda}$$
holds for all $t\ge T$. 
\end{lemma}
\noindent{\it Proof.} 
Introduce $\phi\in(0,\mu)$ and define $\tau=\frac{\lambda}{\mu-\phi}$. Then it can be easily shown for $t^\theta>\tau$, there holds
\begin{align}
\int_{t_0^\theta}^{t^\theta} \frac{e^{\mu s}}{s^\lambda}\mathrm{ds} &= \int_{t_0^\theta}^{\tau} \frac{e^{\mu s}}{s^\lambda}\mathrm{ds} + \int_{\tau}^{t^\theta} \frac{e^{\mu s}}{s^\lambda}\mathrm{ds} \notag\\
&\le \int_{t_0^\theta}^{\tau} \frac{e^{\mu s}}{s^\lambda}\mathrm{ds} + \int_{\tau}^{t^\theta} \bigg(\frac{1}{\phi}\big(\mu-\frac{\lambda}{s}\big)\bigg)\frac{e^{\mu s}}{s^\lambda}\mathrm{ds} \notag\\
&\le \int_{t_0^\theta}^{\tau} \frac{e^{\mu s}}{s^\lambda}\mathrm{ds} + \int_{\tau}^{t^\theta} \frac{\mathrm{d}}{\mathrm{ds}}\frac{e^{\mu s}}{\phi s^\lambda}\notag\\
&= \frac{e^{\mu t^\theta}}{\phi t^{\lambda\theta}} + \int_{t_0^\theta}^{\tau} \frac{e^{\mu s}}{s^\lambda}\mathrm{ds} - \frac{e^{\mu \tau}}{\phi \tau^\lambda}.\label{eq:lem7_2}
\end{align}
Clearly, $C:=\int_{t_0^\theta}^{\tau} \frac{e^{\mu s}}{s^\lambda}\mathrm{ds} - \frac{e^{\mu \tau}}{\phi \tau^\lambda}$ is a constant. This completes the proof of (\ref{eq:lem7_1}).
	
Further, we impose an additional assumption that $\theta=1$ and $\phi\in(0,\mu)$ is fixed so that $\tau= \frac{\lambda}{\mu-\phi}\ge\frac{\lambda_m}{\mu^\ast-\phi}>1$. Note that such a choice of $\phi$ only depends on $\mu^\ast$ and $\lambda_m$. We first suppose $t_0<1$. Then it is evident that
\begin{align}
C=\int_{t_0}^{\tau} \frac{e^{\mu s}}{s^\lambda}\mathrm{ds} - \frac{e^{\mu \tau}}{\phi \tau^\lambda}
\le  \int_{t_0}^{1} \frac{e^{\mu s}}{s^\lambda}\mathrm{ds} + \int_{1}^{\tau} \frac{e^{\mu s}}{s^\lambda}\mathrm{ds}.\label{eq:lem7_proof1}
\end{align}
For $s\in(0,1)$ and $s>1$, there holds $1/s^{\lambda}\le1/s^{\lambda_M}$ and $1/s^{\lambda}\le1$, respectively. Then it follows from (\ref{eq:lem7_proof1}) that
\begin{align}
C\le\int_{t_0}^{1} \frac{e^{\mu^\ast s}}{s^{\lambda_M}}\mathrm{ds} + \int_{1}^{\frac{\lambda_M}{\mu^\ast-\phi}} e^{\mu^\ast s}\mathrm{ds}=:C_M.\label{eq:lem7_3}
\end{align}
As seen from (\ref{eq:lem7_3}), $C_M$ depends only on $\mu^\ast,\lambda_m$ and $\lambda_M$. By (\ref{eq:lem7_2}) and (\ref{eq:lem7_3}), we have
\begin{align}
\int_{t_0}^t \frac{e^{\mu s}}{s^\lambda}\mathrm{ds} \le \frac{e^{\mu t}}{\phi t^\lambda} + C_M.\label{eq:lem7_4}
\end{align}
Evidently, $e^{\mu t}/t^\lambda$ monotonically goes to infinity over $t\in(\frac{\lambda_M}{\mu^\ast},\infty)$ as $t$ goes to infinity. Thus, we can construct $T\ge\max(\frac{\lambda_M}{\mu^\ast},1)$ such that
\begin{align}
\frac{e^{\mu T}}{T^\lambda}\ge\frac{e^{\mu^\ast T}}{T^{\lambda_M}}\ge  C_M.\label{eq:lem7_5}
\end{align}
It is worth noting from (\ref{eq:lem7_5}) that the construction of such $T$ is only dependent of $\mu^\ast,\lambda_M,C_M$, and thereby $\mu^\ast,\lambda_m,\lambda_M$ in total. Based on (\ref{eq:lem7_4}) and (\ref{eq:lem7_5}), it can be concluded
$$\int_{t_0}^t \frac{e^{\mu s}}{s^\lambda}\mathrm{ds} \le \bigg(1+\frac{1}{\phi}\bigg) \frac{e^{\mu t}}{t^\lambda}$$
for all $t \ge T$. We let $q=1+ 1/\phi$ that only depends on $\phi$, and thereby $\mu^\ast,\lambda_m$. The same conclusion can be shown to hold for $t_0\ge 1$. This completes the proof.\hfill$\square$

\medskip

Now we are ready to present the proof of Theorem \ref{C2.3-thm2}.

\noindent (i) Let $\alpha(t)=\MO(\frac{1}{t})$. Due to the boundedness of $\|\xb(t)\|$ proved by (\ref{eq:bounded_state_proved}), there exist $c_\beta,M_0>0$ such that
\begin{align}
\beta(t) &\le c_\beta t^{-1}\|\xb(t)-\bar{\xb}^\diamond(t)\|\label{eq:beta_relations}\\
&\le c_\beta M_0 t^{-1}\label{eq:bounded_beta}
\end{align}
for all $t>t_0$.
By applying Lemma \ref{lem2} to (\ref{eq:consensus_inequality}) and based on (\ref{eq:bounded_beta}), one has for all $t>t_0$
\begin{equation}\label{eq:consensus_ineq2}
\begin{aligned}
&\quad \|\xb(t)-\bar{\xb}^\diamond(t)\|^2  \le c_0 e^{-2\sigsecm(\mathbf{L}_{\mathrm{G}})Kt} +  c_\beta M_0\int_{t_0}^t \frac{e^{2\sigsecm(\mathbf{L}_{\mathrm{G}}) K(s-t)}}{s} \mathrm{ds}
\end{aligned}
\end{equation}
with $c_0=\|\xb(t_0)-\bar{\xb}^\diamond(t_0)\|^2$.
Clearly, (\ref{eq:consensus_ineq2}) with Lemma \ref{lem:int_bound} yields that there exist $q>0,T_1>t_0$ satisfying
\begin{equation}\label{eq:consensus_ineq_results}
\|\xb(t)-\bar{\xb}^\diamond(t)\|^2 \le c_0 e^{-2\sigsecm(\mathbf{L}_{\mathrm{G}})Kt} + M_0c_\beta q t^{-1}
\end{equation}
for all $t\ge T_1$. Let $\bar{M}=\max(M_0, 1)$. It is evident that $\bar{M}\ge \bar{M}^e$ for all $0<e\le 1$. Introduce $T_2 \ge 2c_\beta q$ satisfying $c_0 e^{-2\sigsecm(\mathbf{L}_{\mathrm{G}})Kt} \le (2 c_\beta q t^{-1})^2\bar{M}/2$  for all $t\ge T_2$. Then it follows from (\ref{eq:consensus_ineq_results}) that
\begin{align}
\|\xb(t)-\bar{\xb}^\diamond(t)\|^2 \le 2 c_\beta q t^{-1}\bar{M}\label{eq:new_bound1}
\end{align}
for all $t\ge T:=\max(T_1,T_2)$.
It can be noticed that (\ref{eq:beta_relations}) shows $\beta(t)$ is bounded by a function of $\|\xb(t)-\bar{\xb}^\diamond(t)\|$. Hence (\ref{eq:new_bound1}) leads to a tighter bound of $\beta(t)$ than (\ref{eq:bounded_beta}):
$ \beta(t) = \MO(t^{-\frac{3}{2}}).$
In detail, one has from (\ref{eq:beta_relations}) and (\ref{eq:new_bound1})
\begin{align}
\beta(t) \le c_\beta (2c_\beta q)^{\frac{1}{2}} t^{-\frac{3}{2}}\bar{M}^{\frac{1}{2}}\le c_\beta (2c_\beta q)^{\frac{1}{2}} t^{-\frac{3}{2}}\bar{M}\label{eq:new_bound2}
\end{align}
for all $t\ge T$. Again we apply Lemma \ref{lem:int_bound} and Lemma \ref{lem2} to (\ref{eq:consensus_inequality}) and based on (\ref{eq:new_bound2}), we have
\begin{equation}\label{eq:new_bound3}
\|\xb(t)-\bar{\xb}^\diamond(t)\|^2 \le c_0 e^{-2\sigsecm(\mathbf{L}_{\mathrm{G}})Kt} + \frac{\bar{M}}{2} (2c_\beta q t^{-1})^{\frac{3}{2}}
\end{equation}
for all $t\ge T$. 
Thus by (\ref{eq:new_bound3}) and the definition of $T$, the following inequality also holds for all $t\ge T$
\begin{align}
\|\xb(t)-\bar{\xb}^\diamond(t)\|^2& \le \frac{\bar{M}}{2} (2c_\beta q t^{-1})^2+\frac{\bar{M}}{2} (2c_\beta q t^{-1})^{\frac{3}{2}}\nonumber\\
&\le(2 c_\beta q t^{-1})^{\frac{3}{2}}\bar{M}\nonumber
\end{align}
Based on (\ref{eq:beta_relations}), by recursively applying Lemma \ref{lem:int_bound} and Lemma \ref{lem2} on (\ref{eq:consensus_inequality}) with constantly updated upper bounds of $\beta(t)$ initialized by (\ref{eq:bounded_beta}), we can obtain a sequence of bounds on $\|\xb(t)-\bar{\xb}^\diamond(t)\|^2$ as following:
\begin{align}
\|\xb(t)-\bar{\xb}^\diamond(t)\|^2 \le (2 c_\beta q t^{-1})^{a_r}\bar{M} ,\ r=1,2,\dots \label{eq:bounds_seq1}
\end{align}
for all $t\ge T$,
where
$
a_{r+1} = \frac{1}{2} a_r + 1,\ a_1 = 1.
$
Such $q,T$ are well defined by letting $\mu^\ast=2\sigsecm(\mathbf{L}_{\mathrm{G}})K,\lambda_m=1,\lambda_M=2$ in Lemma \ref{lem:int_bound}. Clearly, $a_r$ in (\ref{eq:bounds_seq1}) monotonically goes to $2$ as $r$ go to infinity and $1\le a_r <2$ for all $r$. Then there holds
\begin{equation}\label{eq:consensus_ineq_results2}
\|\xb(t)-\bar{\xb}^\diamond(t)\|^2 = \MO(t^{-2}).
\end{equation}
From the Cauchy--Schwarz inequality and (\ref{eq:consensus_ineq_results2})
\begin{align}
\omega(t) &= \frac{2\alpha(t)}{n}(\bar{\xb}(t)-\mathbf{x}^\star)^\top\sum\limits_{i=1}^n \mathbf{A}_i\mathbf{A}_i^\top(\bar{\xb}(t)-\xb_i(t)) \notag\\
&\le \rho\alpha(t)\|\bar{\xb}(t)-\mathbf{x}^\star\|\|\xb(t)-\bar{\xb}^\diamond(t)\| \notag\\
&=\MO\big(t^{-2}\|\bar{\xb}(t)-\mathbf{x}^\star\|\big), \label{eq:omega_eq1}
\end{align}
where
$\rho:=\max\{2n^{-\frac{1}{2}}\|\mathbf{A}_i\|^2:i\in\mathrm{V}\}.$
{We apply Lemma \ref{lem2} to (\ref{eq:diff_xbar_yast1}) using the bound in (\ref{eq:omega_eq1}) and obtain
\begin{align}
\|\bar{\xb}(t)-\mathbf{x}^\star\|^2&=\MO\bigg(t^{-\frac{2\sigm(\mathbf{A}^\top\mathbf{A})}{n}}\bigg)+\MO\bigg(t^{-\frac{2\sigm(\mathbf{A}^\top\mathbf{A})}{n}}\bigg)\notag\\
&\ \ \ \ \cdot\int_{t_0}^t \MO\bigg(s^{\frac{2\sigm(\mathbf{A}^\top\mathbf{A})}{n}-2}\cdot\|\bar{\xb}(s)-\mathbf{x}^\star\|\bigg)\mathrm{ds}.\label{eq:integral_cases}
\end{align}
Depending on whether
$s^{\frac{2\sigm(\mathbf{A}^\top\mathbf{A})}{n}-2}\cdot\|\bar{\xb}(s)-\mathbf{x}^\star\|=\MO(s^{-1}),$
the integral part in (\ref{eq:integral_cases}) falls into two different function classes. Therefore, we will discuss the bound of $\|\bar{\xb}(t)-\mathbf{x}^\star\|^2$ in two cases (a) and (b).

\medskip
\noindent (a) We assume $\sigm(\mathbf{A}^\top\mathbf{A})\neq n$. Define a set $\mU\subset[1,2)$ with
$$ \mU := \big\{\sum_{i=1}^{r}\big(\frac{1}{2}\big)^{i-1}:r=1,2,\dots\big\}\cup\big\{2\big\}.
$$
We will see the proof of (a) can be achieved under two complementary scenarios.

\noindent [{\bf Scenario 1}] Suppose $\frac{2\sigm(\mathbf{A}^\top\mathbf{A})}{n}\in\R^+\setminus\mU$. From (\ref{eq:integral_cases}) with the fact $\|\bar{\xb}(t)-\mathbf{x}^\star\|=\MO(1)$
\begin{equation}
\|\bar{\xb}(t)-\mathbf{x}^\star\|^2=  \MO\big(t^{-\frac{2\sigm(\mathbf{A}^\top\mathbf{A})}{n}}+t^{-1}\big).\label{eq:1_t_convergence_rate1}
\end{equation}
Define two sequences $\{b_r\}_{r=1,2,\dots}$ and $\{\hat{b}_r\}_{r=1,2,\dots}$ with
$$b_{r+1} = \frac{1}{2}b_r-1,\ b_1=-\frac{2\sigm(\mathbf{A}^\top\mathbf{A})}{n}$$ and 
$$
\hat{b}_{r+1} = \frac{1}{2}\hat{b}_r-1,\ \hat{b}_1=-1.
$$
Direct verification shows
$$
b_r \neq -\frac{2\sigm(\mathbf{A}^\top\mathbf{A})}{n},\ \forall r\ge 2
$$ and $$
\hat{b}_r \neq -\frac{2\sigm(\mathbf{A}^\top\mathbf{A})}{n},\ \forall r\ge 1. 
$$
It is evident that they guarantee that no integral of $\MO(s^{-1})$ arises the following iteration process. Clearly
\begin{align}
\|\bar{\xb}(t)-\mathbf{x}^\star\|^2&\overset{\rm a)}{=}\MO\bigg(t^{-\frac{2\sigm(\mathbf{A}^\top\mathbf{A})}{n}}\bigg)+\MO\bigg(t^{-\frac{2\sigm(\Hb^\top\Hb)}{n}}\bigg)\notag\\
&\quad\cdot\int_{t_0}^t \MO\bigg(s^{\frac{2\sigm(\mathbf{A}^\top\mathbf{A})}{n}-2}\cdot\big(s^{-\frac{\sigm(\mathbf{A}^\top\mathbf{A})}{n}}+s^{-\frac{1}{2}}\big) \bigg)\mathrm{ds}\notag\\
&\overset{\rm b)}{=}\MO\bigg(t^{-\frac{2\sigm(\mathbf{A}^\top\mathbf{A})}{n}}+\bigg|\frac{\sigm(\mathbf{A}^\top\mathbf{A})}{n}-1\bigg|^{-1}\cdot\notag\\
&\quad\quad t^{-\frac{\sigm(\mathbf{A}^\top\mathbf{A})}{n}-1}+\bigg|\frac{2\sigm(\mathbf{A}^\top\mathbf{A})}{n}-\frac{3}{2}\bigg|^{-1}t^{-\frac{3}{2}}\bigg),\label{eq:demo1}
\end{align}
where a) comes from (\ref{eq:integral_cases}) and (\ref{eq:1_t_convergence_rate1}), and b) is obtained by direct calculation. We apply a sufficiently large positive integer $\zeta$ of the recursions as from (\ref{eq:1_t_convergence_rate1}) to (\ref{eq:demo1}) and obtain the following bound:
\begin{align}
&\quad\|\bar{\xb}(t)-\mathbf{x}^\star\|^2\notag\\
&=\MO\bigg(t^{b_1}+\sum\limits_{r=2}^\zeta\prod\limits_{l=2}^r \bigg|b_l+\frac{2\sigm(\mathbf{A}^\top\mathbf{A})}{n}\bigg|^{-1}t^{b_r}\notag\\
&\quad\quad+\prod\limits_{l=2}^\zeta \bigg|\hat{b}_l+\frac{2\sigm(\mathbf{A}^\top\mathbf{A})}{n}\bigg|^{-1}t^{\hat{b}_\zeta}\bigg).\label{eq:caseA_mid}
\end{align}
Next we show that $b_1>b_2>\dots$ if $b_1>-2$, and $b_1<b_2<\dots<-2$ otherwise. We first suppose $b_r>-2$. Then it is clear that both $b_{r+1}-b_r<0$ and $b_{r+1} > -2$ holds. Hence, if $b_1>-2$, $b_r$ is a strictly decreasing sequence and asymptotically goes to $-2$. Similarly, it can be shown that $b_r$ is a strictly increasing sequence and goes to $-2$ if $b_1<-2$. Therefore, if $b_1>-2$, then with (\ref{eq:caseA_mid}) we have
$\|\bar{\xb}(t)-\mathbf{x}^\star\|^2=\MO(t^{b_1})$. Otherwise, $\|\bar{\xb}(t)-\mathbf{x}^\star\|^2=\MO(t^{\hat{b}_\zeta})$. Due to the arbitrariness of $\zeta$, $\epsilon=\hat{b}_\zeta+2$ can be sufficiently close to zero. In conclusion, one has for any $0<\epsilon<2$, there holds
\begin{align}
\|\bar{\xb}(t)-\mathbf{x}^\star\|^2
=\MO\big(t^{\max(-\frac{2\sigm(\mathbf{A}^\top\mathbf{A})}{n},\epsilon-2)}\big).\label{eq:results_caseA}
\end{align}
\noindent [ {\bf Scenario 2}] Suppose $\frac{2\sigm(\mathbf{A}^\top\mathbf{A})}{n}\in \mU$. For ease of presentation, we define $\hat{b}_0 = 0$. Then there exists $r^\ast\in\{1,2,\dots\}$ such that
$\hat{b}_{r^\ast-1}=2-\frac{4\sigm(\mathbf{A}^\top\mathbf{A})}{n}$ and $\hat{b}_{r^\ast}=-\frac{2\sigm(\mathbf{A}^\top\mathbf{A})}{n}$.
Similar to the process of obtaining (\ref{eq:results_caseA}), we apply $r^\ast$ rounds of iterations based on (\ref{eq:integral_cases}), and arrive at
\begin{align}
&\|\bar{\xb}(t)-\mathbf{x}^\star\|^2= \MO\bigg(\sum\limits_{r=1}^{r^\ast} t^{b_r}\bigg) + \MO\bigg(t^{-\frac{2\sigm(\mathbf{A}^\top\mathbf{A})}{n}}\bigg)\notag\\
&\quad \cdot\int_{t_0}^t \MO\bigg(s^{\frac{2\sigm(\mathbf{A}^\top\mathbf{A})}{n}-2}\cdot s^{\frac{1}{2}\hat{b}_{r^\ast-1}}\bigg)\mathrm{ds}\notag\\
&= \MO\bigg(\sum\limits_{r=1}^{r^\ast} t^{b_r}+t^{-\frac{2\sigm(\mathbf{A}^\top\mathbf{A})}{n}}\log t\bigg).\label{eq:r_star_stop1}
\end{align}
Noticing the fact that the scenario hypothesis $\frac{2\sigm(\mathbf{A}^\top\mathbf{A})}{n}\in[1,2)$, we claim that there exists
$\delta\in(0,2-2\sigm(\mathbf{A}^\top\mathbf{A})/n)$
such that
\begin{equation}\label{eq:bigo_relations}
\log t = \MO(t^\delta).
\end{equation}
Then it follows (\ref{eq:r_star_stop1}) and (\ref{eq:bigo_relations})
\begin{equation}\label{eq:r_star_continue1}
\|\bar{\xb}(t)-\mathbf{x}^\star\|^2=\MO\bigg(\sum\limits_{r=1}^{r^\ast} t^{b_r}+t^{\delta-\frac{2\sigm(\mathbf{A}^\top\mathbf{A})}{n}}\bigg).
\end{equation}
Define a sequence $\{d_r\}_{r=1,2,\dots}$ with
$ d_{r+1} = \frac{1}{2}d_r-1,\ d_0=\delta-\frac{2\sigm(\mathbf{A}^\top\mathbf{A})}{n}.$
Then it can be easily verified that
\begin{equation}\label{eq:guarantee_no_log1}
d_1<-2\sigm(\mathbf{A}^\top\mathbf{A})/n<d_0,
\end{equation}
which implies that there is no element in $\{d_r\}_{r=1,2,\dots}$ equal to $-\frac{2\sigm(\mathbf{A}^\top\mathbf{A})}{n}$. Now we continue the iteration from (\ref{eq:r_star_continue1}), during which process (\ref{eq:guarantee_no_log1}) guarantees no integral of $\MO(s^{-1})$ arises. With any sufficiently large $\zeta$, $\zeta$ iterations indicate that the following bound holds
\begin{align}
\|\bar{\xb}(t)-\mathbf{x}^\star\|^2=\MO\bigg(\sum\limits_{r=1}^{\zeta+r^\ast} t^{b_r}+t^{d_\zeta}\bigg)=\MO\bigg(t^{-\frac{2\sigm(\mathbf{A}^\top\mathbf{A})}{n}}\bigg).\label{eq:results_caseC}
\end{align}

{\noindent (b) We assume $\sigm(\mathbf{A}^\top\mathbf{A})=n$. Similarly, (\ref{eq:integral_cases}) gives
\begin{equation}\label{eq:1_t_convergence_rate1_caseB}
\|\bar{\xb}(t)-\mathbf{x}^\star\|^2 =\MO (t^{-2}+t^{-1}).
\end{equation}
Starting from (\ref{eq:1_t_convergence_rate1_caseB}) and based on (\ref{eq:integral_cases}), we obtain
\begin{align}
\|\bar{\xb}(t)-\mathbf{x}^\star\|^2&=\MO\big(t^{-2}\big)+\MO\big(t^{-2}\big)\int_{t_0}^t\MO\big(s^{-1}+s^{-\frac{1}{2}}\big)\mathrm{ds}          \notag\\
&= \MO\big(t^{-2}\big)+\MO\big(t^{-2}\log t\big)+\MO\big(t^{-\frac{3}{2}}\big).  \label{eq:demo2}
\end{align}
Again, we repeat the process from (\ref{eq:1_t_convergence_rate1_caseB}) to (\ref{eq:demo2}) recursively for $\zeta>0$ times and obtain
\begin{align}
&\|\bar{\xb}(t)-\mathbf{x}^\star\|^2\notag\\
&=\MO\bigg(t^{-2}+t^{-2}\sum\limits_{r=1}^\zeta (\log t)^{-\hat{b}_r} + t^{\hat{b}_\zeta}\bigg)\notag\\
&=\MO\bigg(t^{-2}\bigg(\sum\limits_{r=1}^\zeta (\log t)^{-\hat{b}_r} + t^{\hat{b}_\zeta+2}\bigg)\bigg).\label{eq:results_caseB}
\end{align}
Since $\sum\limits_{r=1}^\zeta(\log t)^{-\hat{b}_r}=\MO(t^{\hat{b}_\zeta+2})$ for any $\zeta>0$, we have from (\ref{eq:results_caseB})
\begin{align}
\|\bar{\xb}(t)-\mathbf{x}^\star\|^2=\MO(t^{\hat{b}_\zeta})=\MO(t^{\epsilon-2}),\label{eq:results_caseD}
\end{align}
for any sufficiently small $\epsilon>0$. In conclusion, the proof of (i) can be achieved by (\ref{eq:results_caseA}), (\ref{eq:results_caseC}) and (\ref{eq:results_caseD}).}}


\medskip
\noindent (ii) Let $\alpha(t)=\MO(\frac{1}{t^{\lambda}})$. Next we will apply the similar method in (\ref{eq:beta_relations})-(\ref{eq:consensus_ineq_results2}) to the analysis of this case, while omitting the coefficients for simplicity. Immediately there holds
\begin{equation}\label{eq:beta_bound_theta}
\beta(t)=\MO(t^{-\lambda}).
\end{equation}
Starting from (\ref{eq:beta_bound_theta}), similar recursive applications of Lemma \ref{lem:int_bound} and Lemma \ref{lem2} to (\ref{eq:consensus_inequality}) result in
\begin{align}
\|\xb(t)-\bar{\xb}^\diamond(t)\|^2 &= \int_{t_0}^t\MO \bigg(\frac{e^{2\sigsecm(\Lb_{\mathrm{G}}) K(s-t)}}{s^\lambda}\bigg) \mathrm{ds} = \MO\bigg(\frac{1}{t^\lambda}\bigg)\notag\\
\|\xb(t)-\bar{\xb}^\diamond(t)\|^2 &= \int_{t_0}^t\MO \bigg(\frac{e^{2\sigsecm(\Lb_{\mathrm{G}}) K(s-t)}}{s^{\frac{3}{2}\lambda}}\bigg) \mathrm{ds} = \MO\bigg(\frac{1}{t^{\frac{3}{2}\lambda}}\bigg)\notag\\
&\cdots\notag\\
\|\xb(t)-\bar{\xb}^\diamond(t)\|^2 &= \MO\bigg(\frac{1}{t^{2\lambda}}\bigg).\label{eq:consensus_ineq_results2_theta}
\end{align}
It follows from (\ref{eq:consensus_ineq_results2_theta}) and the fact $\|\bar{\xb}(t)-\mathbf{x}^\star\|=\MO(1)$ that
\begin{equation}\label{eq:omega_bound_theta}
\omega(t) = \MO\big(\alpha(t)\|\xb(t)-\bar{\xb}^\diamond(t)\|\|\bar{\xb}(t)-\mathbf{x}^\star\|\big) = \MO(t^{-2\lambda}).
\end{equation}
With (\ref{eq:omega_bound_theta}) inserted in (\ref{eq:diff_xbar_yast1}), Lemma \ref{lem2} and simple change of variables {yield}
\begin{align}
\|\bar{\xb}(t)-\yb^\ast\|^2
&= \int_{t_0}^t \MO\bigg(\frac{e^{\frac{2\sigm(\mathbf{A}^\top\mathbf{A})}{n(1-\lambda)}(s^{1-\lambda}-t^{1-\lambda})}}{s^{2\lambda}}\bigg)\mathrm{ds}\notag\\
&= \int_{t_0^{1-\lambda}}^{t^{1-\lambda}} \MO\bigg(\frac{e^{\frac{2\sigm(\mathbf{A}^\top\mathbf{A})}{n(1-\lambda)}(s-t^{1-\lambda})}}{s^{\frac{\lambda}{1-\lambda}}}\bigg)\mathrm{ds}.\label{eq:integral_transformed}
\end{align}
Clearly, one obtains by applying Lemma \ref{lem:int_bound} to (\ref{eq:integral_transformed})
\begin{equation}\label{eq:theta_case_initialize}
\|\bar{\xb}(t)-\mathbf{x}^\star\|^2 = \MO(t^{-\lambda}).
\end{equation}
Again starting from (\ref{eq:theta_case_initialize}), finite recursive applications of Lemma \ref{lem:int_bound} and Lemma \ref{lem2} on (\ref{eq:diff_xbar_yast1}) give
\begin{align}
\|\bar{\xb}(t)-\mathbf{x}^\star\|^2 &= \MO\bigg(\frac{e^{\frac{2\sigm(\mathbf{A}^\top\mathbf{A})}{n(1-\lambda)}(s-t^{1-\lambda})}}{s^{\frac{\frac{3}{2}\lambda}{1-\lambda}}}\bigg)\mathrm{ds}=\MO\big(t^{-\frac{3}{2}\lambda}\big)\notag\\
&\cdots\notag\\
\|\bar{\xb}(t)-\mathbf{x}^\star\|^2 &= \MO\big(t^{\epsilon-2\lambda}\big)\notag
\end{align}
for any $0<\epsilon<2\lambda$, which completes the proof of (b).

 \section{Arrow-Hurwicz-Uzawa Linear Equation  Flow}\label{sec24}
 The classical Arrow-Hurwicz-Uzawa Flow can also be applied to the network linear equations. The least squares optimization   (\ref{least-sqares}) is equivalent to the following constrained optimization problem
\begin{equation} \label{eq:optproblem_cont}
\begin{aligned}
\min_{\xb}\qquad & U(\mathbf{x})= \frac{1}{2}\sum_{i=1}^{n}\Big|\mathbf{A}_i^\top\mathbf{x}_i-\mathbf{b}_i \Big|^2 \\
{\rm s.t.} \qquad  &   (\Lb_{\mathrm{G}}\otimes\mathbf{I}_m)\xb=0.
\end{aligned}
\end{equation}
This is exactly the type of constrained optimization problem considered in \cite{arrow:58}, where the constraint is a linear equality. Then direct application of the Arrow-Hurwicz-Uzawa Flow to (\ref{eq:optproblem_cont}) leads to the following Distributed Arrow-Hurwicz-Uzaw Linear Equation Flow. 

 \begin{mybox}{Distributed Arrow-Hurwicz-Uzaw Linear Equation  Flow (\cite{liuyang2019})}
 \medskip
          
          {\bf Initialize}: $(\mathbf{x}_i(0),\mathbf{v}_i(0)) \in \mathbb{R}^m\times \mathbb{R}^m $ for all $i\in\mathrm{V}$.

      \medskip
      
    {\bf Flow}: For each $i\in \mathrm{V}$ and all $t\geq 0$, the $(\mathbf{x}_i(t),\mathbf{v}_i(t)) $ are governed by      
     \begin{equation}\label{eq:flowModel_node}
\begin{aligned}
\dot{\xb}_i(t) &= -\sum_{j=1}^{n}\mathbf{W}_{ij}\Big(\vb_i(t)-\vb_j(t)\Big)  - \Big(\mathbf{A}_i\mathbf{A}_i^\top\xb_i(t)-\mathbf{b}_i\mathbf{A}_i\Big) \\
\dot{\vb}_i(t) &=\sum_{j=1}^{n}\mathbf{W}_{ij}\Big(\xb_i(t)-\xb_j(t)\Big).
\end{aligned}
\end{equation}
 \end{mybox}

The following result indicates that while convergence is not always guaranteed, the Distributed Arrow-Hurwicz-Uzawa Linear Equation Flow acts as a generic least-squares solver to the network equation (\ref{LinearEquation}). Define $\mathcal{S}_{\Lb}$ as the set of all complex eigenvectors\footnote{Since $\Lb_\mathrm{G}$ is a symmetric matrix, we can certainly consider all its eigenvectors in the real space. This consideration of eigenvectors in the complex space provides convenience for the analysis.} of $\Lb_\mathrm{G}$. For
any $\alphab\in\mathcal{S}_{\Lb}$, let $\alphab[i]$ denote the $i$-th entry, and define
\[
\mathcal{I}_{\alphab} := \Big\{i:\alphab[i]\neq 0, \ \alphab=\big(\alphab[1] \ \alphab[2] \ \dots \ \alphab[n]\big)^\top\Big\}.
\]

 \begin{theorem} \label{thm2.4}
Let (C.III) hold with ${\rm rank}{(\mathbf{H})}=m$ so that the unique least squares solution of (\ref{LinearEquation}) is  $\mathbf{x}^\star=(\mathbf{A}^\top\mathbf{A})^{-1}\mathbf{A}\mathbf{b}$. 
\begin{enumerate}[(i)]
\item If ${\rm Span}(\mathbf{A}_i:i\in\mathcal{I}_{\alphab})=\R^m$ for all $\alphab\in\mathcal{S}_{\Lb}$, then along the Distributed Arrow-Hurwicz-Uzawa Linear Equation Flow
\[
\lim_{t\to\infty}\xb_i(t) = \mathbf{x}^\star, i=1,\dots,N
\]
\[
\lim_{t\to\infty}\vb_i(t) = \vb_i^\ast, i=1,\dots,N
\]
where $(\vb_1^\ast\ \dots \ \vb_N^\ast)^\top$ is the vector of  Lagrange multipliers associated with the Laplacian equality constraint in the optimization problem (\ref{eq:optproblem_cont}). Moreover, the convergence rates of both $\xb_i(t)$ and $\vb_i(t)$ are exponential.
\item If there exists $\alphab\in\mathcal{S}_{\Lb}$ such that $\dim({\rm Span}(\mathbf{A}_i:i\in\mathcal{I}_{\alphab}))<m$, then there exist oscillatory trajectories of $\xb(t)$ along  the Distributed Arrow-Hurwicz-Uzawa Linear Equation Flow. 
\end{enumerate}
\end{theorem}
\noindent{\it Proof.} Introduce 
\begin{align*}
\tilde{\mathbf{A}} &= \diag\big(\mathbf{A}_1\mathbf{A}_1^\top,\dots,\mathbf{A}_n\mathbf{A}_n^\top\big);\\
\mathbf{b}_\mathbf{A} &= [
\mathbf{b}_1\mathbf{A}_1^\top\ \cdots\ \mathbf{b}_n\mathbf{A}_n^\top
]^\top.
\end{align*}
Suppose there exists an equilibrium $(\xb^\ast, \vb^\ast)$ of the flow, i.e.
\begin{equation} \label{eq:equilib}
\begin{aligned}
0 &=  - (\Lb_{\mathrm{G}}\otimes \Ib_m) \vb^\ast - \tilde{\mathbf{A}}\xb^\ast + \mathbf{b}_{\mathbf{A}}  \\
0 &= (\Lb_{\mathrm{G}}\otimes \Ib_m) \xb^\ast.
\end{aligned}
\end{equation}
It is worth noting that (\ref{eq:equilib}) specifies exactly the Karush-Kuhn-Tucker conditions on $(\xb^\ast, \vb^\ast)$ for the optimization problem (\ref{eq:optproblem_cont}) (\cite{bertsekas1999nonlinear}). Since $U$ is a convex function and the constraints in (\ref{eq:optproblem_cont}) are equalities, Slater's condition holds (\cite{boyd2004convex}). Therefore, $\xb^\ast$ is an optimal solution to (\ref{eq:optproblem_cont}) and any optimal solution of (\ref{eq:optproblem_cont}) must have the form $\mathbf{1}\otimes\mathbf{x}^\star$. Since $\mathbf{x}^\star$ is unique, $\xb^\ast$ is also unique.
Note however that $\vb^\ast$ is not necessarily unique. Define the variables $\hat{\xb} = \xb - \xb^\ast$, $\hat{\vb} = \vb-\vb^\ast$.
Then
\begin{equation}
\begin{aligned}
\dot{\hat{\xb}} &= - (\Lb_{\mathrm{G}}\otimes \Ib_m) \hat{\vb} - \tilde{\mathbf{A}}\hat{\xb} \\
\dot{\hat{\vb}} &= (\Lb_{\mathrm{G}}\otimes \Ib_m) \hat{\xb} .
\label{eq:dynsys}
\end{aligned}
\end{equation}
Denote $\hat{\ub}(t) = [{\hat{\xb}}(t)^\top \ {\hat{\vb}}(t)^\top]^\top$ and
\begin{equation}\label{eq:M_def}
\Mb =
\begin{bmatrix}
-\tilde{\mathbf{A}} & -\Lb_{\mathrm{G}}\otimes\Ib_m \\
\Lb_{\mathrm{G}}\otimes\Ib_m & 0
\end{bmatrix}.
\end{equation}
Then (\ref{eq:dynsys}) is a linear system with the form $\dot{\hat{\ub}}=\Mb\hat{\ub}$.
Consider the following Lyapunov function:
\[
V(\hat{\xb},\hat{\vb})
=\frac{1}{2}\|\hat{\ub}\|^2
=\frac{1}{2}(\|\hat{\xb}\|^2+\|\hat{\vb}\|^2).
\]
Since
\begin{equation} \label{eq:Lya_Derivative}
\begin{aligned}
\dot{V}  &=  - \hat{\xb}^\top(\Lb_{\mathrm{G}}\otimes \Ib_m) \hat{\vb} - \hat{\xb}^\top\tilde{\mathbf{A}}\xb
+\hat{\vb}^\top(\Lb_{\mathrm{G}}\otimes \Ib_m) \hat{\xb} \\
&= - \hat{\xb}^\top\tilde{\mathbf{A}} \hat{\xb} \le 0,
\end{aligned}
\end{equation}
$\hat{\ub}(t)$ is bounded for any finite initial values $\hat{\xb}(0)$, $\hat{\vb}(0)$, namely $\hat{\ub}(0)$. Therefore, we conclude:

{\bf C1}. $\Re(\lambda) \le 0$ for all $\lambda\in\sigma(\Mb)$.

{\bf C2}. If $\Re(\lambda)=0$, then $\lambda$ has equal algebraic and geometric multiplicity.

\medskip

\noindent{(\lowercase\expandafter{\romannumeral 1})}. Suppose ${\rm span}(\hb_i:i\in\mathcal{I}_{\alphab})=\R^m$ for all $\alphab\in\mathcal{S}_{\Lb}$. We proceed to prove the convergence of $\hat{\xb}(t)$ and $\hat{\vb}(t)$. The proof contains two steps.

\noindent Step 1. We prove $\Mb$ does not have a purely imaginary eigenvalue using a contradiction argument. Suppose $\lambda=\imath r\neq 0$ where $r\in\R$ is an eigenvalue of $\Mb$ with a corresponding eigenvector $\betab=[\betab_a^\top \ \betab_b^\top]\in\mathbb{C}^{2nm}$, where $\betab_a\in\mathbb{C}^{nm}$,  $\betab_b\in\mathbb{C}^{nm}$. Let $\hat{\ub}(0)=\betab$. Then
\[
\hat{\ub}(t) = e^{\Mb t}\hat{\ub}(0) = e^{\imath rt}\hat{\ub}(0).
\]
Therefore, $\|\hat{\ub}(t)\|^2=\|\hat{\ub}(0)\|^2$ for all $t$.

On the other hand, according to (\ref{eq:Lya_Derivative}),
\begin{equation}\notag
\begin{aligned}
\frac{d}{dt}(\frac{1}{2}\|\hat{\ub}(t)\|^2)= -e^{\imath 2rt}\betab_a^\top\tilde{\mathbf{A}}\betab_a.
\end{aligned}
\end{equation}
Consequently, there must hold $\tilde{\Hb}\betab_a=0$.
Next, based on $\Mb\betab=\imath r\betab$,
we know
\begin{equation}\label{eq:beta_a_beta_b}
\begin{aligned}
-(\Lb_{\mathrm{G}}\otimes\Ib_m)\betab_b &= \imath r\betab_a \\
(\Lb_{\mathrm{G}}\otimes\Ib_m)\betab_a &= \imath r\betab_b.
\end{aligned}
\end{equation}
Since ${ \betab}\neq 0$, neither of ${\betab_a}$ nor ${\betab_b}$ can be zero. By simple calculation, we have
\begin{equation} \label{eq:Lsquare}
\begin{aligned}
(\Lb_{\mathrm{G}}\otimes\Ib_m)^2\betab_a &= r^2\betab_a \\
(\Lb_{\mathrm{G}}\otimes\Ib_m)^2\betab_b &= r^2\betab_b,
\end{aligned}
\end{equation}
i.e., $\betab_a$ and $\betab_b$ are both eigenvectors of $(\Lb_{\mathrm{G}}\otimes\Ib_m)^2$ corresponding to $r^2$. From (\ref{eq:Lsquare}), we know
\begin{equation}
\begin{aligned}
(\Lb_{\mathrm{G}}^2\otimes\Ib_m)\betab_a &= r^2\betab_a. \notag
\end{aligned}
\end{equation}
Based on the properties for eigenvectors of the Kronecker product of two matrices, we know there exist $(r^2,\alphab_a)$ and $\etab_a$ such that $\Lb_{\mathrm{G}}^2\alphab_a=r^2\alphab_a$ and $\betab_a=\alphab_a\otimes\etab_a$ with $\alphab_a\in\mathbb{C}^n$ and $\etab_a\in\mathbb{C}^m$. It is trivial that if $\Lb_{\mathrm{G}}^2\alphab_a=r^2\alphab_a$, $\Lb_{\mathrm{G}}\alphab_a=|r|\alphab_a$, i.e., $\alphab_a$ is an eigenvector of $\Lb_{\mathrm{G}}$ corresponding to eigenvalue $|r|$.
Denote $\betab_a=\big[\betab_a{[1]}^\top \dots \betab_a{[n]}^\top\big]^\top,\betab_a{[i]}\in\mathbb{C}^m$ and $\etab_a=\big[\etab_a[1]^\top \dots \etab_a[n]^\top\big]^\top,\etab_a[i]\in\mathbb{C}$ with $i=1,\dots,n$.
It is evident that $\betab_a{[i]} = \alphab_a[i]\etab_a$ if $i\in\mathcal{I}_{\alphab_a}$ and $\betab_a{[i]}=0$ otherwise. Then noting that
\[
\tilde{\mathbf{A}}\betab_a=
\begin{bmatrix}
\alphab_a[1]\mathbf{A}_1\mathbf{A}_1^\top\etab_a \\
\vdots \\
\alphab_a[n]\mathbf{A}_n\mathbf{A}_n^\top\etab_a \\
\end{bmatrix}
=0,
\]
we get $\alphab_a[i]\mathbf{A}_i\mathbf{A}_i^\top\etab_a=0$ for $i=1,2,\dots,N$, which implies that
\begin{equation} \label{eq:eta}
\mathbf{A}_i^\top\etab_a=0, \ i\in\mathcal{I}_{\alphab_a}.
\end{equation}
Because ${\rm span}(\mathbf{A}_i:i\in\mathcal{I}_{\alphab_a})=\R^m$, there must hold $\etab_a=0$. In turn, $\betab_a$ must be zero, leading to $\betab_b=0$ with (\ref{eq:beta_a_beta_b}). Therefore $\Mb$ does not have purely imaginary eigenvalues. Based on ${\bf C1}$, ${\bf C2}$ and the fact that $\Mb$ has no purely imaginary eigenvalue, it follows that $\hat{\xb}(t)$ and $\hat{\vb}(t)$ converge. Furthermore, by the basic property of linear time-invariant systems, $\hat{\xb}(t)$ and $\hat{\vb}(t)$ exponentially converge, implying that $\xb(t)$ and $\vb(t)$ exponentially converge.

\noindent Step 2. In this step, we establish the limits of $\hat{\xb}(t)$ and $\hat{\vb}(t)$ by studying the zero eigenspace of $\Mb$,  thereby obtaining the convergence property for $\xb(t)$ and $\vb(t)$. Suppose $\deltab=[\deltab_a^\top \ \deltab_b^\top]^\top$ is one of the eigenvectors of $\Mb$ corresponding to zero eigenvalue with $\deltab\in\R^{2Nm}$ and $\deltab_a$, $\deltab_b\in\R^{nm}$, i.e., $\Mb \deltab = 0$.
Consider a solution $\hat{\ub}(t)$ of \eqref{eq:dynsys} with
$\hat{\ub}(0)=\deltab$. We see from the derivative of the Lyapunov function and $\Mb\deltab=0$ that
\begin{equation}\notag
\tilde{\mathbf{A}}\deltab_a = (\Lb_{\mathrm{G}}\otimes\Ib_m)\deltab_a= (\Lb_{\mathrm{G}}\otimes\Ib_m)\deltab_b = 0.
\end{equation}
Then there exist $\etab_a\in\R^m$ and $\etab_b\in\R^m$ such that $\deltab_a=\mathbf{1}\otimes\etab_a$ and $\deltab_b=\mathbf{1}\otimes\etab_b$. Since $\tilde{\mathbf{A}}\deltab_a=0$ and $\rank(\tilde{\mathbf{A}})=m$, $\deltab_a=0$, i.e., $\deltab$ must be in the form $\deltab = [0 \ \deltab_b^\top]^\top$ with $\deltab_b=\mathbf{1}\otimes\etab_b$. Note that the algebraic and geometric multiplicity of the zero eigenvalue of $\Mb$ is $m$. Now we decompose $\Mb$ into its Jordan canonical form $\Mb=\mathbf{T}\mathbf{J}\mathbf{T}^{-1}$:
\[
\begin{aligned}
\mathbf{T} &= [\deltab_1 \ \deltab_2 \ \cdots \deltab_{m} \ \cdots], \\
\mathbf{T}^{-1} &= [\deltab_1' \ \deltab_2' \ \cdots \ \deltab_{m}' \ \cdots]^\top,
\end{aligned}
\]
where $\deltab_i$ and $\deltab_i'^\top$ with $i=1,2,\dots,m$ are mutually orthogonal right and left eigenvectors respectively of $\Mb$ all corresponding to zero eigenvalues and all with the form of $\deltab_i=[0 \ \deltab_{ib}^\top]^\top$ and $\deltab_i'^\top=[0 \ \deltab_{ib}'^\top]$. Then
\[
\lim_{t\to\infty}\hat{\ub}(t) = \sum_{i=1}^{m}\deltab_i\deltab_i'^\top\hat{\ub}(0),
\]
which implies that
\[
\begin{aligned}
\lim_{t\to\infty}\hat{\xb}(t) &= 0, \\
\lim_{t\to\infty}\hat{\vb}(t) &= \sum_{i=1}^{m}\deltab_{ib}\deltab_{ib}'^\top\hat{\vb}(0).
\end{aligned}
\]
Thus we can conclude that $\xb(t)$ converges to $\xb^\ast=\mathbf{1}\otimes\mathbf{x}^\star$ while $\vb(t)$ converges to a constant associated with the initial value $\vb(0)$, which completes the proof of (\lowercase\expandafter{\romannumeral 1}).

\noindent{(\lowercase\expandafter{\romannumeral 2})}. Suppose there exists $\alphab_a\in\mathcal{S}_{\Lb}$ with $\Lb_{\mathrm{G}}\alphab_a=r\alphab_a$ such that $\dim({\rm span}(\mathbf{A}_i:i\in\mathcal{I}_{\alphab_a}))<m$. Then there must exist $\etab_a\neq 0$ satisfying that
\[
\mathbf{A}_i^\top\etab_a=0, \ i\in\mathcal{I}_{\alphab_a}
\] 	
Let $\betab=[\betab_a^\top \ \betab_b^\top]^\top$ with $\betab_a=\alphab_a\otimes\etab_a$ and $\betab_b=\frac{(\Lb_{\mathrm{G}}\otimes\Ib_m)\betab_a}{\imath r}$. It is easy to check that
\begin{equation}
\begin{aligned}
\Mb\betab &=
\begin{bmatrix}
-\tilde{\mathbf{A}} & -\Lb_{\mathrm{G}}\otimes\Ib_m \\
\Lb_{\mathrm{G}}\otimes\Ib_m & 0
\end{bmatrix}
\begin{bmatrix}
\betab_a \\
\betab_b
\end{bmatrix}
= \imath r
\begin{bmatrix}
\betab_a \\
\betab_b
\end{bmatrix}.
\end{aligned}
\end{equation}
Therefore, $\Mb$ has a purely imaginary eigenvalue. Hence, $\xb(t)$ and $\vb(t)$ are oscillatory for generic initial conditions.

We have now completed the proof of the theorem. \hfill$\square$

\section{Bibliographic Remarks}
Theorems \ref{C2.1-thm1},  \ref{C2.1-thm2}, and  \ref{C2.1-thm3}  for the Consensus + Projection Flow and Theorems  \ref{C2.2-thm1}, \ref{C2.2-thm2}, and \ref{C2.2-thm3} for the Projection Consensus Flow are taken from \cite{shi2017networkTAC}. The original analysis in \cite{shi2017networkTAC} dealt with time-varying network structure and edge weights, where the node communications may even be directed.  Both the Consensus + Projection Flow and the Projection Consensus Flow are essentially a refinement of the flow proposed in \cite{brian15}, the first continuous flow proposed in the literature for network linear equations. The Consensus + Projection Flow is also a special case of the convex set intersection computing flow presented in \cite{6286998}. Here with an undirected and fixed communication graph $\mathrm{G}$ the arguments become much simplified.  Theorems \ref{C2.3-thm1} and \ref{C2.3-thm2} for the Consensus + Diminishing Gradient Flow are from  \cite{liuyang2020}, and Theorem \ref{thm2.4} for the Arrow-Hurwicz-Uzawa Linear Equation Flow is from  \cite{liuyang2019}. 

The presented continuous flows are closely related to the literature on distributed discrete-time algorithms for linear equations, which has grown considerably in recent years, e.g., \cite{lu2009distributed1,mou2013fixed,liu2013asynchronous,YANG2020108798dlss,Wang8621061adaf,Yi9811339dleo,Wang7775017ifad,HUANG2022110572}. The continuous flows can be viewed as models for these discrete algorithms, whose analysis shed light on fundamental limitations of achievable convergence rates of the discrete computing (see Theorem \ref{C2.3-thm2}), or led to new discrete algorithms via Euler approximation (see \cite{liuyang2019}).

\chapter{Distributed Matrix Equation Flows}
In control systems, the Lyapunov equations, Sylvester equations, and the Riccatti equations are matrix equations of fundamental importance. In this Chapter, we present network flows that solve matrix equations over a communication graph $\mathrm{G}$. 

\section{Distributed Stability Verification}
We first present a motivation example for matrix equations on graphs.  Consider the following networked linear system \begin{equation}\label{eq:subsys}
		\dot{\mathbf{y}}_i(t)= \sum_{j=1 }^n\mathbf{D}_{ij}\mathbf{y}_j(t),  \ i=1,\cdots,n,
	\end{equation} 
	where $ \mathbf{y}_i \in \R^m$ is the state of  subsystem $ i\in \mathrm{V} $ and $ \mathbf{D}_{ij}\in\R^{m\times m} $ represents the influence from subsystem $ j $ to subsystem  $i$. The dynamic influence between the subsystems may come from direct physical couplings, e.g., power generators connected by transmission lines, or indirect feedback. e.g., autonomous vehicles connected by wireless communications.

 The network dynamics (\ref{eq:subsys}) can be written into a compact form as   $ \dot{\mathbf{y}}(t)=\mathbf{A}\mathbf{y}(t) $, where $ \mathbf{y}(t)=\col\{\mathbf{y}_{i}(t)\}_i $ is the network state and 
	\begin{equation}\label{ns}
\mathbf{A}=\begin{bmatrix}
\mathbf{D}_{11}& \mathbf{D}_{12} &\cdots & \mathbf{D}_{1n}\\
\mathbf{D}_{21}& \mathbf{D}_{22} &\cdots & \mathbf{D}_{2n}\\
\vdots & \vdots &  \ddots & \vdots\\
\mathbf{D}_{n1}& \mathbf{D}_{n2}& \cdots & \mathbf{D}_{nn}
\end{bmatrix}.
	\end{equation}
It is well known that the overall system is stable if and only if the following Lyapunov equation 
	\begin{equation}\label{eq:first-moexam-lyap}
		\mathbf{A}\mathbf{X}+\mathbf{X}\mathbf{A}^T=-\mathbf{I}_{mn}  
	\end{equation}
admits a unique positive-definite solution $\mathbf{X}$. It is natural to assume that for subsystem $i$, only the blocks $ \{ \mathbf{D}_{i1},\mathbf{D}_{i2},\cdots,\mathbf{D}_{in} \} $ in $\mathbf{A}$ is known since they are the dynamics acting on it from other subsystems. A distributed algorithm that can solve  (\ref{eq:first-moexam-lyap}) over a communication graph $\mathrm{G}$ will allow all subsystems to verify the stability of the entire network, without a centralized coordinator collecting the dynamic couplings between the subsystems.

 The network also induces an interaction graph $\mathrm{G}_\ast=(\mathrm{V}_\ast, \mathrm{E}_\ast)$ with $\mathrm{V}_\ast=\{1,\dots,n\}$, where $(j,i)\in \mathrm{E}_\ast$ if $\mathbf{D}_{ij}\neq 0$. The graph becomes undirected if $\mathbf{D}_{ij}=\mathbf{D}_{ji}$ for all $i$ and $j$. It is worth emphasizing that this interaction graph $\mathrm{G}_\ast$ does not necessarily agree with the communication graph $\mathrm{G}$. 
 
\section{Sylvester Equations: Vectorization   Flows}

\begin{mybox}{Network Sylvester Equations}
 The following equation is the Sylvester matrix equation with respect to an unknown matrix $ \X \in \R^{n\times n} $:
\begin{equation}\label{eq:Sylvester}
	\A\X+\X\B=\CC, \ \A, \B, \CC\in\R^{n\times n}. 
\end{equation}

\end{mybox}

\subsection{Partial Data Partition}

We first consider the following partition of the data $\A,\B,\CC$ over the graph $\mathrm{G}$. 

\begin{assumption}\label{assu_C3_1}(Partial  Data Partition) Each node $ i\in \V$ holds $ \A, $  the $ i $-th column of $ \B $,  and the $ i $-th column of $ \CC $ (i.e. $ \B_i $ and $ \CC_i $).
\end{assumption}

Define 
\begin{equation}\label{eq:decomposition-1}
	\Hh_i=
	\ee_i^T\otimes \A+\B_i^T\otimes \I_n,
\end{equation}
and then the affine subspace 
\[\E_i:=\{\y\in \R^{n^2}:\Hh_i\y=\CC_i\}\]
is held by each node $ i\in \V$.   
Denote $ \Pp_{\E_i}(\cdot) $ as the orthogonal projector onto $ \E_i $.
\begin{mybox}{Vectorized Consensus + Projection Flow (\cite{dengSyl})}
         Let $K>0$ be a given constant. 

          \medskip
          
          {\bf Initialize}: $\mathbf{x}_i(0) \in \mathbb{R}^{n^2}$ for all $i\in\mathrm{V}$. 

             \medskip
          
      {\bf Flow}: For each $i\in \mathrm{V}$ and all $t\geq 0$, the $\mathbf{x}_i(t)$ is governed by   
\begin{align}\label{eq:Flow-n-nodes}
 \dot{\mathbf{x}}_i =K\Big( \sum_{j=1}^{n}\mathbf{W}_{ij}\big(\mathbf{x}_j-\mathbf{x}_i\big) \Big)+ \Pp_{\mathcal{E}_i}(\mathbf{x}_i)-\mathbf{x}_i,\ \  i\in\mathrm{V}.
\end{align}
\end{mybox}

Define $\J:=\mathrm{diag}\{\Hh^{\dag}_i\Hh_i\}_i $ and $\J_{\LL}:=K\LL_{\G}\otimes \I_{n^2}+\J$. 
The following result shows that the Vectorized Consensus + Projection Flow  provides a distributed solution to   \eqref{eq:Sylvester}  with  a fundamental convergence rate limit.

\begin{theorem}\label{thm:convergence} 
	Suppose that the matrix equation  \eqref{eq:Sylvester} admits at least one exact solution and Assumption \ref{assu_C3_1} holds. Then along Vectorized Consensus + Projection Flow  the following statements hold for any initial value $ \x
	_0=\col\{\x_i(0)\}_i $. 
	\begin{enumerate} 
		\item[(\romannumeral1)] There exist a solution  $ \X^*(\x_0)\in\R^{n\times n} $ to \eqref{eq:Sylvester} and $ r(K,\mathrm{G}_\ast)>0 $  such that, for all  $ i\in \V$, \begin{align*}  \lim_{t\to \infty}\vvec^{-1}(\x_{i}(t)) =\X^*(\x_0) \end{align*}
		at an exponential rate $r(K,\mathrm{G})$, which is the minimal non-zero eigenvalue of $ \J_{\LL} $. 
		\item[(\romannumeral2)]The rate   of convergence $r(K,\mathrm{G})$  is monotonically   non-decreasing  with respect to $ K $, and satisfies  for all $\mathrm{G}$,
		\begin{equation*}		
		\lim_{K\to \infty}r(K,\mathrm{G})= \lambda_{\rank(\Hh)}\Big(\frac{1}{n}(\sum_{i=1}^{n}\Hh^{\dag}_i\Hh_i)\Big) .
	\end{equation*}
	\end{enumerate}
\end{theorem}
\noindent{\it Proof.} The proof relies on the following technical lemma. 

\begin{lemma}\label{lemma:min_eigvalue}
	Let $ k>0, \0\preceq\mathbf{F}(k)\in\R^{(m+n) \times (m+n)} $  satisfy
	\begin{equation}\label{eq:lemma_F}
		\mathbf{F}(k)=\begin{bmatrix}
			\mathbf{F}_1 & \mathbf{F}_2\\
			\mathbf{F}_3 & \mathbf{F}_4+k\mathbf{F}_5
		\end{bmatrix},\quad \mathbf{F}_1\succeq\0, \mathbf{F}_5\succ\0,
	\end{equation}  and $\mathbf{F}_3=\mathbf{F}_2^{\top}, \0\preceq\mathbf{F}_4\in\R^{n\times n} $. Then, for  $i=1,\cdots,m, $  the $ (n+i) $-th largest eigenvalue of $ \mathbf{F}(k) $ converges to the $ i $-th largest one of $ \mathbf{F}_1 $ as $ k\to\infty $, that is,
	$$\lim_{k\to\infty}\lambda_{n+i}(\mathbf{F}(k))=\lambda_{i}(\mathbf{F}_1). $$	
\end{lemma}
\noindent{\it Proof}. (\romannumeral1) First, we assume $ \mathbf{F}_1\succ\0 $.  Due to $ k>0 $ and $ \mathbf{F}_5\succ\0 $, we obtain $ \mathbf{F}(k)\succ\0 $. Let $ \mathbf{D}:=\mathbf{F}_4+k\mathbf{F}_5\succ\0 $, then
\begin{equation}
	\mathbf{D}^{-1}=(\mathbf{F}_4+k\mathbf{F}_5)^{-1}=\frac{1}{k}(\frac{1}{k}\mathbf{F}_4+\mathbf{F}_5)^{-1}.
\end{equation} Accordingly $ \mathbf{D}^{-1}\to \0 $ as $ k\to\infty. $

Using the Schur complement $ \mathbf{S}_D=\mathbf{F}_1-\mathbf{F}_2\mathbf{D}^{-1}\mathbf{F}_3 $ of the block $ \mathbf{D} $, we express the inverse of $ \mathbf{F}(k) $ involving $ \mathbf{D}^{-1} $:
\begin{align*}
	\mathbf{F}(k)^{-1}
	=&\begin{bmatrix}
		\mathbf{S}_D^{-1}  & -\mathbf{S}_D^{-1}\mathbf{F}_2\mathbf{D}^{-1}\\
		-\mathbf{D}^{-1}\mathbf{F}_3\mathbf{S}_D^{-1}& \mathbf{D}^{-1}+ \mathbf{D}^{-1}\mathbf{F}_3\mathbf{S}_D^{-1}\mathbf{F}_2\mathbf{D}^{-1}
	\end{bmatrix}.
\end{align*}
Hence,
$ \mathbf{F}(k)^{-1}\to \diag\{\mathbf{F}_1^{-1},\0\} $ as $ k\to\infty. $
Therefore \begin{equation}\label{i1}
	\lambda_{i}(\mathbf{F}(k)^{-1})\to1/\lambda_{m+1-i}(\mathbf{F}_1), \ \forall i=1,\cdots, m.
\end{equation}
Moreover, eigenvalues of $ \mathbf{F}(k)^{-1} $ are reciprocals of eigenvalues of $ \mathbf{F}(k) $, then we get
\begin{equation}
	\lambda_{n+i}(\mathbf{F}(k))=1/\lambda_{m+1-i}(\mathbf{F}(k)^{-1})\to\lambda_{i}(\mathbf{F}_1).
\end{equation}

\noindent(\romannumeral2)  When $ \mathbf{F}_1\succeq\0 $ and $ \rank(\mathbf{F}_1)<m, $ we know $ \mathbf{F}_1+\epsilon\I_{m}\succ\0 $ for any $ \epsilon>0. $ 
Subsequently, for all $ i=1,\cdots,m, $
\begin{equation}\label{eq:def_k}
	\lim\limits_{k\to\infty}\lambda_{n+i}(\mathbf{F}(k)+\epsilon\I_{m+n})=\lambda_{i}(\mathbf{F}_1+\epsilon\I_m),
\end{equation}   from case (\romannumeral1). 
Compute both sides of \eqref{eq:def_k}, and then
\begin{equation}
	\lim\limits_{k\to\infty} \lambda_{n+i}(\mathbf{F}(k))+\epsilon = \lambda_{i}(\mathbf{F}_1) + \epsilon.
\end{equation}
Thus, the conclusion  follows.   \hfill $ \square $

\medskip

\noindent{\it Proof of Theorem}  \ref{thm:convergence}.
(\romannumeral1)
The flow $ \dot{\x}=-\J_{\LL}\x+\Q_{\CC} $ has an  equilibrium point because of the existence of exact solutions and $ \J_{\LL}\succeq\0 $. 
Based on a direct application of the convergence theorem for Consensus + Projection Flow (Theorem \ref{C2.1-thm2}), we conclude that, for any initial value $ \x_0, $ any $ i\in\V_\ast, $
there exists $ \X^*(\x_0)\in\R^{n\times n} $, such that $ \vvec^{-1}(\x_i(t)) $ converges to $ \X^*(\x_0) $ exponentially, for any $ i\in\V_\ast $. Specifically,
\[
\lim\limits_{t\to \infty}\vvec^{-1}(\x_{i}(t))=\X^*(\x_0)=\vvec^{-1}\Big(\frac{1}{n}\sum_{i=1}^{n}\Pp_{\cap_{i=1}^n\E_i}(\x_i(0))\Big), 
\]
which is a solution to \eqref{eq:Sylvester}.

Moreover, the rate of the exponential convergence is the minimum non-zero eigenvalue of $ \J_{\LL}, $  that is, $ r(K,\G_\ast)=\lambda_{\rank(\J_{\LL})}(\J_{\LL}). $

\noindent(\romannumeral2) Suppose that $ \lambda(K) $ is an eigenvalue of $ \J_{\LL} $.
Because $ \J_{\LL} $ is symmetric, the left eigenvector space of its eigenvalue $ \lambda(K) $ is the same as the right one, where an basis is denoted by $ \Psi_r $. Because of the relationship between the eigenvalue derivatives and a parameter matrix (\cite{juang1989eigenvalue}),
\begin{align*}
	\Psi_r^T\frac{\partial \J_{\LL}}{\partial K}\Psi_r=\Psi_r^T(\LL_{\G_\ast}\otimes \I_{n^2})\Psi_r\succeq\0,
\end{align*}
which has eigenvalues in the form of 
\[ \frac{\partial \lambda(K)}{\partial K}\ge0.\] 
Therefore, every eigenvalue of $ \J_{\LL}  $ is monotonically non-decreasing with respect to $ K $.  For  any $ K_1<K_2 $, if there is no eigenvalue crossing in the interval $ (K_1,K_2) $, there exists $ \lambda_{min}(K)=r(K,\G_\ast), K\in[K_1,K_2] $, then $ r(K_1,\G_\ast)\le r(K_2,\G_\ast) $.
If the eigenvalue crossing occurs, without loss of generality, we assume $ K_1<K_{cross}<K_2 $. There  exist some eigenvalues $ \lambda_{a} $ and $ \lambda_{b} $, such that $ r(K_1,\G_\ast)=\lambda_{a}(K_1)\le \lambda_{a}(K_{cross})=\lambda_{b}(K_{cross})\le\lambda_{b}(K_2)=r(K_2,\G_\ast) $. Only finitely many eigenvalue crossings can occur since $ \J_{\LL}  $ depends analytically on $ K. $  Hence,
even if eigenvalue crossings occur,  $ r(K,\G_\ast) $ is a continuous monotonically non-decreasing function  with respect to $ K $.

Note that $ \mathrm{ker}(\LL_{\G_\ast})=\{k\1_n:k\in \R \} $ and \begin{align*}
	\mathrm{ker}(K\LL_{\G_\ast}\otimes \I_{n^2})=\{\1_{n}\otimes\w_1
	: \w_1\in\R^{n^2}\}.
\end{align*}	
For $ \mathrm{ker}(\J_{\LL})=\ker(K\LL_{\G_\ast}\otimes \I_{n^2})\cap \mathrm{ker}(\J) $, we know that $ \w=\col\{\w_i\}_i\in \mathrm{ker}(\J_{\LL}) $ if and only if
$$ \w_1=\cdots=\w_n\in \bigcap_{i=1}^n\ker(\Hh^{\dag}_i\Hh_i)=\bigcap_{i=1}^n\ker(\Hh_i). $$ Consequently,
$ \dim(\mathrm{ker}(\J_{\LL}))$ $ = $ $\dim(\ker(\Hh)) $
and  $$ \rank(\J_{\LL})=n^3-n^2+\rank(\Hh)>n^3-n^2. $$

For $ \ker(\LL_{\G_\ast}\otimes\I_{n^2}), $ we choose an orthogonal basis of it, denoted by the columns of $ \frac{1}{\sqrt{n}}\1_{n}\otimes\I_{n^2} $. Next, we extend $ \frac{1}{\sqrt{n}}\1_{n}\otimes\I_{n^2} $ to an orthogonal basis of $ \R^{n^3} $, which yields an orthogonal transformation $ \Omega $ such that 
\begin{equation}
	\Omega^T(\LL_{\G_\ast}\otimes\I_{n^2})\Omega=\begin{bmatrix}
		\0 & \0 \\\0 & \Omega_0
	\end{bmatrix}, \quad \0\prec\Omega_0\in\R^{(n^3-n^2)\times (n^3-n^2)}.
\end{equation}
Applying $ \Omega $ to $ \J_{\LL} $ leads to
\begin{align*}
	\Omega^T\J_{\LL}\Omega=\begin{bmatrix}
		\0 & \0 \\\0 & K\Omega_0
	\end{bmatrix}+\begin{bmatrix}
		\mathbf{F}_{1} & \mathbf{F}_{2} \\\mathbf{F}_{2}^T & \mathbf{F}_{3}
	\end{bmatrix}
\end{align*} 
with $ \mathbf{F}_{1}=\frac{1}{n}(\1_{n}^T\otimes\I_{n^2})\J(\1_{n}\otimes\I_{n^2})=\frac{1}{n}\sum_{i=1}^n\Hh_i^{\dag}\Hh_i $ and $ \mathbf{F}_{3}\succeq\0. $    From  Lemma \ref{lemma:min_eigvalue}
and the fact that $ \Omega^T\J_{\LL}\Omega $ preserves all eigenvalues of $ \J_{\LL} $, it follows that 
\[
\lim\limits_{K\to\infty}r(K,\G_\ast)=\lambda_{\rank(\Hh)}(\frac{1}{n}\sum_{i=1}^n\Hh_i^{\dag}\Hh_i ). 
\]The proof of Theorem \ref{thm:convergence} has been completed.\hfill$ \square $

\medskip

Next, the decision variable $\X$ in \eqref{eq:Sylvester} as a matrix may have symmetry constraints.   Let $ \Pp_{\Ss_{nn}}(\cdot):\R^{n^2}\to \Ss_{nn} $  be the orthogonal projector
onto the subspace 
\begin{align*}
	\Ss_{nn}:=\{\y\in\R^{n^2}:\y=\vvec(\X),\ \X \ \text{is\ symmetric} \}.
\end{align*}  

\begin{mybox}{Consensus $ + $ Projection $ + $ Symmetrization Flow (\cite{dengSyl})}
 Let $ K>0 $ and $ K_s>0 $.

          \medskip
          
          {\bf Initialize}: $\mathbf{x}_i(0) \in \mathbb{R}^{n^2}$ for all $i\in\mathrm{V}$. 

             \medskip
          
      {\bf Flow}: For each $i\in \mathrm{V}$ and all $t\geq 0$, the $\mathbf{x}_i(t)$ is governed by   
 \begin{equation}\label{eq:Flow-n-nodes and symmetric}
	\begin{aligned}
		\dot{\x}_i=&K\Big(\sum_{j=1}^{n}\mathbf{W}_{ij}(\x_j-\x_i)\Big)+K_s\Big(\Pp_{\Ss_{nn}}(\x_i)-\x_i\Big) +\Pp_{\E_i}(\x_i)-\x_i.
	\end{aligned}
\end{equation} 
\end{mybox}

\begin{theorem}\label{thm:sym-convergence}
	Suppose that the matrix equation  \eqref{eq:Sylvester} admits at least one symmetric solution and  Assumption \ref{assu_C3_1} holds. Then, for any initial value $ \x_0=\col\{\x_i(0)\}_i $, the following statements hold along  \eqref{eq:Flow-n-nodes and symmetric}. 
	\begin{itemize}
		\item [(\romannumeral1)] There exists $ \X_s^*(\x_0)\in\R^{n\times n} $ as a symmetric solution to \eqref{eq:Sylvester} and $ r_s(K,K_s,\G)>0 $, such that   $$ 
		\lim_{t\to\infty}\vvec^{-1}(\x_i(t)) = \X_s^*(\x_0) 
		$$ at an  exponential rate $ r_s(K,K_s,\G) $ for all $i\in \mathrm{V}$. 
		\item [(\romannumeral2)] The convergence rate  satisfies that, for all $K>0 $ and $ K_s>0$,  $$ r_s(K,K_s,\G)\le\min\{1+K_s, 1+K\lambda_1(\LL_{\G})\}.$$ 
	\end{itemize}	
\end{theorem}
\noindent{\it Proof.} Because the set of all $ n\times n $ real symmetric matrices $ \Ss^n $ is convex,
the orthogonal projector onto $ \Ss^n $, $ \Pp_{\Ss^n}(\cdot):\R^{n\times n}\to\Ss^n $ is  $ \Pp_{\Ss^n}(\X)=(\X+\X^T)/2. $ Then $ \Pp_{\Ss_{nn}} $ satisfies
\begin{equation}\label{eq:pro_SNN}
\begin{aligned}
	\Pp_{\Ss_{nn}}(\y)&=\vvec\Big(\Pp_{\Ss^n}(\vvec^{-1}(\y))\Big)
	\\&=\vvec\left(\frac{1}{2}(\vvec^{-1}(\y)+(\vvec^{-1}(\y))^T\right)\\
	&=\frac{1}{2}(\y+\mathbf{P}_{n^2}\y),
\end{aligned}
\end{equation}
where $ \mathbf{P}_{n^2}\in\R^{n^2\times n^2} $ is an elementary matrix obtained by swapping row $ (k-1)n+j $ and row $ (j-1)n+k $ of the identity matrix for all $ 1\le k<j\le n $.
So  the flow \eqref{eq:Flow-n-nodes and symmetric} can be represented as 
\begin{equation}\label{eq:Flow-n-nodes and symmetric'}
	\begin{aligned}
		\dot{\x}_i
		=&K\sum_{j\in \N_i}(\x_j-\x_i)-\Hh_i^{\dag}(\Hh_i\x_i-\CC_i)+\frac{K_s}{2}(\mathbf{P}_{n^2}-\I_{n^2})\x_i.
	\end{aligned}
\end{equation}
The compact form of \eqref{eq:Flow-n-nodes and symmetric'} is
\begin{align}
	\dot{\x}&=-(\underbrace{K\LL_{\G_\ast}\otimes \I_{n^2}+\J_p}_{\J_{LP}})\x+\Q_{\CC},\label{eq:Flow-X and Symmetric}\\
	\J_p&=\mathrm{diag}\{\Hh^{\dag}_i\Hh_i+\frac{K_s}{2}(\I_{n^2}-\mathbf{P}_{n^2})\}_i,\
	\Q_{\CC}=\col\{\Hh^{\dag}_i\CC_i\}_i.\notag
\end{align}
Because $ \J_{LP}\succeq\0 $,  there exists $ \X_s^*(\x_0)\in\R^{n\times n} $ such that $ \vvec^{-1}(\x_i(t)) $ for any $ i\in\V $ converges to $ \X_s^*(\x_0) $ exponentially,  for any initial value $ \x_0 $. Moreover, the rate of exponential convergence is the minimum non-zero eigenvalue of $ \J_{LP},  r_s(K,K_s,\G_\ast)=\lambda_{\rank(\J_{LP})}(\J_{LP}). $

Because $ \rank(\Hh_i^{\dag}\Hh_i)=\rank(\Hh_i) $ and $ \rank(\I_{n^2}-\mathbf{P}_{n^2})=n(n-1)/2, $ we have
\begin{align*}
	\rank(\J_p)\le& n\big(\rank(\Hh_i^{\dag}\Hh_i)+\rank(\frac{K_s}{2}(\I_{n^2}-\mathbf{P}_{n^2}))\big)\\\le& n(n+\frac{n^2-n}{2})=\frac{n^3+n^2}{2}<n^3,\ \text{if}\ n\ge2.
\end{align*} 
Then $ \lambda_{n^3}(\J_p)=0 $. Moreover,  $ \lambda_1(\J_p)\le1+K_s $ follows from \begin{align*}
	\lambda_1(\J_p)\le&\lambda_1(\diag\{\Hh_i^{\dag}\Hh_i\}_i)+\lambda_1(\frac{K_s}{2}\I_n\otimes(\I_{n^2}-\mathbf{P}_{n^2})).
\end{align*} Accordingly, if $ \rank(\Hh)\ne0 $,
\begin{align*}
	\rank(\J_{LP})&=n^3-\dim(\ker(\J_{LP}))>n^3-n^2,  
\end{align*}	since $ \dim(\ker(\J_{LP}))\le \min\{n^2-\text{rank}(\Hh),(n^2+n)/2\}. $
Consequently, from Weyl's inequality (\cite{franklin2012matrix}), for all $ K>0, $ 
\begin{align*}
	&\lambda_{n^3-n^2+k}(\J_{LP})\le\lambda_{n^3-n^2+k}(K\LL_{\G_\ast}\otimes \I_{n^2})+\lambda_1(\J_p)\\=&0+\lambda_1(\J_p)\le1+K_s,  \ \forall  k=1,\cdots,n^2. 
\end{align*}
Similarly, we also have
\begin{align*}
	\lambda_{n^3-n^2+k}(\J_{LP})&\le\lambda_{n^3-n^2+k}(\mathrm{diag}\{\frac{K_s}{2}(\I_{n^2}-\mathbf{P}_{n^2})\}_i)\\&\quad+\lambda_{1}(K\LL_{\G_\ast}\otimes \I_{n^2})+\lambda_1(\diag\{\Hh_i^{\dag}\Hh_i\}_i) \\
	&=0+K\lambda_{1}(\LL_{\G_\ast})+1,\ \forall k=1,\cdots,n^2,
\end{align*} due to  $$ \rank(\diag\{(\I_{n^2}-\mathbf{P}_{n^2})\}_i)=(n^3-n^2)/2\le n^3-n^2. $$ As a result, for  all  $ K>0 $ and $ K_s>0, $\[ r_s(K,K_s,\G_\ast)\le\min\{1+K_s, 1+K\lambda_1(\LL_{\G_\ast})\}.\quad~  \square \]
\subsection{Full Data Partition}\label{sec:full}

This section investigates the following full data partition over the graph $\mathrm{G}$ along the rows and columns of the matrices $\A,\B,\CC$. The distributed stability verification problem discussed in Section 3.1 falls into the following category of partitions,   where one can group every $ m $ rows of the matrix $ A $ in (\ref{ns}) together into a block for each node.

\begin{assumption}\label{assu_C3_2} (Full Data Partition) Node $ i $ holds the $ i $-th row of $ \A $, the $ i $-th column of $ \B $, and  the $ i $-th column of $ \CC $. 
\end{assumption}
\medskip

In this case, the equation \eqref{eq:Sylvester} can be rewritten as 
\begin{equation}\label{eq:full_coupled}
	\sum_{i=1}^n(\ee_i(\A^T)_i^T\X+\X\B_i\ee_i^T)=\sum_i^n\CC_{i}\ee_i^T.
\end{equation}
The local data for different nodes are coupled as a summation equation. We introduce auxiliary variables $ \mathbf{Z}_i $ for each node to decouple \eqref{eq:full_coupled}, where for all $ i\in \mathrm{V}$ it holds
\[\ee_i(\A^T)_i^T\X+\X\B_i\ee_i^T+\sum_{j=1}^n \mathbf{W}_{ij}(\mathbf{Z}_i-\mathbf{Z}_j) =\CC_{i}\ee_i^T.\]
For $ i\in\V$, we define the following affine subspace 
\begin{equation}\label{eq:spaceEz_i}
	\begin{aligned}
		&\E_i^{\text{Aug}}=\Big\{\y=\vvec([\X,\mathbf{Z}])\in\R^{n^2(1+n)}: \\
		&\ \  \ee_i(\A^T)_i^T\X+\X\B_i\ee_i^T+\sum_{j=1}^n \mathbf{W}_{ij}(\mathbf{Z}_i-\mathbf{Z}_j)=\CC_{i}\ee_i^T \Big\},
\end{aligned} \end{equation} 
and the projection onto it
$
\Pp_{\E_i^{\text{Aug}}}: \R^{n^2(1+n)}\to\E_i^{\text{Aug}}.
$ 

\begin{mybox}{Augmented Consensus + Projection Flow (\cite{dengSyl})}
         Let $K>0$ be a given constant. 

          \medskip
          
          {\bf Initialize}: $\mathbf{x}_i(0) \in \mathbb{R}^{n^2}$ and $\mathbf{z}_i(0) \in \mathbb{R}^{n^3}$  for all $i\in\mathrm{V}$. 

             \medskip
          
      {\bf Flow}: For each $i\in \mathrm{V}$ and all $t\geq 0$, the $\mathbf{y}_i(t)=(\mathbf{x}_i(t),\mathbf{z}_i(t))$ are governed by   
\begin{equation}\label{eq:row+Flow-n-nodes}
	\dot{\y}_i(t)
	=K\Big(\sum_{j=1}^{n}\mathbf{W}_{ij}(\y_j(t)-\y_i(t)\Big)+\Pp_{\E_i^{\text{Aug}}}(\y_i(t))-\y_i(t). 
\end{equation}
\end{mybox}

\begin{theorem}\label{thm:row+column convergence}
	Suppose that the matrix equation  \eqref{eq:Sylvester} admits at least one exact solution and Assumption \ref{assu_C3_2} holds. Then, along \eqref{eq:row+Flow-n-nodes} and  for any initial value $ \y_0=\col\{\y_i(0)\}_i $,  there exists $ \X^*(\y_0)\in\R^{n\times n} $ as a solution to \eqref{eq:Sylvester} such that  $	\lim_{t\to \infty}
	\vvec^{-1}(\x_i(t))= \X^*(\y_0), \ i\in\V. $
	  \end{theorem}

Actually, \eqref{eq:row+Flow-n-nodes} can be interpreted by applying the affine subspace $ \E_i^{\rm Aug} $ to  \eqref{eq:Flow-n-nodes}. Consequently, the result of Theorem \ref{thm:row+column convergence} follows from the Theorem \ref{thm:convergence}. The proof of Theorem  \ref{thm:row+column convergence}  is therefore omitted.

\section{Generalized Sylvester Equations: Augmented Saddle-Point  Flows}
 \begin{mybox}{Generalized Network Sylvester Equations}
 The following equation is the generalized  Sylvester matrix equation with respect to an unknown matrix $ \X \in \R^{n\times n} $:
\begin{equation}\label{eq:geSylvester}
	\A\X\B=\mathbf{F}, \ \A, \B, \mathbf{F}\in\R^{n\times n}. 
\end{equation}
The least-squares solutions to this equation are defined via the following  optimization problem:
\begin{align}\label{LSM}
\min_{\mathbf{X}\in\mathbb{R}^{n\times n}
} \big\|\A\X\B-\mathbf{F}\big\|^2,
\end{align}
which yields a unique solution $\mathbf{X}^\star=(\mathbf{A}^\top\mathbf{A})^{-1} \mathbf{A}^\top\mathbf{F}\mathbf{B}^\top (\mathbf{B}\mathbf{B}^\top)^{-1}$ if ${\rm rank}(\mathbf{A})={\rm rank}(\mathbf{B})=n$.

\end{mybox}

With a slight abuse of notation, throughout this section we will denote the $i$-th row of a matrix $\mathbf{P} \in \mathbb{R}^{n\times n}$ as $\mathbf{P}_{i} \in \mathbb{R}^{1\times n}$, and the $i$-th column as $\mathbf{P}_i \in \mathbb{R}^{n\times 1}$. Whether $\mathbf{P}_i$ represents a row or column vector will be specified in the context of the problem under investigation.

\subsection{Row-Column-Column Partition}

The following partition of the data $\A,\B,\mathbf{F}$ over the graph $\mathrm{G}$ defines an information structure. 

\begin{assumption}\label{assu_C3_3}(Row-Column-Column Partition) Each node $ i\in \V$ holds the $i$-th row of  $ \A$, and the $i$-th columns of  $\B $ and   $\mathbf{F}$. 
\end{assumption}

The previous vectorization technique 
$$
{\rm vec} (\A\X\B)=(\B^\top\otimes \A) {\rm vec}(\X) ={\rm vec}(\mathbf{F})
$$
will lead to an incompatible information structure among the nodes, even though one obtains a standard linear equation after vectorization. To address this information mismatch, one may introduce auxiliary variables $\mathbf{X}^{(i)}\in \mathbb{R}^{n\times n}$ and $\mathbf{Y}^{(i)}\in \mathbb{R}^{n\times n}$, and reformulate (\ref{LSM}) as 

\begin{equation}  \label{reformation1}
\begin{aligned}
\min\qquad &  \sum_{i=1}^n \big\|    \mathbf{Y}^{(i)} \mathbf{B}_i -\mathbf{F}_i\big\|^2 \\
{\rm s.t.} \qquad  &    \mathbf{Y}^{(i)} =  \mathbf{Y}^{(j)}, \ i,j\in\mathrm{V};  \\
 \qquad  &    \mathbf{X}^{(i)} =  \mathbf{X}^{(j)}, \ i,j\in\mathrm{V};\\
  \qquad  &   \mathbf{A}_i \mathbf{X}^{(i)}= \mathbf{Y}^{(i)}_i \ i\in\mathrm{V}. 
\end{aligned}
\end{equation}
Here $\mathbf{B}_i$ is the $i$-th column, $\mathbf{F}_i$ is the $i$-th column, $\mathbf{A}_i$ is the $i$-th row, and $\mathbf{Y}^{(i)}_i$ is the $i$-th row of their respective matrices. 

The equivalence between  (\ref{LSM}) and  (\ref{reformation1}) can be verified by simple matrix algebra. A remarkable property of (\ref{reformation1}) is that the cost function and constraints become completely separable at all the nodes in $\mathrm{V}$, in compliance with the Row-Column-Column data partition outlined in Assumption \ref{assu_C3_3}. As a result, the idea of saddle-point flow can be applied to (\ref{reformation1}), resulting in a distributed solution to (\ref{LSM}).  

To derive the saddle-point flow, we only need to write down the Lagrangian of the problem  (\ref{reformation1}). We introduce dual variables (Lagrange multipliers) $\bm{\lambda}_i \in \mathbb{R}^{n\times n},\bm{\mu}_i \in \mathbb{R}^{n\times n},\bm{\beta}_i \in \mathbb{R}^{n\times n}$ for each $i\in \mathrm{V}$, corresponding to the equality constraints. Define
\begin{equation*}
 \mathpzc{Y}  =  \begin{pmatrix}
\mathbf{Y}^{(1)}  \\ 
\vdots \\
\mathbf{Y}^{(n)} 
\end{pmatrix} ,\ \ \mathpzc{X}(t) =  \begin{pmatrix}
\mathbf{X}^{(1)}  \\ 
\vdots \\
\mathbf{X}^{(n)},
\end{pmatrix} 
\end{equation*}
and
\begin{equation*}
\bm{\lambda}  =  \begin{pmatrix}
\bm{\lambda}_1  &\cdots & \bm{\lambda}_n 
\end{pmatrix} ,\ \ \bm{\mu}  =  \begin{pmatrix}
\bm{\mu}_1 &\cdots & \bm{\mu}_n 
\end{pmatrix}. 
\end{equation*}

The Lagrangian associated with  (\ref{reformation1}) can then  be computed as 
\begin{align*}
\mathscr{L}:&=\frac{1}{2}\sum_{i=1}^n \big\|    \mathbf{Y}^{(i)} \mathbf{B}_i -\mathbf{F}_i\big\|^2\\& \qquad + \bm{\lambda}  (\mathbf{L}_{\mathrm{G}}\otimes \mathbf{I}_n) \mathpzc{Y}    + \bm{\mu}  (\mathbf{L}_{\mathrm{G}}\otimes \mathbf{I}_n) \mathpzc{X} \\
&  \qquad  \qquad + \frac{1}{2}\sum_{i=1}^n \bm{\beta}_i \Big( \mathbf{A}_i \mathbf{X}^{(i)}-\mathbf{Y}^{(i)}_i\Big). 
\end{align*}
Note that, here we apply block transpose and by definition
\begin{equation*}
 \mathpzc{Y}(t)^\top =  \begin{pmatrix}
\mathbf{Y}^{(1)}  & 
\cdots&
\mathbf{Y}^{(n)} 
\end{pmatrix} ,\ \ \mathpzc{X}(t)^\top =  \begin{pmatrix}
\mathbf{X}^{(1)} &
\cdots&
\mathbf{X}^{(n)} 
\end{pmatrix}. 
\end{equation*}

This Lagrangian function $\mathscr{L}$ will allow us to apply the classical Arrow-Hurwicz-Uzawa saddle-point flow and derive a distributed matrix equation flow. However, since the Laplacian is not of full rank, convergence is not globally guaranteed, similar to the {Arrow-Hurwicz-Uzawa Linear Equation  Flow} discussed in Section \ref{sec24}.  We can further add regularizations to $\mathscr{L}$  and derive
\begin{align*}
\mathscr{L}^\ast:&=\mathscr{L} +\frac{1}{2} \mathpzc{Y} ^\top \big(\mathbf{L}_{\mathrm{G}}\otimes \mathbf{I}_n \big) \mathpzc{Y}  \\
&  \qquad  +\frac{1}{2} \mathpzc{X} ^\top \big(\mathbf{L}_{\mathrm{G}}\otimes \mathbf{I}_n \big) \mathpzc{X}   + \frac{1}{2}\sum_{i=1}^n \Big\| \mathbf{A}_i \mathbf{X}^{(i)}-\mathbf{Y}^{(i)}_i\Big\|^2.
\end{align*}
These regularization terms are crucial in ensuring convergence of the resulting saddle-point flow. The first two Laplacian regularization terms force the $\mathbf{X}^{(i)}$ and the $\mathbf{Y}^{(i)}$ to reach a common value asymptotically, an idea first proposed in (\cite{Wang_Elia_2010}) which will be further discussed in Chapter 4. The last term, on the other hand, enforces the last equality constraint in (\ref{reformation1}). Applying the saddle-point flow to $\mathscr{L}^\ast$, we obtain the following Saddle-point Matrix Equation Flow. 

\begin{mybox}{Saddle-point Matrix Equation Flow (\cite{zengtc})}

          
          {\bf Initialize}: $\mathbf{X}^{(i)}(0), \mathbf{Y}^{(i)}(0),\bm{\lambda}_i(0),\bm{\mu}_i(0),\bm{\beta}_i(0) \in\mathbb{R}^{n\times n}$  for all $i\in\mathrm{V}$. 

{\bf Flow}: The $(\mathpzc{Y}(t),\mathpzc{X}(t),\bm{\lambda}(t),\bm{\mu}(t),\bm{\beta}(t))$ evolves along
\begin{align}\label{saddle_matrix_equations}
\begin{pmatrix}
\dot{\mathpzc{Y}}(t) \\ 
\dot{\mathpzc{X}}(t)\\
\dot{\bm{\lambda}}(t) \\ 
\dot{\bm{\mu}}(t)\\
\dot{\bm{\beta}}(t)
\end{pmatrix}   =\begin{pmatrix}
-\nabla_{\mathpzc{Y}} \mathscr{L}^\ast\\ 
-\nabla_{\mathpzc{X}} \mathscr{L}^\ast\\
\nabla_{\bm{\lambda}} \mathscr{L}^\ast\\ 
\nabla_{\bm{\mu}} \mathscr{L}^\ast\\
\nabla_{\bm{\beta}} \mathscr{L}^\ast
\end{pmatrix}.
\end{align}
\end{mybox}

\begin{theorem}\label{thm_xianlin_1}
Suppose ${\rm rank}(\mathbf{A})={\rm rank}(\mathbf{B})=n$ and   the unique least-squares  solution to the generalized Sylvester equation (\ref{eq:geSylvester}) is 
$\mathbf{X}^\star=(\mathbf{A}^\top\mathbf{A})^{-1} \mathbf{A}^\top\mathbf{F}\mathbf{B}^\top (\mathbf{B}\mathbf{B}^\top)^{-1}$. Let Assumption \ref{assu_C3_3} hold.  Then along the Saddle-point Matrix Equation flow (\ref{saddle_matrix_equations}), there holds
$$
\lim_{t\to \infty} \mathbf{X}^{(i)}(t)= \mathbf{X}^\star
$$
for which the convergence rate is exponential. 
\end{theorem}
\noindent{\it Proof.} The proof can be established in a few steps. First of all, one can easily verify by direct computation of KKT conditions of the problem (\ref{reformation1}) that under the condition of the generalized Sylvester equation (\ref{eq:geSylvester}),the Saddle-point Matrix Equation Flow $(\mathpzc{Y}_\ast,\mathpzc{X}_\ast,\bm{\lambda}_\ast,\bm{\mu}_\ast,\bm{\beta}_\ast)$ always admit at least one equilibrium.  Moreover,  for any equilibrium  there must hold that $\mathpzc{X}_\ast=\mathbf{X}^\star$.  So one only needs to prove that all trajectories of the flow indeed converge to an equilibrium, for which the convergence must be exponential since the flow is a  linear dynamical system. 

To establish convergence, one may construct the following Lyapunov function
\begin{align*}
V&:=\frac{1}
{2}\|\mathpzc{Y}(t)-\mathpzc{Y}_\ast\|^2+\frac{1}
{2}\|\mathpzc{X}(t)-\mathpzc{X}_\ast\|^2+ \frac{1}
{2}\|\bm{\lambda}(t)-\bm{\lambda}_\ast\|^2\\
&\ \ \ \ \ \ \ \ +\frac{1}
{2}\|\bm{\mu}(t)-\bm{\mu}_\ast\|^2+\frac{1}
{2}\|\bm{\beta}(t)-\bm{\beta}_\ast\|^2.
\end{align*}
Here we have selected a fixed equilibrium $(\mathpzc{Y}_\ast,\mathpzc{X}_\ast,\bm{\lambda}_\ast,\bm{\mu}_\ast,\bm{\beta}_\ast)$. In fact, it holds that 
$$
\dot V\leq 0
$$
along Saddle-point Matrix Equation Flow, implying that any ball centering at $(\mathpzc{Y}_\ast,\mathpzc{X}_\ast,\bm{\lambda}_\ast,\bm{\mu}_\ast,\bm{\beta}_\ast)$ with a finite radius is a compact and positive invariant set of the flow. 

The last step of the proof can be established by showing that the set 
$$
\mathcal{M}:=0\{(\mathpzc{Y},\mathpzc{X},\bm{\lambda},\bm{\mu},\bm{\beta}): \dot V=0\}
$$
consists of only eqilibriums of the flow. The desired theorem follows from the LaSalle's invariance principle. For more detailed computation, we refer the readers to Proposition 4.2 of (\cite{zengtc}). \hfill$\square$
\subsection{Row-Row-Row Partition}

Next, we consider the following partition of the data $\A,\B,\mathbf{F}$ over the graph $\mathrm{G}$. 

\begin{assumption}\label{assu_C3_4}(Row-Row-Row  Partition) Each node $ i\in \V$ holds the $i$-th rows of  $ \A$,   $\B $,  and   $\mathbf{F}$. 
\end{assumption}

Under this new data partition, we may introduce auxiliary variables $\mathbf{Y}^{(i)}\in \mathbb{R}^{n\times n},\mathbf{Z}^{(i)}\in \mathbb{R}^{n\times n}$, and reformulate (\ref{LSM}) as 

\begin{equation}  \label{reformation2}
\begin{aligned}
\min\qquad &  \sum_{i=1}^n \big\|    \mathbf{A}_i \mathbf{Y}^{(i)}  -\mathbf{F}_i\big\|^2 \\
{\rm s.t.} \qquad  &    \mathbf{Y}^{(i)} =  \mathbf{Y}^{(j)}, \ i,j\in\mathrm{V};  \\
 \qquad  &    \mathbf{Y}^{(i)}/n -  \mathbf{X}_i \mathbf{B}_i +\sum_{j=1}^n \mathbf{W}_{ij} \big(\mathbf{Z}^{(i)}-\mathbf{Z}^{(j)} \big)=  0, \   i\in\mathrm{V}. 
\end{aligned}
\end{equation}
Here in (\ref{reformation2}), the $\mathbf{A}_i,\mathbf{B}_i,\mathbf{F}_i$ is the $i$-th row of  $\mathbf{A},\mathbf{B},\mathbf{F}$, respectively; $\mathbf{X}_i$ is the $i$-th column of $\mathbf{X}$. To see (\ref{reformation2}) is equivalent to (\ref{LSM}), one only needs to see from the second constraint that 
$$
\sum_{i=1}^n\mathbf{Y}^{(i)}/n=\sum_{i=1}^n  \mathbf{X}_i \mathbf{B}_i =\mathbf{X}\mathbf{B}.
$$
Then with the first constraint, it holds
\begin{align*}
    \sum_{i=1}^n \Big\|    \mathbf{A}_i \mathbf{Y}^{(i)}  -\mathbf{F}_i\Big\|^2=\sum_{i=1}^n \Big\|    \mathbf{A}_i   \mathbf{X} \mathbf{B}   -\mathbf{F}_i\Big\|^2=\Big\|    \mathbf{A}  \mathbf{X} \mathbf{B}   -\mathbf{F}\Big\|^2. 
\end{align*}
A regularized  Lagrangian associated with  (\ref{reformation1}) can then  be formulated  as 
\begin{align*}
\mathscr{L}^\dagger:&=    \frac{1}{2}\sum_{i=1}^n \Big\|    \mathbf{A}_i \mathbf{Y}^{(i)}  -\mathbf{F}_i\Big\|^2 + \bm{\lambda} (\mathbf{L}_{\mathrm{G}}\otimes \mathbf{I}_n) \mathpzc{Y}  \\  
&  \qquad  \qquad +  \sum_{i=1}^n \bm{\mu}_i \Big(\mathbf{Y}^{(i)}/n -  \mathbf{X}_i \mathbf{B}_i +\sum_{j=1}^n \mathbf{W}_{ij} \big(\mathbf{Z}^{(i)}-\mathbf{Z}^{(j)} \big)\Big)\\
&\quad \qquad \qquad \qquad +\frac{1}{2} \mathpzc{Y} ^\top \big(\mathbf{L}_{\mathrm{G}}\otimes \mathbf{I}_n \big) \mathpzc{Y} +\frac{1}{2} \bm{\mu} ^\top \big(\mathbf{L}_{\mathrm{G}}\otimes \mathbf{I}_n \big) \bm{\mu}. 
\end{align*}
 \begin{mybox}{Damped Saddle-point Matrix Equation Flow (\cite{zengtc})}

          
          {\bf Initialize}: $\mathbf{X}_i(0)\in\mathbb{R}^{n\times 1}, \mathbf{Y}^{(i)}(0),\mathbf{Z}^{(i)}(0),\bm{\lambda}_i(0),\bm{\mu}_i(0) \in\mathbb{R}^{n\times n}$  for all $i\in\mathrm{V}$. 

{\bf Flow}: The $(\mathbf{X}(t),\mathpzc{Y}(t),\mathpzc{Z}(t),\bm{\lambda}(t),\bm{\mu}(t)$ evolves along
\begin{align}\label{d-saddle_matrix_equations}
\begin{pmatrix}
\dot{\mathpzc{X}}(t) \\ 
\dot{\mathpzc{Y}}(t)\\
\dot{\mathpzc{Z}}(t)\\
\dot{\bm{\lambda}}(t) \\ 
\dot{\bm{\mu}}(t)
\end{pmatrix}   =\begin{pmatrix}
-\nabla_{\mathpzc{X}} \mathscr{L}^\dagger\\ 
-\nabla_{\mathpzc{Y}} \mathscr{L}^\dagger\\
-\nabla_{\mathpzc{Z}} \mathscr{L}^\dagger\\
\nabla_{\bm{\lambda}} \mathscr{L}^\dagger+\frac{d}{dt} \nabla_{\bm{\lambda}} \mathscr{L}^\dagger\\ 
\nabla_{\bm{\mu}} \mathscr{L}^\dagger 
\end{pmatrix}.
\end{align}
\end{mybox}

\begin{remark}
The original flow proposed in \cite{zengtc} contains an additional damping term on the $\bm{\mu}$ dynamics, which is not essential for the convergence. 
\end{remark}

\begin{theorem}\label{xianlin-2}
Suppose ${\rm rank}(\mathbf{A})={\rm rank}(\mathbf{B})=n$ and   the unique least-squares  solution to the generalized Sylvester equation (\ref{eq:geSylvester}) is 
$\mathbf{X}^\star=(\mathbf{A}^\top\mathbf{A})^{-1} \mathbf{A}^\top\mathbf{F}\mathbf{B}^\top (\mathbf{B}\mathbf{B}^\top)^{-1}$. Let Assumption (\ref{assu_C3_4}) hold.  Then along the Damped Saddle-point Matrix Equation Flow (\ref{d-saddle_matrix_equations}), there holds
$$
\lim_{t\to \infty} \mathbf{X}(t)= \mathbf{X}^\star
$$
for which the convergence rate is exponential. 
\end{theorem}
\noindent{\it Proof}. This theorem can be established following the same steps as the proof of Theorem \ref{thm_xianlin_1}. See a detailed analysis from Proposition 4.6 of (\cite{zengtc}). \hfill$\square$

 \section{Bibliographic Remarks}
Theorem \ref{thm:convergence}, Theorem \ref{thm:sym-convergence}, and Theorem \ref{thm:row+column convergence} for the Sylvester Equation flows are directly from \cite{dengSyl}. Theorem \ref{thm_xianlin_1} for Saddle-point Matrix Equation flow and Theorem \ref{xianlin-2} for the Damped Saddle-point Matrix Equation Flow are refined and taken from \cite{zengtc}. By explicitly recognizing the underlying Lagrangians for the flows developed in \cite{zengtc}, the saddle-point flow structure is revealed in the current presentation.

\chapter{Distributed Convex Optimization Flows}
In this chapter, we move to network flows that solve distributed optimization problems over the graph $\mathrm{G}$. In the simplest setting, a network convex optimization problem is presented below. 
\begin{mybox}
    {\bf Network Convex Optimization}

{\em Information Structure}. {Each node $i\in\mathrm{V}$ holds $f_i(\cdot):\mathbb{R}^m \rightarrow \mathbb{R}$ as a private and convex function to agent $i$. 

 \medskip
 
 {\em System-level Goal}. All agents solve the following network-level optimization problem at each node.
      \begin{align} \label{network-optimization}
\min_{\mathbf{x}\in\mathcal{X} } f(\mathbf{x}):=\sum_{i=1}^n f_i(\mathbf{x}). 
\end{align}
where $\mathcal{X}\subseteq\mathbb{R}^m$ is the decision space.}

\end{mybox}

The decision set $\mathcal{X}$ may be common knowledge of all agents in $\mathrm{V}$, or each agent $i$ has its local decision set $\mathcal{X}_i$ and the intersection of all local decision sets form the common decision space $\mathcal{X}=\cap_{i=1}^n \mathcal{X}_i$. The decision set $\mathcal{X}$ or $\mathcal{X}_i$ can be general convex sets or specified by equality and inequality constraints.

\section{Distributed Diminishing Gradient Flow}

Let $\mathcal{X}=\mathbb{R}^m$ be the common decision space. The Distributed Gradient Flow is a combination of the consensus flow and the gradient flow with a diminishing stepsize to overcome the residual of local gradients when the consensus is reached.
 \begin{mybox}{Distributed Diminishing Gradient Flow}
       Let $\gamma(t):t\geq0$ be a time-varying stepsize. 

         \medskip
          
          {\bf Initialize}: $\mathbf{x}_i(0) \in \mathbb{R}^m$, $i\in\mathrm{V}$. 

             \medskip
          
      {\bf Flow}: For each $i\in \mathrm{V}$ and all $t\geq 0$, the $\mathbf{x}_i(t)$ is governed by   
\begin{align}
\label{distributed-gradient}
\dot{\mathbf{x}}_i(t) &= \sum\limits_{j=1}^n \mathbf{W}_{ij} (\mathbf{x}_j(t)- \mathbf{x}_i(t)) -\gamma(t)\nabla f_i(\xb_i(t)). 
\end{align}

\end{mybox}

\begin{definition}
\label{def:strcon}
Let $g(\cdot):\mathcal{X}\subseteq\mathbb{R}^m \to \mathbb{R}$ be a continuously differentiable function. Then $g(\cdot)$ is  $\mu$-strongly convex if it holds
$$
g(\bfx) \geq g(\bfy) + \nabla g(\bfy)^{\ts}(\bfx - \bfy) + \frac{\mu}{2} \| \bfx - \bfy \|^2 
$$
for all $\bfx,\bfy\in\calX$. 
\end{definition}

\begin{theorem}\label{thm-4.1}
Assume that $ \sum_{i=1}^n f_i(\mathbf{x})$ is $\mu$-strongly convex and $f_i$ is Lipschitz continuous for each $i\in\mathrm{V }$ over $\mathbb{R}^m$ and the stepsize $\gamma(t)=\mathcal{O}(1/t)$. Then 
the Distributed Diminishing  Gradient Flow (\ref{distributed-gradient}) ensures for all $i\in \mathrm{V}$ that
\begin{align}
\lim_{t \to \infty}  \mathbf{x}_i(t)  =s^\star:=\arg \min_{\mathbf{x}\in \mathbb{R}^m} \sum_{i=1}^n f_i(\mathbf{x})
\end{align}
Moreover, the convergence rate is $\mathcal{O}\bigg(\frac{1}{t^{\min(1-\epsilon,\frac{\mu}{2n})}}\bigg)$ for any $0<\epsilon<1$.
\end{theorem}
\noindent{\em Proof}: The Distributed Diminishing Gradient Flow (\ref{distributed-gradient}) can be written compactly as 
\begin{equation}
\begin{aligned}
\dot{\mathbf{x}} &= -\Lc\mathbf{x}-\gamma(t)\Fb(\xb),
\end{aligned}
\end{equation}
where we have defined $\Lc:=\Lb_G\otimes \mathbf{I}_m$, $\xb:=[\xb_1^\top,\dots,\xb_n^\top]^\top$, $ \Fb(\xb):=[\nabla f_1(\xb_1)^\top,\dots,\nabla f_n(\xb_n)^\top]^\top$. 

We have denoted before and stress again here that we let $\Sb\in\mathbb{R}^{n\times(n-1)}$ as a matrix whose rows are eigenvectors corresponding to nonzero eigenvalues of $\mathbf{L}_{\mathrm{G}}$,  satisfying
\begin{equation}\label{eq-S1}
\begin{aligned}
    \Sb^\top\mathbf{1}_n &=0\\
    \mathbf{I}_n &= \Sb\Sb^\top +\mathbf{1}_n\mathbf{1}_n^\top/n \\ \Sb^\top \Sb &= \mathbf{I}_{n-1}\\
    \Sb^\top\mathbf{L}_{\mathrm{G}}\Sb&=\Lambda:=\diag\{\lambda_2,\ldots,\lambda_n\}. 
\end{aligned}
\end{equation}

We define $\Sbb:=\mathbf{S}\otimes \mathbf{I}_m$, $\Ibb:=\frac{1}{\sqrt{n}}\mathbf{1}_n\otimes\mathbf{I}_m$, and define $\sbf=\mathbf{1}_n\otimes s^\star$.
It is clear that $\Ibb^\top\Fb(\sbf)=\mathbf{0}_{m}$ and then there exists a $\vb^\ast$ satisfying $\Lc\vb^\ast=\Fb(\sbf)$ as $\Ibb^\top\Lc=\mathbf{0}$. Thus we conclude that $\xb^\ast=\sbf$ and $\vb^\ast$ are the equilibrium of \eqref{SPF_tight}.

Next, we define $\xchc:=\Sbb^\top(\xb-\sbf)$ and $\xpic:=\mathbb{I}^\top(\xb-\sbf)$. Then 

\begin{equation}
    \label{SPF_tight}
\begin{aligned}
\dot{\overline{\xb}}_\perp &= -\Lambda\xchc-\gamma (t)\Sbb^\top(\Fb(\xb)-\Fb(\sbf)), \\
\dot{\overline{\xb}}_\parallel &= -\gamma(t)\mathbb{I}^\top(\Fb(\xb)-\Fb(\sbf)).
\end{aligned}
\end{equation}
We examine two Lyapunov functions for the flow:
\begin{itemize}
\item[(i)] For $V_1=\frac{1}{2}\|\xchc\|^2$, it holds
\begin{equation}
\label{DGF:V1}
    \begin{aligned}
      \dot{V}_1
      &\leq -\xchc^\top\Lambda\xchc+\gamma(t)L_f\|\xchc\| (\|\xchc\|+\|\xpic\|),  
    \end{aligned}
\end{equation}
where the first inequality is derived from the fact
\begin{equation}
\label{eq:LF}
    \begin{aligned}
        \|\Fb(\xb)-\Fb(\sbf)\|\leq L_f (\|\xchc\|+\|\xpic\|)
    \end{aligned}
\end{equation}
for some $L_f>0$,  which is 
obtained from that $f_i$ is Lipschitz continuous for each $i\in\mathrm{V
}$ and $\xb-\sbf=\Sbb\xchc+\mathbb{I}\xpic$. 
\item[(ii)] For $V_2=\frac{1}{2}\|\xpic\|^2$,  it holds
\begin{equation}
\label{DGF:V2}
    \begin{aligned}
      \dot{V}_2\leq \gamma(t)L_f\|\xpic\| \|\xchc\|-\gamma(t)\frac{\mu}{n} \|\xpic\|^2,  
    \end{aligned}
\end{equation}
which is obtained by $\sum_{i=1}^n f_i$ is $\mu$-strongly convex.
\end{itemize}

Now, we define $V=V_1+V_2$. As $\lim_{t \to \infty}\gamma(t)=0$, it is easy to obtain $V(t)$ is upper bounded as $\dot{V}(t)\leq 0$ for large enough $t$, so $\|\xchc(t)\|$ and $\|\xpic(t)\|$ are upper bounded. With \eqref{DGF:V1}, we further note that $\|\xchc(t)\|=\mathcal{O}(1/t)$. Then

\[
\dot{V}_2\leq -\gamma(t)\frac{\mu}{n}V_2+ \mathcal{O}(\frac{1}{t^2}).
\]

Similar to the conclusion in Theorem \ref{C2.3-thm2}, we have 
$V_2(t) = \mathcal{O}\bigg(\frac{1}{t^{\min(2-2\epsilon,\frac{\mu}{n})}}\bigg)$ for sufficiently small $\epsilon>0$, so is $\|\xpi(t)\|^2$. With the fact $\|\xchc\|^2=\mathcal{O}(1/t)$ and $\|\xb-\sbf\|^2=\|\xch\|^2+\|\xpi\|^2$, we have 

$$\|\xb_i(t)-s^\ast\|= \mathcal{O}\bigg(\frac{1}{t^{\min(1-\epsilon,\frac{\mu}{2n})}}\bigg)$$ for sufficiently small $\epsilon>0$.
The proof is complete. \hfill$\square$

\section{Distributed L-Regularized Saddle-Point Flow}
Let $\mathcal{X}=\mathbb{R}^m$. The network convex optimization problem (\ref{network-optimization}) can be equivalently written as
\begin{equation} 
\begin{aligned}
\min_{\xb}\qquad &  \tilde{f}(\mathbf{x}):=\sum_{i=1}^n f_i(\mathbf{x}_i) \\
{\rm s.t.} \qquad  &   \big(\mathbf{L}_{\mathrm{G}}\otimes \mathbf{I}_m\big) \xb=0.
\end{aligned}\label{LaplaceOpt}
\end{equation}
 Here with slight abuse of notation, $\mathbf{x}_i \in\mathbb{R}^m$ represents a local decision at node $i$, $\mathbf{x}$ is the vector stacking all $\mathbf{x}_i$, and $\mathbf{L}_{\mathrm{G}}$ is the Laplacian of the graph $\mathrm{G}$. This new representation falls into the constrained optimization problem  (\ref{eq:wang_opt}), for which the Lagrangian is 
 $$
 \mathscr{L}:=\sum_{i=1}^n f_i(\mathbf{x}_i) + \mathbf{v}^{\top} \big(\mathbf{L}_{\mathrm{G}}\otimes \mathbf{I}_m\big) \xb.
 $$

  The Arrow-Hurwicz-Uzawa (A-H-U) Flow   (\cite{arrow:58})  can then be applied, leading to the following continuous flow in the form of (\ref{eq:wang_model}):
 \begin{equation}
\begin{aligned}
\dot{\mathbf{x}}_i(t) &=   \sum\limits_{j=1}^n \mathbf{W}_{ij} (\mathbf{v}_j(t)- \mathbf{v}_i(t))-\nabla f_i(\xb_i(t)), \\
\dot{\vb}_i(t)&=\sum\limits_{j=1}^n \mathbf{W}_{ij} (\mathbf{x}_i(t)- \mathbf{x}_j(t))
\end{aligned}
\end{equation}
which naturally extends the Arrow-Hurwicz-Uzawa  Flow to a distributed network setting.  However, since $\mathbf{L}_{\mathrm{G}}$ is not of full rank, such a network Arrow-Hurwicz-Uzawa Flow does not provide global convergence guarantee.

This problem can be resolved by adding a Laplacian regularization term to the Lagrangian of the constrained optimization (\ref{LaplaceOpt}), an elegant solution proposed in (\cite{Wang_Elia_2010}). The new Lagrangian becomes
 $$
 \mathscr{L}_\ast:=\sum_{i=1}^n f_i(\mathbf{x}_i) + \mathbf{v}^{\top} \big(\mathbf{L}_{\mathrm{G}}\otimes \mathbf{I}_m\big) \xb+\frac{1}{2} \mathbf{x}^\top \big(\mathbf{L}_{\mathrm{G}}\otimes \mathbf{I}_n \big) \mathbf{x} 
 $$
under which we can derive the following Distributed L-Regularized Saddle-Point Flow   (\cite{Wang_Elia_2010}). 
 \begin{mybox}{Distributed L-Regularized Saddle-Point Flow (\cite{Wang_Elia_2010})}

          
          {\bf Initialize}: $\mathbf{x}_i(0) \in \mathbb{R}^m$, $\mathbf{v}_i(0) \in \mathbb{R}^m$ for all $i\in\mathrm{V}$. $\eta>0$. 

             \medskip
          
      {\bf Flow}: For each $i\in \mathrm{V}$ and all $t\geq 0$, the $\mathbf{x}_i(t)$, $\mathbf{v}_i(t)$ are governed by   
\begin{equation}
    \label{WE_SPF}
\begin{aligned}
\dot{\mathbf{x}}_i(t) &= \sum\limits_{j=1}^n \mathbf{W}_{ij} (\mathbf{x}_j(t)- \mathbf{x}_i(t))\\
& \qquad \qquad + \sum\limits_{j=1}^n \mathbf{W}_{ij} (\mathbf{v}_j(t)- \mathbf{v}_i(t))-\eta\nabla f_i(\xb_i(t)), \\
\dot{\vb}_i(t)&=\sum\limits_{j=1}^n \mathbf{W}_{ij} (\mathbf{x}_i(t)- \mathbf{x}_j(t)).
\end{aligned}
\end{equation}
\end{mybox}

\medskip

\begin{theorem}\label{thm-4.2}
Assume that $ \sum_{i=1}^n f_i(\mathbf{x})$ is $\mu$-strongly convex and $f_i$ is Lipschitz continuous for each $i\in\mathrm{V }$. The
  Distributed L-Regularized Saddle-Point Flow (\ref{WE_SPF}) ensures 
\begin{align}
\lim_{t \to \infty}  \mathbf{x}_i(t)  =s^\star=\arg \min_{\mathbf{x}\in \mathbb{R}^m} \sum_{i=1}^n f_i(\mathbf{x})
\end{align}
for all $i\in \mathrm{V}$. Moreover, the convergence is exponential.
\end{theorem}
\noindent{\em Proof}.  The  Flow (\ref{WE_SPF}) can be written tightly as 
\begin{equation}
    \label{SPF_tight1}
\begin{aligned}
\dot{\mathbf{x}} &= -\Lc\mathbf{x}-\Lc\mathbf{v}-\eta\Fb(\xb), \\
\dot{\vb}&=\Lc\mathbf{x},
\end{aligned}
\end{equation}
where $\Lc:=\Lb_G\otimes \mathbf{I}_m$, $\xb:=[\xb_1^\top,\dots,\xb_n^\top]^\top$, $\vb:=[\vb_1^\top,\dots,\vb_n^\top]^\top$, $ \Fb(\xb):=[\nabla f_1(\xb_1)^\top,\dots,\nabla f_n(\xb_n)^\top]^\top$]. 

We define $\Sbb:=\mathbf{S}\otimes \mathbf{I}_m$ and $\Ibb:=\frac{1}{\sqrt{n}}\mathbf{1}_n\otimes\mathbf{I}_m$.
Assume $s^\ast$ is the optimal solution of \eqref{network-optimization}. We define $\sbf=\mathbf{1}_n\otimes s^\ast$.
We know $\Ibb^\top\Fb(\sbf)=\mathbf{0}_{m}$ and then there exists a $\vb^\ast$ satisfying $\Lc\vb^\ast=\Fb(\sbf)$ as $\Ibb^\top\Lc=\mathbf{0}$. Thus we conclude that $\xb^\ast=\sbf$ and $\vb^\ast$ are the equilibrium of \eqref{SPF_tight1}.

Next, we define $\xchc:=\Sbb^\top(\xb-\sbf)$, $\xpic:=\mathbb{I}^\top(\xb-\sbf)$ and $\vchc:=\Sbb^\top(\vb-\vb^\ast)$. Then we can derive

\begin{equation}
    \label{SPF_tight2}
\begin{aligned}
\dot{\overline{\xb}}_\perp &= -\Lambda\xchc-\Lambda\vchc-\eta\Sbb^\top(\Fb(\xb)-\Fb(\sbf)), \\
\dot{\overline{\xb}}_\parallel &= -\eta\mathbb{I}^\top(\Fb(\xb)-\Fb(\sbf)), \\
\dot{\overline{\vb}}_\perp&=\Lambda\xchc,
\end{aligned}
\end{equation}
where $\Lambda:= \mathrm{diag}
 (\lambda_2,\dots,\lambda_n)\otimes \mathbf{I}_m
$. We investigate two Lyapunov functions:
\begin{itemize}
\item[(i)] For $V_1=\frac{1}{2}(\|\xchc\|^2+\frac{3}{2}\|\vchc\|^2+\xchc^\top\vchc)$, it holds 
\begin{equation}
\label{SPF:V1}
    \begin{aligned}
      \dot{V}_1
      &\leq -\xchc^\top\Lambda\xchc-\xchc^\top\Lambda\vchc +\eta L_f\|\xchc\| (\|\xchc\|+\|\xpic\|)+\frac{3}{2}\vchc^\top\Lambda\xchc\\
      &\quad+\frac{1}{2}\xchc^\top\Lambda\xchc-\frac{1}{2}\xchc^\top\Lambda\vch-\frac{1}{2}\vchc^\top\Lambda\vch+
      \frac{1}{2}\eta L_f\|\vchc\| (\|\xchc\|+\|\xpic\|)\\
      &\leq -(\frac{1}{2}\lambda_2-\frac{7}{4}\eta L_f)\|\xchc\|^2+\frac{3}{4}\eta L_f \|\xpic\|^2-(\frac{1}{2}\lambda_2-\frac{1}{2}\eta L_f)\|\vchc\|^2,  
    \end{aligned}
\end{equation}
where the first inequality is derived from the fact
\begin{equation}
\label{eq:LF1}
    \begin{aligned}
        \|\Fb(\xb)-\Fb(\sbf)\|\leq L_f (\|\xchc\|+\|\xpic\|)
    \end{aligned}
\end{equation}
for some $L_f>0$,  which is 
obtained from that $f_i$ is Lipschitz continuous for each $i\in\mathrm{V
}$ and $\xb-\sbf=\Sbb\xchc+\mathbb{I}\xpic$. 

\item[(ii)] For $V_2=\frac{p}{2}\|\xpic\|^2$, where $p=\frac{3L_fn}{\mu}$, it holds
\begin{equation}
\label{SPF:V2}
    \begin{aligned}
      \dot{V}_2\leq p\frac{\eta n}{2\mu}L_f^2\|\xchc\|^2-p\frac{\eta\mu}{2n} \|\xpic\|^2=p\frac{\eta n}{2\mu}L_f^2\|\xchc\|^2-\frac{3\eta L_f}{2}\|\xpic\|^2,  
    \end{aligned}
\end{equation}
which is obtained from the fact that $\sum_{i=1}^n f_i$ is $\mu$-strongly convex. 
\end{itemize}

For the system \eqref{SPF_tight2}, we define $V=V_1+V_2$ as its overall Lyapunov function. If we let $\eta\leq\mathrm{min}\{1,\frac{1}{14L_f},\frac{\lambda_2\mu^2}{12L_fn^2},\frac{\lambda_2}{2L_f}\},
$
then with \eqref{SPF:V1} and \eqref{SPF:V2}, we know
\begin{equation}
\label{eq:SPF_V_nega}
    \begin{aligned}
      \dot{V}\leq 
      -\frac{\lambda_2}{4}\|\xchc\|^2
      -\frac{3}{4}\eta L_f\|\xchc\|^2-p\frac{\eta\mu}{2n} \|\xpic\|^2.  
    \end{aligned}
\end{equation}

For states $\xchc$, $\xpic$ and $\vchc$ in system \eqref{SPF_tight2}, it is easy to conclude that $V$ is positive definite and $\dot{V}$ is negative definite. Then $V(t)$ converges to zero exponentially as well as $\xchc(t)$ and $\xpic(t)$. With the fact $\xb-\sbf=\Sbb\xchc+\mathbb{I}\xpic$, 
we conclude all $\mathbf{x}_i(t)$ converges exponentially to 
$s^\star$. The proof is complete. \hfill$\square$
 
\section{Distributed Constrained Optimization Flow}
The decision set $\mathcal{X}$ for a network optimization problem may also spread across the nodes in the graph $\mathrm{G}$. In this section, we present a formulation where general inequality and equality constraints  are included in the local decision set. 
\begin{mybox}
    {\bf Network Constrained Convex Optimization}

{\em Information Structure}. {Each node $i\in\mathrm{V}$ holds $f_i(\cdot):\mathbb{R}^m \rightarrow \mathbb{R}$ as a private and convex function to agent $i$, local decision set $\Omega_i\subseteq \mathbb{R}^m$, local equality constraint $\mathbf{A}_i\xb=\mathbf {b}_i$, and local inequality constraint $g_i(\xb)\leq 0$. 

 \medskip
 
 {\em System-level Goal}. All agents solve the following network-level optimization problem at each node
 \begin{equation} 
\begin{aligned}
\min \qquad &  \sum_{i=1}^n f_i(\mathbf{y}_i) \\
{\rm s.t.} \qquad  &    \yb_i\in\Omega_i, \quad i\in\mathrm{V} \\
&   \yb_i=\yb_j,\quad i,j\in\mathrm{V}  \\
&   \mathbf{A}_i\yb=\mathbf {b}_i,\quad i\in\mathrm{V}  \\
&  g_i(\yb)\leq 0, \quad i\in\mathrm{V}
\end{aligned}\label{fulldisOpt}
\end{equation}
}

\end{mybox}\label{ass-Chapter4-s3}

We adopt the following technical assumption on the problem. 

 \begin{assumption} (i) Each $\mathbf{A}_i\in\mathbb{R}^{p_i\times m}$ is a matrix with full row rank for all $i\in\mathrm{V}$,
$\mathbf{b}_i\in\mathbb{R}^{p_i}$; (ii) $\Omega_i\subseteq\mathbb{R}^{m}$ is a convex set for all $i\in\mathrm{V}$.
\end{assumption}

 \begin{mybox}{Distributed PI Constrained Optimization Flow (\cite{Yang_2017})}

          
          {\bf Initialize}: $\mathbf{x}_i(0) \in \mathbb{R}^m$, $\bm{\mu}_i(0) \in \mathbb{R}^m$, $\bm{\nu}_i(0) \in \mathbb{R}^m$, $\kappa_P,\kappa_I>0$.

             \medskip
          
      {\bf Flow}: For each $i\in \mathrm{V}$ and all $t\geq 0$, the $\mathbf{x}_i(t)$, $\bm{\mu}_i(t)$, $\bm{\nu}_i(t)$  are governed by   
\begin{equation}
    \label{Yang_COF}
\begin{aligned}
\dot{\mathbf{x}}_i &= -\xb_i+\yb_i-\nabla f_i(\yb_i)-\nabla g_i(\yb_i)^\top(\bm{\mu}_i+g_i(\yb_i))^+\\
&\qquad -\mathbf{A}^\top_i(\nu_i+\mathbf{A}_i\yb_i-\mathbf{b}_i)+\ub_i,\\
\dot{\bm{\bm{\mu}}}_i &= -\bm{\mu}_i+(\bm{\mu}_i+g_i(\yb_i))^+,\\
\dot{\bm{\nu}}_i &= \mathbf{A}_i\yb_i-\mathbf{b}_i  
\end{aligned}
\end{equation}
with 
\begin{equation}
\begin{aligned}
\yb_i&= \mathcal{P}_{\Omega_i}(\xb_i),\\
\ub_i&=\kappa_P\sum\limits_{j=1}^n \mathbf{W}_{ij} (\mathbf{y}_j- \mathbf{y}_i)-\kappa_I\int\mathbf{W}_{ij} (\mathbf{y}_j(s)- \mathbf{y}_i(s))ds\,,
\end{aligned}
\end{equation}
where $\mathcal{P}(\cdot)$ denotes the projection function, and $(\cdot)^+$ denotes the nonnegative-selection function. 

\end{mybox}

\medskip

\begin{theorem}\label{thm-4.3}
Let Assumption \ref{ass-Chapter4-s3} hold. Suppose in addition that 
\begin{itemize}
\item[(i)]For each $i\in\mathrm{V}$, there exists $\yb\in\mathcal{X}_i$ such that $g_i(\yb) < 0$;
\item[(ii)]Each $f_i$ as well as $g_i$ is Lipschitz on an open set containing $\Omega_i$ and convex on $\Omega_i$.
\end{itemize}
Then there exist $\kappa_P,\kappa_I>0$ under which the Distributed PI Constrained Optimization Flow (\ref{Yang_COF}) ensures for all $i\in \mathrm{V}$ that
\begin{align}
\lim_{t \to \infty}  \mathbf{y}_i(t)  =\mathbf{x}^\star
\end{align}
where $\mathbf{x}^\star$ is a point in the optimal solution set of (\ref{fulldisOpt}).
\end{theorem}
\noindent{\em Proof}.  The Distributed PI Constrained Optimization Flow can be written tightly as

\begin{equation}
    \label{eq:Yang_tight}
\begin{aligned}
\dot{\mathbf{x}} &= -\xb+\yb-\nabla\Fb(\yb)-\nabla\mathbf{G}(\yb)^\top\mubt\\
&\qquad -\mathbf{A}^\top(\bm \nu+\mathbf{A}\yb-\mathbf{b})-\kappa_P \Lb \yb+\etab,\\
\dot{\bm{\mu}} &= -\bm{\mu}+\mubt,\\
\dot{\bm{\nu}} &= \mathbf{A}\yb-\mathbf{b} ,\\
\dot{\etab}&=-\kappa_I \Lc \yb,\\
\yb&= \mathcal{P}_{\Omegab}(\xb)\,,
\end{aligned}
\end{equation}
where by definition
\begin{align*}
&\Lc:=\Lb_G\otimes \mathbf{I}_m, \ \xb:=[\xb_1^\top,\dots,\xb_n^\top]^\top,\  \yb:=[\yb_1^\top,\dots,\yb_n^\top]^\top\\
& \bm{\mu}:=[\bm{\mu}_1^\top,\dots,\bm{\mu}_n^\top]^\top,\ \nu:=[\nu_1^\top,\dots,\nu_n^\top]^\top\\ & \nabla \Fb(\xb):=[\nabla f_1(\xb_1)^\top,\dots,\nabla f_n(\xb_n)^\top]^\top\\
&  \nabla\mathbf{G}(\xb):=[\nabla g_1(\xb_1)^\top,\dots,\nabla g_n(\xb_n)^\top]^\top\\  & \mathbf{A}:=\mathrm{blkdiag}\{\mathbf{A}_1,\dots,\mathbf{A}_n\}, \ \mathbf{b}:=[\mathbf{b}^\top_1,\dots,\mathbf{b}^\top_n]^\top.\\
\end{align*}
Introduce
$$\mubt:=(\bm \mu+\mathbf{G}(\yb))^+
$$ with $ \mathbf{G}(\xb):=[ g_1(\xb_1)^\top,\dots, g_n(\xb_n)^\top]^\top$.

By defining the Lagrange function of problem \eqref{fulldisOpt}
\[
\mathbb{L}=\tilde{f}(\yb)+\bm{\mu}^\top\mathbf{G}(\yb)+\bm{\nu}^\top(\mathbf{A}\yb-\mathbf{b})+\bm{\lambda}^\top\Lc\yb,
\]
where $\tilde{f}(\yb):=\sum_{i=1}^n f_i(\yb_i)$. 
As assumption (i) holds, we know  KKT condition holds for problem \eqref{fulldisOpt}. Then, it can be noticed that $(\yb^\ast,\bm{\mu}^\ast,\bm{\nu}^\ast,\bm{\lambda}^\ast)$
is a saddle point of $\mathbb
{L}$ if and only if it satisfies
\begin{equation}
    \label{eq:Yang_saddle}
\begin{aligned}
\bm{\mu}^\ast &= (\bm{\mu}^\ast+\mathbf{G}(\yb^\ast))^+,\\
\mathbf{A}\yb^\ast &= \mathbf{b} ,\\
\Lc \yb^\ast&=\mathbf{0},\\
\yb^\ast&= \mathcal{P}_{\Omegab}(\yb^\ast-\Fb(\yb^\ast)-\mathbf{G}(\yb^\ast)^\top\bm{\mu}^\ast+\mathbf{A}^\top\bm{\nu}^\ast+\Lc \bm{\lambda}^\ast).
\end{aligned}
\end{equation}

As $(\yb^\ast,\bm{\mu}^\ast,\bm{\nu}^\ast,\bm{\lambda}^\ast)$ is the saddle point of $\mathbb
{L}$, we know $\yb^\ast$ is the optimal solution of \eqref{fulldisOpt}. Then we conclude that $\yb^\ast$ is the optimal solution of \eqref{fulldisOpt} if and only if it satisfies \eqref{eq:Yang_saddle}. 

Next, we prove if $(\xb^\ast,\bm{\mu}^\ast,\bm{\nu}^\ast,\etab^\ast)$ is the equilibrium of the system \eqref{eq:Yang_tight}, $\yb^\ast=\mathcal{P}_{\Omegab}(\xb^\ast)$ will be the optimal solution of \eqref{fulldisOpt}. We note that $\mathbf{1}_n\otimes \mathbf{I}_m \etab(t)=0$, thus there exists some $\bm{\lambda}^\ast$ that $\Lc\bm{\lambda}^\ast=\etab^\ast$. Then with \eqref{eq:Yang_tight}, we can obtain the equilibrium satisfies
\begin{equation}  
\label{Yang_equilb}
\begin{aligned}
\bm{\mu}^\ast &= (\bm{\mu}^\ast+\mathbf{G}(\yb^\ast))^+,\\
\mathbf{A}\yb^\ast &= \mathbf{b} ,\\
\Lc \yb^\ast&=\mathbf{0},\\
\xb^\ast&= \yb^\ast-\Fb(\yb^\ast)-\mathbf{G}(\yb^\ast)^\top\bm{\mu}^\ast+\mathbf{A}^\top\bm{\nu}^\ast+\Lc \bm{\lambda}^\ast.
\end{aligned}
\end{equation}
Impose $\mathcal{P}_\Omegab$ to both sides of the fourth equation and we can find  \eqref{eq:Yang_saddle} is satisfied. Then $\yb^\ast$ is the optimal solution. 

Thus, we can prove the flow will reach the optimal solution $\yb^\ast$ by proving the system \eqref{eq:Yang_tight}, 
converges to the 
equilibrium  $(\xb^\ast,\bm{\mu}^\ast,\bm{\nu}^\ast,\etab^\ast)$ satisfying \eqref{Yang_equilb}. To prove this point, 
we define the Lyapunov functions. First, we define $V_1=\frac{1}{2}(\|\xb-\yb^\ast\|^2-\|\xb-\mathcal{P}_{\Omegab}(\xb)\|^2)$. By \cite{Onelayer}, we know $V_1(\xb)\geq \|\yb-\yb^\ast\|^2$ and $\nabla V=\yb-\yb^\ast$. Then we define $V=V_1+\frac{1}{2\kappa_I}(\etab-\etab^\ast)\mathbb{S}{\Lambda}^{-1}\mathbb{S}^\top(\etab-\etab^\ast)+\frac{1}{2}\|\bm{\mu}-\bm{\mu}^\ast\|^2+\frac{1}{2}\|\bm{\nu}-\bm{\nu}^\ast\|^2$ for the system \eqref{eq:Yang_tight}, where $\Sbb:=\mathbf{S}\otimes \mathbf{I}_m$,  and we can obtain
\begin{equation}
\label{Yang:V}
    \begin{aligned}
        \dot{V} &= (\yb-\yb^\ast)^\top (-\xb+\yb-\Fb(\yb)-\mathbf{G}(\yb)^\top\tilde{\bm \mu} \\
        &\ \ -\mathbf{A}^\top(\bm \nu+\mathbf{A}\yb-\mathbf{b})-\kappa_P \Lb \yb+\etab)\\
&\quad +(\bm{\mu}-\bm{\mu}^\ast)^\top(-\bm{\mu}+\mubt)+(\bm{\nu}-\bm{\nu}^\ast)^\top(\mathbf{A}\yb-\mathbf{b})-(\etab-\etab^\ast)^\top\yb 
    \end{aligned}
\end{equation}
where $\Lc=\Sbb\Lambda\Sbb^\top$ is used. By the property of projection, we know
\begin{equation}
\label{eq:proj}
    \begin{aligned}
        ({\yb}-\yb^\ast)^\top( \xb-{\yb})\geq 0
    \end{aligned}
\end{equation}
as $\yb= \mathcal{P}_{\Omegab}(\xb)$, and  $\big(\bm{\mu}+\mathbf{G}(\yb)-\mubt\big)^\top(\mubt-\bm \mu^\ast)\geq 0$ as the function $(\cdot)^+$ is also a projection. Then with $\mubt^\top\mathbf{G}(\yb^\ast)\leq0$ and the convexity of $g_i$, we obtain
\begin{equation}
\label{Yang_mu}
    \begin{aligned}
        &-(\yb-\yb^\ast)^\top (-\mathbf{G}(\yb)^\top\mubt-\mathbf{G}(\yb^\ast)^\top\bm{\mu}^\ast) -(\bm \mu -\bm \mu^\ast)^\top(\bm \mu-\mubt)\\
        \leq & -\|\bm \mu-\mubt\|^2 
    \end{aligned}
\end{equation}

With \eqref{Yang_mu}, \eqref{eq:proj} and the fourth equality in \eqref{eq:Yang_saddle}, we have
\begin{equation}
    \label{eq:vmunu}
\dot{V}\leq -\kappa_P\yb^\top\Lc\yb-\|\dot{\bm{\mu}}\|-\|\dot{\bm{\nu}}\|.
\end{equation}

It means that the system will converge to the largest invariant  set in  $\{(\yb,\xb,\bm{\mu},\bm{\nu}):\ \dot{V}=0\}$ by Lasalle invariance principle. Assume that the system will converge to some $(\hat{\xb},\hat{\yb},\hat{\bm{\mu}},\hat{\bm{\nu}})$. We can obtain
\[
(\hat{\yb}-\yb^\ast)^\top(-\hat \xb+\hat{\yb}-\Fb(\hat{\yb}))=0.
\]
Note that $(\hat{\yb}-\yb^\ast)^\top\Fb(\hat{\yb})=-(\hat{\yb}-\yb^\ast)^\top(\hat \xb-\hat{\yb})\leq 0$ by the property of projection, we conclude that $f(\hat \yb)\leq f(\yb^\ast)$. Then $\hat \yb$ is the optimal solution.
Now for any initial condition, there exists some $(\hat \xb,\hat {\bm{\mu}},\hat {\bm{\nu}},\hat \etab)$ satisfying $\dot{V}=0$ and $\hat \yb$ is a optimal solution. By defining the Lyapunov function $V'$ similar to $V$ with $(\xb^\ast,\bm{\mu}^\ast,\bm{\nu}^\ast,\etab^\ast)$ replaced by $(\hat \xb,\hat {\bm{\mu}},\hat {\bm{\nu}},\hat \etab)$, with the same process we can conclude the system \eqref{eq:Yang_tight} converges to $(\hat \xb,\hat {\bm{\mu}},\hat {\bm{\nu}},\hat \etab)$.
The proof is complete. \hfill$\square$
 
\section{Non-smooth Subgradient Flows}
The cost functions $f_i(\cdot)$ may only be continuous but not continuously differentiable at certain points. In this case, the gradient of $f_i(\cdot)$ no longer exists. To extend the distributed optimization flows to non-smooth functions, generalised gradient is required. 

Let $f:\mathbb{R}^m\to \mathbb{R}$ be a continuous function. It is locally Lipschitz at point $x\in\mathbb{R}^m$ if there exists a neighborhood of $x$ in which it holds $|f(y)-f(z)| \leq C_x\|y-z\|$ for some constant $C_x>0$ and all $y,z$ belonging to this neighborhood. The function $f$ is called a locally Lipschitz function if it is locally Lipschitz at all $x\in\mathbb{R}^m$, in which case it is guaranteed that $f$ is continuously differentiable almost everywhere (\cite{clarke1983oan}). That is, except for points in a set $\Omega_f$ which admits a zero measure in the sense of Lebesgue measure, $f$ is continuously differentiable. 

\begin{definition}  Let $f:\mathbb{R}^m\to \mathbb{R}$ be a locally Lipschitz function which is not differentiable in the set $\Omega_f$.   The generalized gradient of $f$ at $x\in \mathbb{R}^m$ is defined as 
$$
\partial f(x)={\rm co} \{\lim_{k\to\infty}\nabla f (x_k): x_k\to x, x_k\notin \Omega_f \cup S\}. 
$$
Here $S$ is any other set of measure zero, and ${\rm co}$ represents the convex hull. 
\end{definition}

It can be shown that for a locally Lipschitz  $f:\mathbb{R}^m\to \mathbb{R}$, $\partial f(x)$ is always nonempty, compact, and convex for any $x\in\mathbb{R}^m$. In particular, if $f$ is continuously differentiable at point $x$, $\partial f(x)$ becomes a set containing only one point, $\nabla f(x)$.  Moreover, $\partial f$ defines a set-valued mapping that is upper semicontinuous and locally bounded for all   $x\in\mathbb{R}^m$. These properties, along with the fact that any convex function is always locally Lipschitz, alow us to replace the gradient with the generalized gradient in continuous optimization flows and derive non-smooth flows for distributed optimization. In particular, the non-smooth variation of the Distributed Saddle-Point Flow is presented below.  
 \begin{mybox}{Distributed Non-Smooth Saddle-Point Flow (\cite{ghacor})}

          
          {\bf Initialize}: $\mathbf{x}_i(0) \in \mathbb{R}^m$, $\mathbf{v}_i(0) \in \mathbb{R}^m$ for all $i\in\mathrm{V}$. 

             \medskip
          
      {\bf Flow}: For each $i\in \mathrm{V}$ and all $t\geq 0$, the $\mathbf{x}_i(t)$, $\mathbf{v}_i(t)$ are governed by   
\begin{equation}
    \label{nonsmooth}
\begin{aligned}
&\dot{\mathbf{x}}_i +\sum\limits_{j=1}^n \mathbf{W}_{ij} (\mathbf{x}_i - \mathbf{x}_j ) + \sum\limits_{j=1}^n \mathbf{W}_{ij} (\mathbf{v}_i - \mathbf{v}_j ) \in -\partial f_i(\xb_i ), \\
&\dot{\vb}_i =\sum\limits_{j=1}^n \mathbf{W}_{ij} (\mathbf{x}_i - \mathbf{x}_j ).
\end{aligned}
\end{equation}
\end{mybox}
In (\ref{nonsmooth}), the first equation is understood to be a set-valued dynamical system or a differential inclusion, where the left-hand side is a vector and the right-hand side is a set for any fixed time.  Classical tools from non-smooth analysis enable us to properly define and analyze solutions of such set-valued dynamical systems. We collect the following result on the convergence of (\ref{nonsmooth}), and for a detailed proof, we refer the readers to (\cite{ghacor}). 
\begin{theorem}[Theorem 4.1, \cite{ghacor}] \label{thm-4.4}
Let each $f_i$ be locally Lipschitz and convex. Suppose the set of critical points $\{x:\partial f(x)=0\}$ is a finite set. Then along the flow (\ref{nonsmooth}), it holds for all $i\in \mathrm{V}$ $$
\lim_{t\to \infty} \mathbf{x}_i(t)=\mathbf{x}^\star
$$
where $\mathbf{x}^\star \in \arg\min_\mathbf{x} \sum_{i=1}^n f_i(\mathbf{x})$.
\end{theorem}

\section{Impact of Directed Communications}
The communication graph $\mathrm{G}=(\mathrm{V},\mathrm{E})$ may also be directed, in which case each link in $\mathrm{E}$ is an ordered pair of two nodes, denoted $(i,j)\in \mathrm{E}$. A directed graph $\mathrm{G}$ is strongly connected if for any two nodes $i,j\in \mathrm{V}$, we can find a directed path starting from $i$ and entering $j$.  

\subsection{Consensus flow on directed graphs}
Associated with each directed link $(j,i)\in\mathrm{E}$, we can also define a positive weight $\mathbf{W}_{ij}>0$. Again, a zero weight is assigned to $\mathbf{W}_{ij}$ if $(j,i)\notin \mathrm{E}$. Specifically, let us assume $(i,i)$ is not in the graph for all $i$ and therefore $\mathbf{W}_{ii}=0$.   The resulting matrix $\mathbf{W}$ is not necessarily symmetric since $(i,j)$ and $(j,i)$ may not even appear simultaneously in the graph.  It is still possible to define the Laplacian 
$$
\mathbf{L}_\mathrm{G}=\mathbf{D}_\mathrm{G} -\mathbf{W}_\mathrm{G} 
$$
where   $\mathbf{D}_\mathrm{G} ={\rm diag}(d_1, \dots, d_n)$ with $d_i= \sum_{j=1,j\neq i}^n\mathbf{W}_{ij}$.

\begin{mybox}{Weight Balanced Laplacian} Suppose $\mathbf{G}$ is strongly connected. We impose the following conditions on a weight matrix $\mathbf{W}$ over $\mathbf{G}$:
\begin{itemize}
\item[(i)] (Topology compliance)$\mathbf{W}_{ij}>0$ if $(j,i)\in \mathrm{E}$, and  $\mathbf{W}_{ij}=0$ if $(j,i)\notin \mathrm{E}$ for $i\neq j\in \mathrm{V}$;
\item[(ii)] (Weight Balance) It holds $\sum_{j=1}^n \mathbf{W}_{ij}=\sum_{j=1}^n \mathbf{W}_{ji}$ for all $i\in\mathcal{V}$. 
\end{itemize}
\end{mybox}

The consensus flow 
\begin{align} 
 \dot{\mathbf{x}}_i =  \sum_{j=1}^{n}\mathbf{W}_{ij}\big(\mathbf{x}_j-\mathbf{x}_i\big),\ \  i\in\mathrm{V} 
\end{align}
now on the directed graph $\mathrm{G}$ continues to employ a distributed nature in the sense that for each agent $i$ to implement this flow, it only needs to receive information about states of nodes in $\mathrm{N}_i:=\{j:(j,i)\in \mathrm{E}\}.
$ This means, along each directed link, the direction of communication follows the direction of the link, where the tail sends information to the head but not necessarily vice versa. The weight balance condition further ensures that the states always stay on the manifold
$$
\mathcal{S}:=\Big\{\mathbf{x}:  \sum_{i=1}^n \mathbf{x}_i =\sum_{i=1}^n \mathbf{x}_i^0 \Big\}
$$
along the consensus flow, where $\mathbf{x}_i^0$ is the initial value of $\mathbf{x}_i(t)$ at $t=0$. Strong connectivity further ensures that all agent states converge to a common value. As a result, we still have
$$
\lim_{t\to\infty}\mathbf{x}_i(t)= \mathbf{x}_{\rm ave}(0):=\sum_{j=1}^n x_j(0)/n. 
$$
\subsection{Distributed gradient flows on directed graphs}

The Distributed Gradient Flow (\ref{distributed-gradient}) for network convex optimization, and the previously discussed Consensus + Projection Flow (\ref{1}) and  Projection Consensus Flow (\ref{2}) for network linear equations (which are, also, distributed gradient flows) can all be applied to a directed graph $\mathrm{G}$. The resulting flows will have the same form. Moreover, the role of the consensus flow in such flows is to drive the node states to a consensus, and the weight balance condition ensures the limit of the flow minimizes the function
$$
f(\mathbf{x}):=\sum_{i=1}^n f_i(\mathbf{x})
$$
instead of some weighted sum of the $f_i$'s. Therefore, first-order distributed gradient flows can be generalized to directed weight-balanced graphs without much difficulty.  

\subsection{Distributed saddle-point flows on directed graphs}
The Distributed Saddle-Point Flow (\ref{WE_SPF}) can also be applied to a directed $\mathrm{G}$ without breaking the distributed nature of the flow. However, the flow is no longer a saddle-point flow because it is not possible to construct a Lagrangian that corresponds to the now directed version of (\ref{WE_SPF}).  To see this, let us revisit the Lagrangian 
 $$
 \mathscr{L}_\ast:=\sum_{i=1}^n f_i(\mathbf{x}_i) + \mathbf{v}^{\top} \big(\mathbf{L}_{\mathrm{G}}\otimes \mathbf{I}_m\big) \xb+\frac{1}{2} \mathbf{x}^\top \big(\mathbf{L}_{\mathrm{G}}\otimes \mathbf{I}_n \big) \mathbf{x}.
 $$
Differentiating the last term, we have 
$$
\nabla \Big( \mathbf{x}^\top \big(\mathbf{L}_{\mathrm{G}}\otimes \mathbf{I}_n \big) \mathbf{x} \Big)= \big((\mathbf{L}_{\mathrm{G}}+\mathbf{L}_{\mathrm{G}}^\top)\otimes \mathbf{I}_n   \big) \mathbf{x}. 
 $$
For a directed $\mathrm{G}$, $\mathbf{L}_{\mathrm{G}}$ and $\mathbf{L}_{\mathrm{G}}^\top$ are not the same matrix, and as a result, $ \mathscr{L}_\ast$ is not the Lagrangian under which (\ref{WE_SPF}) is a saddle-point flow on $\mathrm{G}$. 

In fact, the Distributed L-Regularized Saddle-Point Flow (\ref{WE_SPF}) no longer even guarantees convergence for weight-balanced graphs, a point first noted in \cite{ghacor} with a counter example. A simple yet powerful rescue was also developed in \cite{ghacor}, where one only needs to tune the rate of consensus in the $\mathbf{x}$ dynamics. 
 \begin{mybox}{Distributed Saddle-Point Flow with Rate-Tuning (\cite{ghacor})}
          
          {\bf Initialize}: $\mathbf{x}_i(0) \in \mathbb{R}^m$, $\mathbf{v}_i(0) \in \mathbb{R}^m$ for all $i\in\mathrm{V}$. 

             \medskip
          
      {\bf Flow}: For each $i\in \mathrm{V}$ and all $t\geq 0$, the $\mathbf{x}_i(t)$, $\mathbf{v}_i(t)$ are governed by   
\begin{equation}
    \label{WE_SPF_WT}
\begin{aligned}
\dot{\mathbf{x}}_i(t) &=\alpha \sum\limits_{j=1}^n \mathbf{W}_{ij} (\mathbf{x}_j(t)- \mathbf{x}_i(t))\\
& \qquad \qquad + \sum\limits_{j=1}^n \mathbf{W}_{ij} (\mathbf{v}_j(t)- \mathbf{v}_i(t))-\nabla f_i(\xb_i(t)), \\
\dot{\vb}_i(t)&=\sum\limits_{j=1}^n \mathbf{W}_{ij} (\mathbf{x}_i(t)- \mathbf{x}_j(t)).
\end{aligned}
\end{equation}
\end{mybox}
Then for a directed and weight balanced graph $\mathrm{G}$, one can show that the flow (\ref{WE_SPF_WT}) guarantees convergence to the optimal solution set $ \arg\min_\mathbf{x} \sum_{i=1}^n f_i(\mathbf{x})$ when $\alpha$ is small enough and each $f_i$ admits a globally Lipschitz continuous gradient (see \cite{ghacor}). 
\section{Bibliographic Remarks}
Theorem \ref{thm-4.1} extends the classical results on discrete gradient algorithms with diminishing stepsize. Theorem \ref{thm-4.2} for the Distributed L-Regularized Saddle-Point Flow is collected from \cite{Wang_Elia_2010}. Theorem \ref{thm-4.3} for the  Distributed PI Constrained Optimization Flow is from \cite{Yang_2017}. Besides the Distributed Non-Smooth Saddle-Point Flow from \cite{ghacor} reported in Theorem \ref{thm-4.4}, a non-smooth flow was also presented in \cite{liangshu2018} for problems with inequality constraints. Derivative feedback can also be introduced to the saddle-point flow for constrained optimization leading to second-order prime-dual flows applicable to distributed optimization problems (\cite{Xianlin2023}). This elegant design can lead to accelerated convergence (\cite{Xianlin2023}) aligned with the Nesterov accelerated method (\cite{Nesterov1983}) for discrete algorithms. 

These continuous network flows for distributed optimization are an extension of the classical work of distributed optimization pioneered in \cite{tsitsiklis1986distributed}. The distributed gradient flows are inspired by and technically related to \cite{nedic2009distributed}, where a general framework of multi-agent optimization was proposed along with several important techniques for the convergence analysis. To deal with inequality and equality constraints, directed communication networks,  or to produce accelerated algorithms, many excellent works emerged in the literature in the past few years, e.g.,   \cite{zhu2011distributed, shi2015extra, nedic2018network,nedic2018distributed}. See \cite{yang2019survey} for a recent survey. 

Finally, since network linear equations and matrix equations can be formulated as distributed optimization problems, the distributed optimization flows introduced in this chapter may also be applied to these settings. In essence, all such flows are built upon combinations of consensus flow, gradient flow, and saddle-point flow. However, network linear and matrix equations possess distinctive geometric and informational structures that extend beyond those of generic distributed optimization problems. For example, in network linear equations, solutions (when they exist) are confined to an affine hyperplane, while in network matrix equations, rows and columns may be distributed across nodes in different ways. Consequently, the results developed for distributed optimization flows cannot, in general, be applied to network linear or matrix equations to obtain the same conclusions as before.

\chapter{Distributed Nash Equilibrium Flows}
In this chapter, we turn our attention  to network flows that solve Nash equilibrium for games over the graph $\mathrm{G}$.

\section{Network Games}
 So far in the discussions of distributed linear equations, network matrix equations, and distributed optimization, the agents in the network hold decentralized decisions and local cost functions. But such problems have a cooperative nature in the sense that the aim of the agents is to solve the network-level problem collectively. In a game-theoretic setting, agents in $\mathrm{V}$ continue to hold local decisions and local cost functions (or payoff functions). The nature of the agent relations is no longer cooperative. Rather, the agents try to minimize their individual cost  functions, and the resulting solution concept is a Nash equilibrium under which no agent can unilaterally reduce its cost if all other agents keep their present decisions.

Formally, in a network game over $\mathrm{G}$,  each node $i$ holds a local decision $\mathbf{x}_i \in \mathcal{X}_i\subseteq\mathbb{R}^m$ and a local cost function $f_i(\cdot): \mathbb{R}^{mn}\to \mathbb{R}$. Node $i$  receives a cost $f_i(\mathbf{x})$ when the nodes in $\mathrm{V}$  play $\mathbf{x}=(\mathbf{x}_1,\dots,\mathbf{x}_n)$. 

\begin{definition} A Nash equilibrium $\mathbf{x}^\star$ is a decision profile for all agents in $\mathrm{V}$ that satisfies 
 $$
f_i(\mathbf{x}^\star) \leq f_i(\mathbf{x}_i,\mathbf{x}_{-i}^\star)
$$
for all $i$ and all $\mathbf{x}_{i}\in \mathcal{X}_i$.
\end{definition}

Not all games have Nash equilibrium and Nash equilibrium is typically not unique if the game admits one.   Now we propose the following assumptions.

\begin{assumption}
\label{ass-fi}
    The cost function $f_i$ is a $\mathit{C}^2$ function for each $i\in \mathrm{V}$. 
\end{assumption}

\begin{assumption}\label{ass-H1} Define the pseudo-gradient function
$$
\Hb(\xb^0):=[\frac{\partial f_1}{\partial \xb_1}^\top(\xb^0),\dots,\frac{\partial f_n}{\partial \xb_n}^\top(\xb^0)]^\top\in\mathbb{R}^{mn}.
$$ 

\noindent (i) $\Hb$ is strongly monotone, i.e., 
    \begin{equation}
        \label{eq:ass-H1}
        (\xb-\xb')^\top(\Hb(\xb)-\Hb(\xb'))\geq \mu \|\xb-\xb'\|^2
    \end{equation}
    for any $\xb,\xb'\in\mathbb{R}^{nm}$ and some $\mu>0$;
    
  \noindent  (ii) $\Hb$ is Lipschitz continuous, i.e., $\|\Hb(\xb)-\Hb(\xb')\|\leq L_\Hb \|\xb-\xb'\|$ for for any $\xb,\xb'\in\mathbb{R}^{mn}$ and some $L_\Hb>0$. 
\end{assumption}

With Assumptions \ref{ass-fi} and \ref{ass-H1}, the  network game over $\mathrm{G}$ admits a unique Nash Equilibrium (\cite{RACM}). 
 
\section{Distributed Gradient Nash Equilibrium Flow } 

 \begin{mybox}{Distributed Gradient Nash Equilibrium Flow (\cite{gadpav})}
          
          {\bf Initialize}: $\mathbf{x}^i(0) \in \mathbb{R}^{nm}$,  for all $i\in\mathrm{V}$;  $\eta>0$. 

             \medskip
          
      {\bf Flow}: For each $i\in \mathrm{V}$ and all $t\geq 0$, the $\mathbf{x}^i(t)\in \mathbb{R}^{nm}$ are governed by   
\begin{equation}
    \label{PBF}
\begin{aligned}
\dot{{\xb}}^i &=  \sum_{j=1}^{n} \mathbf{W}_{ij}(   {\xb}^{j}- {\xb}^{i})-\eta\Tb_i \nabla_i f_i(\xb^i).
\end{aligned}
\end{equation}
where  $\Tb_i:=[\mathbf{0}_{m\times (i-1)m}, \mathbf{I}_{m},
\mathbf{0}_{m\times (n-i)m}]^\top\in\mathbb{R}^{nm\times m}$ is a selection matrix and $\nabla_i f_i(\xb^i):=\frac{\partial f_i}{\partial \xb^i_i}(\xb^i)\in \mathbb{R}^{m}$.

\end{mybox}
An important insight from the Distributed Gradient Nash Equilibrium Flow is that each agent $i$ not only attempts to update its own decision, but also keeps tracking the decisions of other agents. Namely, $\mathbf{x}^i(t)=(\mathbf{x}^i_i(t), \mathbf{x}^i_{-i}(t))\in \mathbb{R}^{nm}$ maintains
\begin{itemize}
\item[(i)] the current decision of agent $i$ at time $t$ as $\mathbf{x}^i_i(t)$;
\item[(ii)] the current estimation of other agents' decision at time $t$ as $\mathbf{x}^i_{-i}(t)$.
\end{itemize}
The intuition of the Distributed Gradient Nash Equilibrium Flow is now clear. The $\mathbf{x}^i_i(t)$ follows a gradient descent to minimize the cost of agent $i$ (hence the selection matrix $\mathbf{T}_i$); the overall $\mathbf{x}^i(t)$ follows a consensus flow so that all $\mathbf{x}^i(t)$ tends to a common value. Then at a consensus equilibrium $\mathbf{y}^\ast$ of the flow one may expect (a) $\nabla_i f_i(\xb^{i\ast})=0$, i.e., the payoff functions of the agents are at critical points; and (b) $\xb^{1\ast}=\dots=\xb^{n\ast}$, i.e., each agent knows the decision of all other agents. Such an equilibrium will have to be a Nash equilibrium, a crucial observation made in \cite{gadpav}.

We define $\yb:=[\xb^{1\top},\dots,\xb^{n \top}]^\top\in\mathbb{R}^{nnm}$ to represent the  vector of all agent states. We further define
$$\Hc(\yb):=\Big(\frac{\partial f_1}{\partial \xb^1_1}^\top(\xb^1),\dots,\frac{\partial f_n}{\partial \xb^n_n}^\top(\xb^n) \Big)^\top\in\mathbb{R}^{nm}.
$$

\begin{assumption}\label{ass-H2}
    $\Hc$ is Lipschitz continuous, i.e., 
    \begin{equation}
        \label{eq:ass-H2}
        \|\Hc(\yb)-\Hc(\yb')\|\leq L_\Hc \|\yb-\yb'\|
    \end{equation}
 for any $\yb,\yb'\in\mathbb{R}^{nnm}$ and some $L_\Hc>0$. 
\end{assumption}

\begin{theorem}\label{thm5.1}
Let  Assumptions \ref{ass-fi}, \ref{ass-H1} and \ref{ass-H2} hold.  Let $\mathbf{s}$ be the unique Nash equilibrium of the game over $\mathrm{G}$.  Then for some $\eta>0$,  along the     Distributed Gradient Nash Equilibrium Flow (\ref{PBF}) it holds 
$$
\lim_{t \to \infty} \xb^i(t)= \mathbf{s}
$$
for all $i\in\mathrm{V}$. 
\end{theorem}
\noindent{\em Proof}.  The Flow  \eqref{PBF} can be written in a tight form as 
\begin{equation}
\begin{aligned}\label{PBF_tight}
\dot{\yb}&=- \Lc\yb-\eta \Tc \Hc(\yb),
\end{aligned}
\end{equation}
where $\Lc:=\Lb\otimes\mathbf{I}_{nm}
$ and $\Tc:=\mathrm{blkdiag}(\Tb_1,\dots,\Tb_n)$. The unique Nash equilibrium $\sbf$ must satisfy that $$\Hc(\mathbf{1}_n\otimes\sbf)=\Hb(\sbf)=\mathbf{0}_{nd}.
$$
Then  $\yb^\ast=\mathbf{1}_n\otimes\sbf$ is the equilibrium point of system \eqref{PBF_tight}. 
We introduce the state error by defining $\yl:=\yb-\mathbf{1}_n\otimes\sbf$.

To prove the convergence of the system, as before, we let $\mathbf{S}\in\mathbb{R}^{n\times(n-1)}$ be a matrix whose rows are eigenvectors corresponding to nonzero eigenvalues of 
$\Lb$.
Then we decompose $\yl$ by defining $\ych:=\mathbb{S}^\top\yl$ and $\ypi:=\onb^\top\yl$,
where $\mathbb{S}:=\mathbf{S}\otimes \mathbf{I}_{nd}$ and $\onb:=\frac{1}{\sqrt{n}}\mathbf{1}_{n}\otimes \mathbf{I}_{nd}$.
By the fact
\begin{equation}
\label{eq:SI}
\begin{aligned}
\mathbb{S}^\top\onb =\mathbf{0},\quad  \mathbf{I}_{nnd} = \mathbb{S}\mathbb{S}^\top +\onb\onb^\top,
\end{aligned}
\end{equation}
we can derive
\begin{equation}
    \label{eq:dec}
    \begin{aligned}
    \yl = \mathbb{S}\ych + \onb\ypi.
    \end{aligned}
\end{equation}
Then convergence of $\yl(t)$ can be shown if $\ypi(t)$ and $\ych(t)$ converge to the zero equilibrium, respectively.

With \eqref{PBF_tight} and the fact 
\begin{equation}
    \label{eq:LI}
    \begin{aligned}
    \Lc \onb = \onb^\top\Lc = \mathbf{0},
    \end{aligned}
\end{equation}
we have
\begin{equation}
\begin{aligned}\label{PBF_0}
\ychd&=-\Lambda\ych-\eta\mathbb{S}^\top \Tc \Hl(\yl), \\
\ypid&=-\eta\onb^\top \Tc \Hl(\yl), 
\end{aligned}
\end{equation}
where $\Lambda:=\mathrm{diag}(\lambda_2,\dots,\lambda_n)\otimes\mathbf{I}_m$, $\Hl(\yl):=\Hc(\yl+\mathbf{1}_n\otimes\sbf)-\Hc(\mathbf{1}_n\otimes\sbf)$. The following Lyapunov functions can be established for the system \eqref{PBF_0}:
\begin{itemize}
\item[(i)] The function $V_1:=\frac{1}{2}\|\ych\|^2$ satisfies 
\begin{equation}
\label{eq:V1}
\begin{aligned}
\dot{V}_1 &=
-\ych^\top \Lambda \ych-\eta \ych^\top \mathbb{S}^\top \Tc \Hl(\yl)
\\ 
&= -\lambda_2 \|\ych\|^2 
\\
&+\frac{1}{2}\eta(1+L^2_\Hc)\|\ych\|^2+\frac{1}{2}\eta L^2_\Hc \|\ypi\|^2,
\end{aligned}
\end{equation}
where the first inequality is obtained by 
\begin{equation}
    \label{eq:HY}
    \begin{aligned}
    \|\Hl(\yl)\|^2\leq L^2_\Hc \|\yl\|^2=L^2_\Hc (\|\ych\|^2+\|\ypi\|^2),
    \end{aligned}
\end{equation}
derived from \eqref{eq:ass-H1} in Assumption \ref{ass-H2} and $\|\Tc\|\leq 1$.
\item[(ii)] The function $V_2:=\frac{1}{2}\|\ypi^2\|$ satisfies
\begin{equation}
    \label{eq:V2}
    \begin{aligned}
    \dot V_2
    &= -\eta \ypi^\top\onb^\top\Tc[\Hc(\yl+\mathbf{1}_n\otimes\sbf)-\Hc(\onb\ypi+\mathbf{1}_n\otimes\sbf)\\
    &\ \ +\Hc(\onb\ypi+\mathbf{1}_n\otimes\sbf)-\Hc(\mathbf{1}_n\otimes\sbf)]\\
    &\leq -\eta \frac{\mu}{n} \|\ypi\|^2+\eta \|\ypi\| L_\Hc \|\ych\|\\
    &\leq -\eta\frac{\mu}{2n} \|\ypi\|^2+\eta\frac{n}{2\mu}L_\Hc^2 \|\ych\|^2,
    \end{aligned}
\end{equation}
where the first inequality is obtained by \eqref{eq:dec}, \eqref{eq:ass-H2}, $\|\Tc\|\leq1$,
\begin{equation}
    \label{eq:IT}
    \begin{aligned}
    \onb^\top\Tc= \frac{1}{\sqrt{n}}\mathbf{I}_{nd},
    \end{aligned}
\end{equation}
the fact $
\Hc(\mathbf{1}_n\otimes\xb)
=\Hb(\xb)
$ for any $\xb\in\mathbf{R}^{nd}$ and \eqref{eq:ass-H1} in Assumption \ref{ass-H1}.
\end{itemize}

Now we introduce some parameters $\xi_0$, $\xi_1\dots>0$, independent with  $\eta$, by
\[
\begin{aligned}
\xi_1&=\lambda_2,\\
 \xi_2&=\frac{1+L_\Hc^2}{2}+\frac{n^2L_\Hc^4}{\mu^2}.
\end{aligned}
\]
The total Lyapunov function  of the flow  \eqref{PBF_0} is constructed by $ V: = V_1+pV_2$, where $p=\frac{2L^2_\Hc n}{\mu}>0$. The Lyapunov function $ V$ is positive definite since
\begin{equation}
\begin{aligned}\label{eq:V_posi}
V\geq \frac{1}{2}\|\ych\|^2+\frac{p}{2}\|\ypi\|^2.
\end{aligned}
\end{equation}
It can be verified that
\[
    \begin{aligned}
    \dot V \leq -(\xi_{1} -\xi_{2} \eta)\|\ych\|^2
    -(p\eta\frac{\mu}{4n}) \|\ypi\|^2 
    \end{aligned}
\]
which leads to, under  $\eta=\frac{\xi_1\alpha}{2\xi_2}$, 
\[
\begin{aligned}
    \dot V\leq  -\frac{\lambda_2}{2}\|\ych\|^2 -p\eta\frac{\mu}{4n} \|\ypi\|^2.
    \end{aligned}
\]
This implies 
\begin{equation}
\label{eq:V_nega}
\begin{aligned}
    \dot V \leq -\beta V,\ \beta = \mathrm{min}\{{\lambda_2},\frac{\eta\mu}{2n}\}. 
\end{aligned}
\end{equation}

From \eqref{eq:V_nega},
we conclude that 
$\|\ych(t)\|$ and $\|\ypi(t)\|$ are exponentially convergent to the zero equilibrium by \eqref{eq:V_posi} and so is $\|\yl(t)\|$. 
Equivalently, the $\xb^i(t)$ in Flow \eqref{PBF} reach the Nash equilibrium $\sbf$ exponentially. The proof is complete. \hfill$\square$

\section{Integral Gradient Nash Equilibrium Flow}

 \begin{mybox}{Distributed Integral Gradient Nash Equilibrium  Flow (\cite{persis2019})}
          
          {\bf Initialize}: $\mathbf{x}^i(0) \in \mathbb{R}^{nm}$,  for all $i\in\mathrm{V}$. $\gamma_i>0$. 

             \medskip
          
      {\bf Flow}: For each $i\in \mathrm{V}$ and all $t\geq 0$, the $\mathbf{x}^i(t)$ are governed by   
\begin{equation}
    \label{DIF}
\begin{aligned}
\dot{{\xb}}^i &=  \sum_{j=1}^n \mathbf{W}_{ij} ( {\rhob}^{j}-{\rhob}^{i})-\Tb_i \nabla_i f_i(\xb^i),\\
\dot{k}_i&=\gamma_i \|\rhob^i\|^2,\\
\rhob^i&=\sum_{j=1}^n \mathbf{W}_{ij} ( k_j {\xb}^{j} - k_i {\xb}^{i})
\end{aligned}
\end{equation}
where  $\Tb_i:=[\mathbf{0}_{m\times (i-1)m}, \mathbf{I}_{m},
\mathbf{0}_{m\times (n-i)m}]^\top\in\mathbb{R}^{nm\times m}$ is a selection matrix and $\nabla_i f_i(\xb^i):=\frac{\partial f_i}{\partial \xb^i_i}(\xb^i)\in \mathbb{R}^{m}$. 
\end{mybox}

The Distributed Integral Gradient Nash Equilibrium  Flow extends the Distributed Gradient Nash Equilibrium Flow in the way that consensus feedback is carried out over the integral of the agent state $\xb^i$ with an adaptive gain $k_i$, instead of directly over the $\xb^i$. The resulting benefit is a more general condition on the convergence. 
\begin{theorem}\label{thm5.2}
Let Assumptions \ref{ass-fi}, \ref{ass-H1} and \ref{ass-H2} hold. Let  $\gamma_i>0$ for all $i\in\mathrm{V}$.  Let $\mathbf{s}$ be the unique Nash equilibrium of the game over $\mathrm{G}$.  Then   along the  Distributed Integral  Gradient Nash Equilibrium Flow (\ref{DIF}) it holds 
$$
\lim_{t \to \infty} \xb^i(t)= \mathbf{s}
$$
for all $i\in\mathrm{V}$. Moreover, the convergence rate is exponential. 
\end{theorem}
\noindent{\em Proof}. 
The Flow  \eqref{DIF} can be written in a tight form as 
\begin{equation}
\begin{aligned}\label{DIF_tight}
\dot{\yb}&=- \Lc\Kc\Lc\yb-\eta \Tc \Hc(\yb),\\
\dot{\kb}&=D(\rhob)^\top\Gamma\rhob,
\end{aligned}
\end{equation}
where $\Lc:=\Lb\otimes\mathbf{I}_{nm}
$, $\Kc:=\mathrm{diag}(k_1,\dots,k_n)\otimes\mathbf{I}_m$, $\Tc:=\mathrm{blkdiag}(\Tb_1,\dots,\Tb_n)$, $\kb=[k_1,\dots,k_n]^\top$, $\rhob=[\rhob^{1,T},\dots,\rhob^{n,T}]^\top$, $D(\rhob)=\mathrm{blkdiag}(\rhob^{1},\dots,\rhob^{n})$ and $\Gamma=\mathrm{diag}(\gamma_1,\dots,\gamma_n)$.

We introduce the state error by defining $\yl:=\yb-\mathbf{1}_n\otimes\sbf$,
$\overline{\kb}=\kb-k^\ast \mathbf{1}_n$, where $k^\ast>0$ will be determined later. Denote $\Kc^\ast:=\mathrm{diag}(k^\ast,\dots,k^\ast)\otimes\mathbf{I}_m$ and $\overline{\Kc}:=\mathrm{diag}(\overline{k}_1,\dots,\overline{k}_n)\otimes\mathbf{I}_m$. 

To prove the convergence of the system, we will introduce a projection matrix and decompose $\yl$.
We let $\mathbf{S}\in\mathbb{R}^{n\times(n-1)}$ be a matrix whose rows are eigenvectors corresponding to nonzero eigenvalues of 
$\Lb$.
Similarly we have  
    $\yl = \mathbb{S}\ych + \onb\ypi$, from which we can derive
\begin{equation}
\begin{aligned}\label{DIF_0}
\ychd&=-\mathbb{S}^\top\Lc\overline{\Kc}\Lc\mathbb{S}\ych-\Lambda^2\ych- \mathbb{S}^\top \Tc \Hl(\yl), \\
\ypid&=- \onb^\top \Tc \Hl(\yl), 
\\
\dot{\overline{\kb}}&=D(\rhob)^\top\Gamma\rhob
\end{aligned}
\end{equation}
where  $\Lambda:=\mathrm{diag}(\lambda_2,\dots,\lambda_n)\otimes\mathbf{I}_m$ and  
$\Hl(\yl):=\Hc(\yl+\mathbf{1}_n\otimes\sbf)-\Hc(\mathbf{1}_n\otimes\sbf)$.

The function $V_1:=\frac{1}{2}\|\ych\|^2$ satisfies 
\begin{align*}
\dot{V}_1 &=
-\ych^\top \mathbb{S}^\top\Lc\overline{\Kc}\Lc\mathbb{S}\ych-\ych^\top \Lambda^2\ych-
  \ych^\top \mathbb{S}^\top \Tc \Hl(\yl)
\\ 
&\leq -(\lambda^2_2k^\ast-L_\Hc) \|\ych\|^2 -\ych^\top \mathbb{S}^\top\Lc\overline{\Kc}\Lc\mathbb{S}\ych
\\
& \ \ \ + L_\Hc\|\ych\|\|\ypi\|.
\end{align*}
The function  $V_2:=\frac{1}{2}\|\ypi^2\|$ satisfies 
    \begin{align*}
    \dot V_2
    &= -  \ypi^\top\onb^\top\Tc[\Hc(\yl+\mathbf{1}_n\otimes\sbf)-\Hc(\onb\ypi+\mathbf{1}_n\otimes\sbf)\\
    &\ \ \ +\Hc(\onb\ypi+\mathbf{1}_n\otimes\sbf)-\Hc(\mathbf{1}_n\otimes\sbf)]\\
    &\leq -  \frac{\mu}{n} \|\ypi\|^2+  \|\ypi\| L_\Hc \|\ych\|. 
    \end{align*}
Then we introduce the function 
$V_3=\frac{1}{2}\overline{\kb}^\top\Gamma^{-1}\overline{\kb}$  satisfying 
\begin{align*}
\dot{V}_3 =
\sum_{i=1}^n(k_i-k^\ast)\rhob^{i\top}\rhob^i=\rhob^\top\overline{\Kc}\rhob=\yb \Lc\overline{\Kc}\Lc\yb=\ych^\top \mathbb{S}^\top\Lc\overline{\Kc}\Lc\mathbb{S}\ych.
\end{align*}

For the  Lyapunov function $ V: = V_1+V_2+V_3$, we can show that is  positive definite and
    \begin{align*}
    \dot V&\leq -(\lambda^2_2k^\ast-L_\Hc  )\|\ych\|^2
    - \frac{\mu}{n} \|\ypi\|^2+2L_\Hc\|\ych\|\|\ypi\|.
    \end{align*}
We choose $k^\ast=\frac{2L^2_
\Hc n}{\mu\lambda_2^2}+\frac{L_\Hc}{\lambda_2^2}$ and $\dot{V}$ will be semi-negative definite. The proof follows from the same Lyapunov analysis as that in proof of Theorem \ref{thm5.1}.  \hfill$\square$

 \section{Bibliographic Remarks}
Theorem \ref{thm5.1} for the Distributed Gradient Nash Equilibrium Flow is taken from \cite{gadpav}. The structure of the Distributed Gradient Nash Equilibrium Flow is consistent with the Distributed Diminishing Gradient Flow  (\ref{distributed-gradient}) for distributed optimization. The augmented state vector $\mathbf{x}^i$ and the selective gradient descent on $\mathbf{x}^i_i$ only are key factors for convergence to a Nash equilibrium.  Theorem \ref{thm5.2} for the Distributed Integral Gradient Nash Equilibrium  Flow is collected from \cite{persis2019}. The adoption of the integral consensus is consistent with the idea in the Distributed PI Constrained Optimization Flow (\ref{Yang_COF}) discussed in Chapter 4.

It is worth emphasizing that the discussions in this chapter are selective, designed to extend the themes developed in the preceding chapters. Nonetheless, other distributed Nash equilibrium flows reported in the literature (some predating the results presented here) also provide valuable insights. For example, \cite{YeMaojiao2017} proposed a leader–following gradient flow with strong convergence guarantees. Moreover, the study of discrete algorithms for distributed Nash equilibrium-seeking has also been a major topic, with a series of excellent results developed in the past decade, e.g., \cite{YI2019, Dis_Nash_1,Dis_Nash_2,Dis_Nash_3,LeiSIAM}.

 \chapter{Compressed Communication Flows }
Distributed computing provides flexibility and scalability for computation tasks over networks with decentralized data. The premise lies in solving system-level problems without relying on a central coordinator. The price that comes along with this premise is the high demand for node-to-node communications in distributed algorithms. In particular, at any given time, agents exchange state vectors at least the same size as the global decision variable. 

This chapter introduces distributed flows with compressed communications for convex optimization problems over networks. 

\section{Information Compressors}
In real-world communication systems, continuous signals are first discretized by quantization and then encoded by binary strings.  For a continuous vector, its information complexity arises from the following two interrelated but different aspects of its state space: 
\begin{itemize}
\item[(i)] Dimensionality: The number of required codewords increases exponentially with the dimension of the vector, even  in the simplest case where each dimension only takes binary values. 
\item[(ii)] Magnitude: To achieve  the same sample error, the number of required codewords increases as the maximum magnitude of the vector in its decision space grows. 
\end{itemize}
The scalarization and  contraction compressors, respectively, attempt to compress an $m$-dimensional real vector from these two aspects.  
\subsection{The Scalarization Compressor}
Let $\xb_e$ be a vector in $\in\R^m$. The following scalarization compressor maps all $\xb_e$ to a common one-dimensional subspace in $\R^m$.

\begin{mybox}{The Scalarization Compressor (\cite{LW-TAC})}

{\bf Initialization}: $\bm{\psi}(t) \in\R^m, t\geq 0$

{\bf Input}: $\xb_e\in \R^m$.

{\bf Compressor}: The mapping $\mathbf{C}_1:\mathbb{R}^m\times\mathbb{R}_+\rightarrow \mathbb{R}^m$ defined by $$
\mathbf{C}_1(\xb_e,t)=\bm{\psi}(t)\bm{\psi}(t)^\top\xb_e
$$ is a {\em scalarization compressor}, where  $\bm{\psi}:\mathbb{R}_+\rightarrow \mathbb{R}^m$ is piecewise continuous,  uniformly bounded, and persistently excited, i.e., 
    \begin{equation}
    \label{eq:PE}
    \alpha_2 \Ib_d \geq  \int_{t}^{t+T_1} \bm{\psi}(s)\bm{\psi}^\top (s) ds \geq \alpha_1 \Ib_d\,,\quad \forall t\geq 0\,,
       \end{equation}
    for some constants $\alpha_1,\alpha_2,T_1>0$ 
\end{mybox}

The Scalarization Compressor enables scalar node-to-node communication in a distributed computing algorithm in the following way. All agents in the network hold a common signal $\bm{\psi}(t),t\geq 0$ as initialization of the algorithm. During the implementation,  at each time $t$, node $i$ holding state $\xb_i(t)$ computes
$\bm{\psi}(t)^\top\xb_i(t)$, which is transmitted to its neighbors over the graph $\mathrm{G}$. When a node $j$ receives the scalar codeword $\bm{\psi}(t)^\top\xb_i(t)$, it decodes the information of $\xb_i(t)$  by computing  
 $$
\mathbf{C}_1(\xb_i(t),t)=\bm{\psi}(t)\bm{\psi}(t)^\top\xb_i(t).
$$


\subsection{The Contraction  Compressor}

Another way of compressing a vector $\xb_e \in\R^m$ is by norm contraction. 


\begin{mybox}{The Contraction Compressor (\cite{Beznosikov2020Onbiased})}
{\bf Input}: $\xb_e\in \R^m$.

{\bf Compressor}: The mapping $\mathbf{C}_2:\mathbb{R}^m\times\mathbb{R}_+\rightarrow \mathbb{R}^m$ 
is a {\em contraction compressor} if it holds
    \begin{equation}
    \label{six.contra}
\Big\|\frac{\mathbf{C}_2(\xb_e)}{p}-\xb_e\Big\|^2\leq (1-\varphi)\big\|\xb_e\big\|^2
    \end{equation} 
    for some $\varphi\in(0,1]$ and $p>0$. 
\end{mybox}

\begin{example} We present a few existing contraction compressors that appeared in the literature. 
\begin{itemize}
    \item[(i).] The greedy (Top-k) sparsifier (\cite{Beznosikov2020Onbiased}) is given by 
$$
\mathbf{C}_{2a}(\xb_e)=\sum_{s=1}^{k}[\xb_e]_{i_s}{\bf e}_{i_s}
$$
where $\{{\bf e}_1,\dots,{\bf e}_n\}$ denote the base vectors in $\mathbb{R}^n$,  $i_1,...,i_k$ are the indices of 
largest $k$ coordinates in the absolute value of $\xb_e$.
\item[(ii).]  Uniform quantizer (\cite{bernstein2018signsgd}) is given by 
$\mathbf{C}_{2b}(\xb_e)=\frac{\|\xb_e\|_\infty}{2}\mathrm{sgn}(\xb_e),$ 
where $\mathrm{sgn} (\cdot)$ denotes  the element-wise sign.
\item[(iii).]  Saturated quantizer (\cite{ZR-TAC}) is given by
\[[ \mathbf{C}_{2c}(\xb_e)]_i=\left\{
\begin{array}{l}

            [\xb_e]_i,  \quad\quad \ \ |[\xb_e]_i|\leq \Delta, \\  
             \Delta\lfloor\frac{[\xb_e]_i}{\Delta}\rfloor, \quad |[\xb_e]_i|> \Delta,\\ 
  \end{array}
\right. \] 
where $ i=1,2...,m$, $\Delta\in\mathbb{R}$ denotes the quantization precision and $\lfloor x\rfloor$ denotes integer part of $x$. 
\end{itemize}

It can be proven that $\mathbf{C}_{2a}$, $\mathbf{C}_{2b}$ and $\mathbf{C}_{2c}$ satisfy \eqref{six.contra} with $p=1, \varphi=\frac{k}{m}$; $p=\frac{m}{2}, \varphi=\frac{1}{m^2}$; $p=1, \varphi=\frac{3}{4}$, respectively.
\end{example}



\subsection{Spatio-Temporal Compressors}

The Scalarization Compressor and the Contraction Compressor can be unified under the framework of Spatio--Temporal Compressors \cite{ZR-CDC}.

\begin{definition}
\label{def-ST}
Let $\mathbf{C}:\mathbb{R}^m\times\mathbb{R}_+\rightarrow \mathbb{R}^m$ be a \emph{uniformly linearly bounded} mapping, i.e., there exists a $L_c>0$ such that $\|\mathbf{C}(\xb_e,t)\| \leq L_c\|\xb_e\|$ for all $\xb_e\in\mathbb{R}^m$ and any $t\in\mathbb{R}_+$.  The mapping $\mathbf{C}$ is said to be a \emph{Spatio--Temporal (ST) Compressor}, if the induced continuous-time non-autonomous system  $$\dot\xb_e=-\mathbf{C}(\xb_e,t)$$ is uniformly globally exponentially stable at the origin.
\end{definition}

The following is a stronger version of the definition above.

\begin{definition}
\label{def-SST}
    Given a \emph{uniformly globally Lipschitz} mapping $\mathbf{C}:\mathbb{R}^m\times\mathbb{R}_+\rightarrow \mathbb{R}^m$, i.e., there exists a $L_c>0$ such that $\|\mathbf{C}(\xb_e,t)-\mathbf{C}(\xb_e',t)\| \leq L_c\|\xb_e-\xb_e'\|$ for all $\xb_e,\xb_e'\in\mathbb{R}^m$ and any $t\in\mathbb{R}_+$. The mapping $\mathbf{C}$ is said to be a \emph{Strong Spatio--Temporal (SST) Compressor}, if the induced continuous-time non-autonomous system $$
    \dot\xb_e=-k\mathbf{C}(\xb_e,t)
    $$ is uniformly globally exponentially stable at the origin for any $k>0$.
\end{definition}

\begin{theorem}\label{prop6-1}
(i) The Scalarization Compressor belongs to Strong Spatio--Temporal compressor class. 

(ii)  The Contraction Compressor belongs to  Spatio--Temporal compressor class. 
\end{theorem}
\noindent{\it Proof}. (i) The proof of the statement in Definition 
\ref{def-SST} is straightforward by recalling (\cite{Brian-TAC-1977}) that the system $\dot{\xb}_e=-k\bm{\psi}(t)\bm{\psi}(t)^\top\xb_e$ is globally exponentially stable at the zero equilibrium for any $k>0$. The proof of linear boundedness property can be shown by noting that $\bm{\psi}(t)$ is uniformly bounded.

(ii) We proceed to show the compressor $\mathbf{C}_2(\xb_e)$ satisfying properties Definition \ref{def-ST}.
Note that the contraction compressor \eqref{six.contra} is equivalent to
\begin{equation}
\label{ass_c2'} \|{\mathbf{C}_2(\xb_e)}/{p}\|^2-2{\xb_e^\top\mathbf{C}_2(\xb_e)}/{p}\leq -\varphi\|\xb_e\|^2\,.
\end{equation}

First, we prove that $\mathbf{C}_2$ is the ST compressor in continuous time by proving the system 
    $\dot{\xb}_e=-\mathbf{C}_2(\xb_e,t)$ is exponentially stable at the zero equilibrium. By choosing the Lyapunov function $V_e(\xb_e)={\|\xb_e\|^2}/{p}$ and using \eqref{ass_c2'}, we have
$$
\dot{V}_e=-2{\xb_e^\top\mathbf{C}_2(\xb_e)}/{p}\leq -\varphi\|\xb_e\|^2.
$$
Thus $\xb_e$-system is globally exponentially stable at the zero equilibrium with $\varphi>0$.

Next, we prove that $\mathbf{C}_2$ is the ST compressor in discrete time by proving the system
   $\xb_e(t+1)=\xb_e(t)-\kappa_0\mathbf{C}_2(\xb_e(t))$ is exponentially stable at the zero equilibrium with $\kappa_0=\frac{1}{p}$. By \eqref{ass_c2'},
\begin{align*}
\|\xb_e(t+1)\|^2-\|\xb_e(t)\|^2
&=-\frac{2\mathbf{C}_2(\xb_e(t))^\top\xb_e(t)}{p}+\|\frac{\mathbf{C}_2(\xb_e(t))}{p}\|^2\\
&\leq -\varphi\|\xb_e(t)\|^2.
\end{align*}
Thus $\xb_e$-system is exponentially stable at the zero equilibrium  with $\varphi\in(0,1]$.

Then, by \eqref{ass_c2'} and using the Young's inequality, we have
\begin{align}
\label{eq:C2_1}
\|{\mathbf{C}_2(\xb_e)}/{p}\|^2\leq  \frac{1}{2}\|{\mathbf{C}_2(\xb_e)}/{p}\|^2-(\varphi-2)\|\xb_e\|^2
\end{align}
which implies
\begin{align}
\|{\mathbf{C}_2(\xb_e)}\|&\leq  p\sqrt{{2(2-\varphi)}}\|\xb_e\|\\
&\leq 2p\|\xb_e\|.
\end{align}
Here the last inequality is obtained by $\varphi\in(0,1]$. Thus the linear boundedness property is proved with $L_c=2p>0$. This completes the proof.
\hfill$\square$

\section{Scalarization Compressor Flows}
This section focuses on the scalarization compressor when applied to the consensus and distributed optimization flows. The linear structure and the strong spatio-temporal compressing property of the scalarization compressor lead to great convenience 
in the analysis.

\subsection{Scalarization Compressor Consensus Flow}

We first apply the Scalarization Compressor to the average consensus flow \eqref{consensus-flow-origin}, where the node states go through the compressor before being transmitted. 

 \begin{mybox}{Scalarization Compressed Consensus Flow (\cite{LW-TAC})}

          
          {\bf Initialize}: $\mathbf{x}_i(0) \in \mathbb{R}^m$ for all $i\in\mathrm{V}$. 

             \medskip
          
      {\bf Flow}: For each $i\in \mathrm{V}$ and all $t\geq 0$, the $\mathbf{x}_i(t)$ is governed by   
\begin{align}
\label{sccf}
\dot{\mathbf{x}}_i(t) = \sum\limits_{j=1}^n \mathbf{W}_{ij}   \bm{\psi}(t)   \bm{\psi}(t)^\top (\mathbf{x}_j(t)- \mathbf{x}_i(t)), \ i\in\mathrm{V}.
\end{align}
\end{mybox}

\medskip

\begin{theorem}\label{thm-sccf1}
The Scalarization Compressed Consensus Flow (\ref{sccf}) ensures 
$$
\Big\|\mathbf{x}(t) -\mathbf{x}_{\rm ave}(0)  \mathbf{1}\Big\| ^2\leq  c\|\mathbf{x}(t_0)\|^2 \gamma^{(t-t_0)}\,,\quad t\geq t_0$$
with
$$
\gamma=\Big(1-\frac{2\alpha_1\lambda_2}{(1+T\lambda_n)^2}\Big)^{1/T}\,,\quad
c={1}/\Big(1-\frac{2\alpha_2\lambda_2}{(1+T\lambda_n)^2}\Big)\,.
$$
\end{theorem}
\noindent{\it Proof}. Let $x\in \mathbb{R}^b$ and $\Phi(\cdot)$ be a symmetric piecewise continuous and  bounded  matrix function mapping from $\mathbb{R}^{\geq 0}$ to $\mathbb{R}^{b\times b}$, and denote $\bar \Phi=\sup\limits_{t\geq t_0}\|\Phi(t)\|$. Consider the linear time-varying {system}
\begin{equation}\label{LTV}
\dot{x}=-\Phi(t) x\,,
\end{equation}
for which we have the following lemma.

\begin{lemma}\label{lem1}
 The origin of system (\ref{LTV})  is  globally exponentially  stable (GES), i.e., there exist constants $k_x,\gamma_x>0$ such that, for all $x(t_0)\in\mathbb{R}^{b}$
 \[
 \|x(t)\|^2 \leq k_x\|x(t_0)\|^2 e^{-\gamma_x (t-t_0)}\,,\quad \forall t\geq t_0
 \]
iff the matrix square root of $\Phi$, i.e., $\Phi^{\frac{1}{2}}$ is PE, i.e., there exist  constants $\alpha_1,T_1>0$ such that
\begin{equation}\label{100}
\int_{t}^{t+T_1} \Phi (s) ds \geq \alpha_1 \Ib_b\,,\quad \forall t\geq t_0\,.
\end{equation}
Moreover, if (\ref{100}) holds, then there holds
\begin{equation}\label{eq:app-gammak}
\gamma_x=-\frac{1}{T_1}\ln\Big(1-\frac{2\alpha_1}{(1+\bar\Phi T_1)^2}\Big)\,,
k_x={1}/\Big(1-\frac{2\alpha_1}{(1+\bar\Phi T_1)^2}\Big)
\,.
\end{equation}
\end{lemma}
\begin{proof}
The first part of the statement on the equivalence between the GES of (\ref{LTV}) and the PE condition  \eqref{100} is clear by (\cite{Brian-TAC-1977,Narendra-SIAM-1977}). Regarding the proof on the convergence rate of the  system (\ref{LTV}) under the PE condition, it follows along the same line of the proof of (\cite[Lemma 5]{Loria2002}). For simplicity, a sketch of proof is given  below. 

By defining $V(t)={\|x(t)\|^2}/{2}$, one can follow the proof of \cite[Lemma 5]{Loria2002}  to show that 
\[
\frac{\alpha_1\rho}{1+\rho}\|x(t)\|^2\leq (1+\rho\bar\Phi^2T_1^2)[V(t)-V(t+T_1)]
\]
holds for all $\rho>0$, implying
\[
V(t+T_1) \leq \Big(1-\frac{2\alpha_1}{(1+\bar\Phi T_1)^2}\Big)V(t)\,
\]
by fixing $\rho=\frac{1}{\bar\Phi T_1}$.
As a result, it follows that
\[
V(t) \leq k_x V(t_0) e^{-\gamma_x(t-t_0)}\,,\quad \forall t\geq t_0
\]
with $k_x,\gamma_x$ given in \eqref{eq:app-gammak}. This, by $V(t)={\|x(t)\|^2}/{2}$, completes the proof.
\end{proof}

Let us now proceed and complete the proof of the theorem. By collecting all agent flows (\ref{sccf}), we can write the network flow into the following compact form
\begin{equation}\label{laplacian}
\dot{\mathbf{x}}(t)  =- \Big( \mathbf{L}_{\mathrm{G}}\otimes \bm{\psi}(t)\bm{\psi}^\top(t)\Big) \mathbf{x}(t).
\end{equation}
In the following, we denote
\begin{equation}
\label{eq:Ccal}
    \mathcal{C}(t)= \bm{\psi}(t)\bm{\psi}^\top(t)\,,
\end{equation}
and employ Lemma \ref{lem1} for the proof. 
The key idea lies in showing that the global consensus of (\ref{laplacian}) is equivalent to the {\it Globally Exponential Stablity} of a system in the form of \eqref{LTV}, for which the PE condition \eqref{100} holds if and only if \eqref{eq:PE} holds. This completes the proof by recalling the first part of Lemma \ref{lem1}.

Now, as $\mathbf{1}_n^\top\mathbf{L}_{\mathrm{G}}=0$, we have
$\frac{1}{n}(\mathbf{1}_n^\top\otimes \Ib_m)\dot{\mathbf{x}}(t) = 0
$ for all $t\geq t_0$,
which implies 
\begin{equation}\label{eq:appb-xbstar}\begin{array}{l}
\xb^\star = \frac{1}{n}(\mathbf{1}_n^\top\otimes \Ib_m){\mathbf{x}}(t_0)= \frac{1}{n}(\mathbf{1}_n^\top\otimes \Ib_m){\mathbf{x}}(t)\,.
\end{array}\end{equation}
With this in mind, as before, we let $S\in\mathbb{R}^{n\times(n-1)}$ be a matrix whose rows being eigenvalue vectors corresponding to nonzero eigenvalues of $\mathbf{L}_{\mathrm{G}}$,  satisfying
\begin{equation}\label{eq-S2}
\begin{aligned}
    \Sb^\top\mathbf{1}_n &=0\\
    \mathbf{I}_n &= \Sb\Sb^\top +\mathbf{1}_n\mathbf{1}_n^\top/n \\ \Sb^\top \Sb &= \mathbf{I}_{n-1}\\
    \Sb^\top\mathbf{L}_{\mathrm{G}}\Sb&=\Lambda:=\diag\{\lambda_2,\ldots,\lambda_n\}. 
\end{aligned}
\end{equation}
Define $\mathbb{S} := \Sb\otimes \mathbf{I}_m$ and 
\begin{equation}\label{eq:appc-y}
\mathbf{z}:=\mathbb{S}^\top\mathbf{x}\,,
\end{equation}
whose  time derivative  along \eqref{laplacian} is given by
\begin{equation}
\label{ysys}\begin{array}{l}
\dot{\mathbf{z}}(t)
=-\Big(\Sb^\top\mathbf{L}_{\mathrm{G}}\otimes  \mathcal{C}(t)\Big) \mathbf{x}(t)\\
= -\Big(\Sb^\top\mathbf{L}_{\mathrm{G}}(\Sb\Sb^\top  +\mathbf{1}_n\mathbf{1}_n^\top/n)\otimes  \mathcal{C}(t)\Big) \mathbf{x}(t)\\
= -\Big(\Lambda \otimes  \mathcal{C}(t)\Big) \mathbf{z}(t)
\end{array}
\end{equation}
where the second and third equalities are obtained by using the second equality of \eqref{eq-S2} and the fact that $\mathbf{L}_{\mathrm{G}}\mathbf{1}_n=0$, respectively. As $\mathrm{G}$ is undirected and connected,  we have
\begin{equation}\label{eq_lambda2}
   \lambda_n \mathbf{I}_{n-1}  {\succeq}  \Lambda  {\succeq} \lambda_2 \mathbf{I}_{n-1} {\succ}0\,,
\end{equation}
with $\lambda_2, \lambda_n>0$ being the second smallest eigenvalue and the maximal eigenvalue of $\mathbf{L}_{\mathrm{G}}$, respectively. Note that the resulting $\zb$-flow is a {linear time-varying system}  of the form \eqref{LTV} with a symmetric piecewise continuous and  bounded matrix $\Phi(t)=\Big(\Lambda \otimes  \mathcal{C}(t)\Big)$.

To this end,  we observe from \eqref{eq:appb-xbstar}, \eqref{eq-S2} and \eqref{eq:appc-y} that
\begin{equation}\label{eq:appb-y}
\mathbf{x}(t)-\mathbf{1}_n\otimes\xb^\star = \mathbb{S}\mathbf{z}(t)
\end{equation}
which,  by Definition 1, proves that the flow (\ref{sccf}) achieves the global exponential stability,  \emph{if and only if} the linear time-varying system  of $\mathbf{z}(t)$ is globally exponentially stable at the origin.

It is further noted from Lemma \ref{lem1} that  the $\zb$-system  is GES at the origin if and only if  for some positive $\alpha_1$ and $T_1$,
\begin{equation}\label{eq:V-PE}
\int_{t}^{t+T_1} \Big(\Lambda \otimes \mathcal{C}(\tau)\Big) d\tau  {\succeq} \alpha_1\mathbf{I}_{mn}\,, \quad \forall t\geq t_0\,.
\end{equation}
Thus, the proof reduces to show that \eqref{eq:V-PE} holds \emph{if and only if} \eqref{eq:PE} holds.

Note that
\[
  \int_{t}^{t+T}  \Big(\Lambda \otimes \mathcal{C}(\tau)\Big)  d\tau 
  =\Lambda \otimes\Big(\int_{t}^{t+T} \mathcal{C}(\tau) d\tau\Big)\,.
\]
By recalling \eqref{eq_lambda2}, it then can be easily verified that 
\[
   \eqref{eq:PE} \quad \Longrightarrow\quad \int_{t}^{t+T} \bm{\psi}(\tau)\bm{\psi}^\top(\tau)  d\tau  {\succeq} \alpha\lambda_2 \mathbf{I}_{mn}\,,
\]
verifying \eqref{eq:V-PE}, and 
\[
\eqref{eq:V-PE} \quad \Longrightarrow\quad \int_{t}^{t+T_1} \bm{\psi}(\tau)\bm{\psi}^\top(\tau) d\tau   {\succeq} (\alpha_1/\lambda_n)\mathbf{I}_m\,,
\]
verifying \eqref{eq:PE}. The proof  thus is  completed.

\subsection{Scalarization Compressor Linear Equation Flow}
The Scalarization Compressor can also be applied to the Consensus + Projection linear equation flow for the network linear equation (\ref{LinearEquation}). 

 \begin{mybox}{Scalarization Compressed LAE Flow (\cite{LW-TAC})}

          
          {\bf Initialize}: $\mathbf{x}_i(0) \in \mathbb{R}^m$ for all $i\in\mathrm{V}$. 

             \medskip
          
      {\bf Flow}: For each $i\in \mathrm{V}$ and all $t\geq 0$, the $\mathbf{x}_i(t)$ is governed by   
\begin{align}
\label{eq:LAE_solver}
\dot{\mathbf{x}}_i(t) = \sum\limits_{j=1}^n \mathbf{W}_{ij}   \bm{\psi}(t)   \bm{\psi}(t)^\top (\mathbf{x}_j(t)- \mathbf{x}_i(t))- s\mathbf{A}_i(\mathbf{A}_i^\top\xb_i(t)-\bb_i).
\end{align}
\end{mybox}

\begin{theorem}\label{thm-sccf2}
Let $\mathbf{C}_{1}(\xb_e,t)=\bm{\psi}(t)   \bm{\psi}(t)^\top \mathbf{x}_e(t)$ be a scalarization compressor.  {Then for $s>0$}, the flow (\ref{eq:LAE_solver}) solves the network linear equation (\ref{LinearEquation})  {with linear convergence}, i.e., 
\begin{equation}\label{eq:GEAC_LAE}
\| \mathbf{x}(t)-  \mathbf{1}_n\otimes\mathbf{v}^{\ast}\| =  \mathcal{O}\left({\gamma_{f}}^t\right),
\end{equation}
where $\mathbf{v}^\star=(\mathbf{A}^\top\mathbf{A})^{-1}\mathbf{A}\mathbf{b}$, and the convergence rate 
\[
\gamma_f=\Big(1-\frac{2\bar\alpha}{(1+(\lambda_n+ 2sh_M^2)) T)^2}\Big)^{1/T}\,,
\]
with $\bar\alpha = ({\alpha'  - \sqrt{{\alpha'} ^2-4\lambda_2\alpha\rho_m Ts}})/{2}$ for $\alpha' = \lambda_2\alpha + (h_M^2+\rho_m)Ts$.
\end{theorem}
\noindent{\it Proof}. The  network flow (\ref{eq:LAE_solver}) can be compactly described as
\begin{equation}
\dot{\mathbf{x}}(t)  = - \big( \mathbf{L}_{\mathrm{G}} \otimes \mathcal{C}(t)\big) \mathbf{x}(t) - s(\mathsf{A}\mathbf{x}(t)-\mathsf{B}),
\end{equation}
where
$\mathsf{A} = \mbox{blkdiag}\bigg({\mathbf{A}_1\mathbf{A}_1^\top},\cdots,{\mathbf{A}_n\mathbf{A}_n^\top}\bigg)
$ and $
\mathsf{B} = \big({b_1\Hb_1^\top},\cdots,{b_n\Hb_n^\top}\big)^\top.
$

We continue to define
$
\mathbf{z}:=\mathbf{S}^\top\mathbf{x}\,
$
with $S$ satisfying \eqref{eq-S2}, and  the error between the averaged state and the optimal solution as
\begin{equation}\label{eq-tilde_x}
\tilde{\mathbf{x}}(t) := \big(\frac{1}{n}\mathbb{I}^\top\big)\mathbf{x}(t) - \vb^\ast\,,
\end{equation}
where  $\mathbb{I}:=\mathbf{1}_n\otimes \mathbf{I}_m$ and $\vb^\ast$ is the unique solution, satisfying
\begin{equation}\label{eq-y_ast}
    \mathsf{A}\mathbb{I}\mathbf{v}^\ast=\mathsf{B}\,.
\end{equation}
This, together with \eqref{eq-tilde_x}, implies
\begin{equation}\label{eq-B}
\mathsf{A}\mathbb{I}\tilde{\mathbf{x}}(t) = \mathsf{A}\mathbb{I}\,\mathbb{I}^\top\mathbf{x}(t) - \mathsf{B}\,.
\end{equation}

By using $
\mathbf{z}=\mathbf{S}^\top\mathbf{x}$, it is clear that $\xb = \mathbf{S}\zb+ \mathbf{1}_n\otimes\tilde\xb + \mathbf{1}_n\otimes\vb^\ast$, which implies
\begin{equation}\label{eq:F2}
\|\xb(t)-\mathbf{1}_n\otimes\vb^\ast\| \leq \|\mathbf{z}(t)\| + \sqrt{n}\|\tilde{\mathbf{x}}(t)\|\,.
\end{equation}
Thus, to prove the linear convergence of $\xb(t)-\mathbf{1}_n\otimes\vb^\ast$, we  turn to study the linear or exponential convergence  of $(\mathbf{z}(t),\tilde{\mathbf{x}}(t))$.

We now proceed to derive the flows of $\mathbf{z}(t)$ and $\tilde{\mathbf{x}}(t)$, which can be described as
\begin{align*}
    \dot \zb &= - (\Lambda \otimes  \mathcal{C}(t)) {\mathbf{z}} - s\mathbf{S}^\top(\mathsf{A}\mathbf{x}-\mathsf{B})\\
    &= - (\Lambda \otimes  \mathcal{C}(t)) {\mathbf{z}} - s\mathbf{S}^\top\cdot\left[\mathsf{A}\left(\mathbf{S}\mathbf{S}^\top +\mathbb{I}\,\mathbb{I}^\top/n\right)\mathbf{x}-\mathsf{B}\right]\\
    &= - (\Lambda\otimes  \mathcal{C}(t)+s\mathbf{S}^\top\mathsf{A}\mathbf{S}) {\mathbf{z}}  - s\mathbf{S}^\top \mathsf{A}\mathbb{I}\tilde{\mathbf{x}}
\end{align*}
where the second and third equations are obtained by using 
$\mathbf{S}\mathbf{S}^\top +\mathbb{I}\mathbb{I}^\top/n =\mathbf{I}_{nm}$ and \eqref{eq-B}, respectively,
and
\begin{equation}
\label{eq:x-t}
\begin{aligned}
    \dot {\tilde\xb} &= - \frac{s}{n}\mathbb{I}^\top(\mathsf{A}\mathbf{x}-\mathsf{B})\\
    &=- \frac{s}{n}\mathbb{I}^\top\left[\mathsf{A}\left(\mathbf{S}\mathbf{S}^\top +\mathbb{I}\,\mathbb{I}^\top/n\right)\mathbf{x}-\mathsf{B}\right]\\
    &= - \frac{s}{n}\mathbb{I}^\top\mathsf{A}\mathbf{S}\zb - \frac{s}{n}\mathbb{I}^\top
    \mathsf{A}\mathbb{I}\tilde{\mathbf{x}}.
\end{aligned}
\end{equation}

Further, denote $\bm{\zeta} = \begin{bmatrix}
    \zb\cr  \sqrt{n} \tilde\xb
\end{bmatrix}$, which yields
\begin{equation}\label{eq-sys_zetab}
    \dot{\bm{\zeta}} = -\mathcal{A}(t)\bm{\zeta}
\end{equation}
where $\mathcal{A}(t)$ is a \emph{symmetric} \emph{piece-wise continuous}  matrix of the form
\[
\mathcal{A} = 
\begin{bmatrix}
     \Lambda \otimes  \mathcal{C}(t)+s\mathbf{S}^\top\mathsf{A}\mathbf{S} &  \frac{s}{\sqrt{n}}\mathbf{S}^\top\mathsf{A}\mathbb{I}\cr
     \frac{s}{\sqrt{n}}\mathbb{I}^\top\mathsf{A}\mathbf{S} &  \frac{s}{n}\mathbb{I}^\top
    \mathsf{A}\mathbb{I}
\end{bmatrix}\,.
\]
Clearly, $\mathcal{A}(t)$ is bounded, which can be easily verified using \eqref{eq-S2}, \eqref{eq_lambda2} and $\|\mathcal{C}(t)\|= 1$ to satisfy
\begin{equation}\label{eq:A-up}
    \|\mathcal{A}(t)\| \leq \lambda_n+ 2s\|\mathsf{A}\| = \lambda_n+ 2sh_M^2\,,\quad \forall t\geq t_0.
\end{equation}

Next we proceed to show that $\mathcal{A}^{{1}/{2}}$ is PE. Specifically,  let
\begin{align*}
\Psi(t)&:=\int_{t}^{t+T}\mathcal{A}(\tau) d\tau \\
&= 
\begin{bmatrix}
     \Lambda \otimes  \int_{t}^{t+T}\mathcal{C}(\tau)d\tau+T s\mathbf{S}^\top\mathsf{A}\mathbf{S} &  \frac{Ts}{\sqrt{n}}\mathbf{S}^\top\mathsf{A}\mathbb{I}\cr
     \frac{Ts}{\sqrt{n}}\mathbb{I}^\top\mathsf{A}\mathbf{S} &  \frac{Ts}{n}\mathbb{I}^\top
    \mathsf{A}\mathbb{I}
\end{bmatrix}
\end{align*}
and show its positive-definite property by considering 
\begin{align*}
\begin{bmatrix}
    z\cr x
\end{bmatrix} ^\top\Psi(t) \begin{bmatrix}
    z\cr x
\end{bmatrix}
&\geq \lambda_2\alpha \|z\|^2 + Ts \|\mathsf{A}^{1/2}\mathbf{S} z\|^2 \\  \qquad  & \qquad + 2\frac{Ts}{\sqrt{n}}z^\top\mathbf{S}^\top\mathsf{A}\mathbb{I} x + \frac{Ts}{n}\|\mathsf{A}^{1/2}\mathbb{I} x\|^2\\
&\geq \lambda_2\alpha \|z\|^2 - \frac{\mu Ts}{1-\mu} \|\mathsf{A}^{1/2}\mathbf{S} z\|^2 +   \frac{\mu Ts}{n}\|\mathsf{A}^{1/2}\mathbb{I} x\|^2 \\
&\geq \left(\lambda_2\alpha- \frac{\mu Ts}{1-\mu} h_M^2 \right) \|z\|^2 + \mu Ts \rho_m\|x\|^2
\end{align*}
for all $\frac{\lambda_2\alpha}{\lambda_2\alpha + Ts h_M^2}<\mu < 1$, and $z\in\mathbb{R}^{m(n-1)}$ and $x\in\mathbb{R}^{m}$. Moreover, by fixing
\[
\mu = \frac{\alpha' - \sqrt{\alpha'^2-4\lambda_2\alpha\rho_m Ts}}{2\rho_m T s}
\]
where $\alpha'=\lambda_2\alpha + (h_M^2+\rho_m)Ts$, it can be concluded that
\[
\Psi(t):=\int_{t}^{t+T}\mathcal{A}(\tau) d\tau  {\succeq} \bar\alpha \mathbf{I}_{mn}\,,\quad \forall t\geq t_0
\]
with
\[
\bar\alpha := \frac{\alpha' - \sqrt{\alpha'^2-4\lambda_2\alpha\rho_m Ts}}{2}\,.
\]

This in turn verifies that  $\mathcal{A}^{\frac{1}{2}}$ is PE, verifying the globally exponential stability of $\bm{\zeta}$-system \eqref{eq-sys_zetab}, by recalling Lemma \ref{lem1} and using \eqref{eq:A-up}, with the convergence rate 
\[
\bar\gamma_f=-\frac{1}{T}\ln\Big(1-\frac{2\bar\alpha}{(1+(\lambda_n+ 2sh_M^2)) T)^2}\Big)\,.
\]
The proof is thus completed by noting $\gamma_f=e^{-\bar\gamma_f}$.

\section{Spatio-Tempral Compressor Flows}
We now turn our attention to consensus flows and distributed optimization flows with general spatial-tempral compressors.

\subsection{Direct SST Consensus Flow}
We first study the case where a strong spatial-temporal (SST) compressor acts directly on the node state in the consensus flow. 
 \begin{mybox}{Direct SST Compression Consensus Flow (\cite{ZR-CDC})}

          
          {\bf Initialize}: $\mathbf{x}_i(0) \in \mathbb{R}^m$ for all $i\in\mathrm{V}$. 

             \medskip
          
      {\bf Flow}: For each $i\in \mathrm{V}$ and all $t\geq 0$, the $\mathbf{x}_i(t)$ is governed by   
\begin{equation}
\label{eq:AC.a}
\begin{aligned}
 \dot{\mathbf{x}}_i(t) &= \displaystyle\sum_{j=1}^n \mathbf{W}_{ij}    \big(\xb_{j,c}(t)- \xb_{i,c}(t)\big) \\
    \xb_{i,c}(t)&=\mathbf{C}(\xb_{i}(t),t), \ i\in\mathrm{V}.
    \end{aligned}
\end{equation}
\end{mybox}

 Given an SST compressor $\mathbf{C}$, it is clear that the system 
    \[
\dot{\yb}_e=-\Lambda \mathcal{C}(\yb_e,t),
\] 
where by definition
\begin{align*}
{\yb}_e&:=[\yb_1^\top,...,\yb_{n-1}^\top]^\top\in\mathbb{R}^{(n-1)m}\\
\Lambda&:= \mathrm{diag}
 (\lambda_2,...,\lambda_n)\otimes \mathbf{I}_m\\
\mathcal{C}(\yb,t)&:=[\mathbf{C}^{T}(\yb_{1},t),...,\mathbf{C}^{T}(\yb_{n-1},t)]^\top,
\end{align*} 
is uniformly globally exponentially stable at the zero equilibrium. By the converse Lyapunov Theorem for exponential stability (\cite[Theorem 4.14]{Khalil2002}), this implies the existence of a Lyapunov function $V_e:\mathbb{R}^{(n-1)m}\times\mathbb{R}_+\rightarrow\mathbb{R}_+$ such that 
\begin{equation}
\label{eq:Ve}
\begin{aligned}
c_1\|\yb_e\|^2 \leq V_{e}(\yb_e,t)\leq c_2\|\yb_e\|^2\\
  \frac{\partial V_{e}}{\partial t} - \frac{\partial V_{e}}{\partial \yb_e} \Lambda \mathcal{C}(\yb_e,t) \leq -c_3\|\yb_e\|^2\\\
  \|\frac{\partial V_{e}}{\partial \yb_e}\| \leq c_4 \|\yb_e\|
\end{aligned}
\end{equation}
for some $c_1,c_2,c_3,c_4>0$.

With this in mind, defining $\mathbb{S}:=\mathbf{S}\otimes\mathbf{I}_d$, where  $\mathbf{S}\in\mathbb{R}^{n\times(n-1)}$ is a matrix whose rows are orthogonal eigenvectors corresponding to nonzero eigenvalues of 
$\mathbf{W}$, 
and for ${\xb}_e=[\xb_1^\top,...,\xb_{n}^\top]^\top\in\mathbb{R}^{nm}$, $\mathcal{C}(\xb,t):=[\mathbf{C}^{T}(\xb_{1},t),...,\mathbf{C}^{T}(\xb_{n},t)]^\top$, we are ready to propose the following assumption. 
\begin{assumption}
\label{six.ass}
    For an SST compressor $\mathbf{C}$, there holds
    \begin{equation}
\label{propery iii}
\|\mathcal{C}(\mathbb{S}^\top\xb,t)-\mathbb{S}^\top\mathcal{C}(\xb,t)\|\leq \delta \|\mathbb{S}^\top\xb\|\,,\quad \forall (\xb,t)\in\mathbb{R}^{nd}\times\mathbb{R}_+
\end{equation}
for $\delta<{c_3}/{(c_4\lambda_n)}$.
\end{assumption}

\begin{theorem}\label{thm-AC.a}
 For the flow \eqref{eq:AC.a} with an {SST compressor} $\mathbf{C}$, if Assumption \ref{six.ass} holds, then there holds
$
\|\xb_i(t) - {\xb_{ave}(0)}\|^2 = \mathcal{O}(e^{-\gamma t})\,
$
for $\gamma=\frac{c_3-c_4\delta\lambda_n}{c_1}$.
\end{theorem}
\noindent{\it Proof}. The flow \eqref{eq:AC.a} can be written in a tight form as 
\begin{equation}\label{eq:AC.a.1}
  \begin{aligned}
    \dot{\xb}&=-\mathcal{L}\xb_c,\\
    \xb_c&= \mathcal{C}(\xb,t),
\end{aligned}
\end{equation}
where $\xb:=[\xb_1^\top,...,\xb_n^\top]^\top$,  $\xb_c:=[\xb_{1,c}^\top,...,\xb_{n,c}^\top]^\top$ and $\mathcal{L}:=\Lb\otimes\mathbf{I}_d$. 

We decompose $\xb$  by defining $\xb_\perp:=\mathbb{S}^\top\xb=[\xb^\top_{\perp,1},...,\xb^\top_{\perp,n-1}]^\top$ and $\xb_\parallel:=\mathbb{I}^\top\xb$, 
where  $\mathbb{I}:=\frac{1}{\sqrt{n}}\mathbf{1}_n\otimes \mathbf{I}_d$. 
We can obtain that $\dot{\xb}_\parallel=\mathbf{0}_{d}$ in \eqref{eq:AC.a.1} by the fact
\begin{equation}
\begin{aligned}\label{eq:HL}
\mathbb{I}^\top \mathcal{L}=\mathbf{0}\quad \mathcal{L}\mathbb{I}=\mathbf{0}.
\end{aligned}
\end{equation}
Then with the fact
\begin{equation}
 \begin{aligned}
     \label{eq:HK}\mathbb{S}\mathbb{S}^\top+\mathbb{I}\ \mathbb{I}^\top=\mathbf{I}_{nd},
     \end{aligned}
 \end{equation}
it can be noticed that we can prove $\xb_i$ converges to average consensus by proving $\xb_\perp$ converges to zero equilibrium. 

We can obtain the derivation of $\xb_\perp$ along with time 
\begin{equation}\label{eq:AC.a.2}
 \begin{aligned}
\dot{\xb}_\perp= -\mathbb{S}^\top\mathcal{L}\mathbf{\mathcal{C}}(\xb,t).
\end{aligned}   
\end{equation}
Define the Lypanuov function of \eqref{eq:AC.a.2} $V(\xb_\perp,t):=V_e(\xb_\perp,t)$. which is defined in \eqref{eq:Ve}, then we have
\begin{align}\label{eq:AC.a.V}
\dot{V}&=\frac{\partial V}{\partial t} - \frac{\partial V}{\partial \xb_\perp} \Lambda \mathcal{C}({\xb}_\perp,t)+\frac{\partial V}{\partial \xb_\perp}[\Lambda \mathcal{C}({\xb}_\perp,t)-\mathbb{S}^\top\mathcal{L}\mathbf{\mathcal{C}}(\xb,t)] \nonumber \\
&\leq -(c_3-c_4\delta\lambda_n)\|\xb_\perp\|^2,
\end{align}
where the  inequality is obtained by the fact
\begin{align}
\|\Lambda \mathcal{C}(\yb_e,t)-\mathbb{S}^\top\mathcal{L}\mathbf{\mathcal{C}}(\xb,t)\|
&\leq \lambda_n\|\mathcal{C}({\xb}_\perp,t)-\mathbb{S}^\top\mathcal{C}(\xb,t)\|\\
&\leq\delta\lambda_n\|\xb_\perp\|.
\end{align}
If $\delta\leq \frac{c_3}{c_4\lambda_n}$, $\dot{V}$ is negative  definite. With \eqref{eq:Ve}, 
we have
\[
\dot{V}\leq -\frac{c_3-c_4\delta\lambda_n}{c_1}V,
\]
then $\|\xb_\perp(t)\|^2=\mathcal{O}(e^{-\gamma t})$, where $\gamma=\frac{c_3-c_4\delta\lambda_n}{c_1}$. Thus the theorem holds. \hfill$\square$

\subsection{Observer-based ST Consensus Flow}
\label{sec.obser}

The proposed compressed consensus flow \eqref{eq:AC.b} is comprised of two sets of states for each agent $i$. The state $\xb_i$ denotes the estimate of consensus solution, while the states ${\xb}^i_{j,c}$ are introduced to each agent $i$ to estimate its neighboring solution state $\xb_j$, $j\in\mathrm{N}_i$. To have a better view of this, let first ignore the compressor and have ${\xb}_{i,c}={\xb}_i-\xb_{i,c}^i$ in \eqref{eq:AC.b}. Then it is clear that the ${\xb}^i_{j,c}$ acts as an observer to estimate $\xb_j$. Our proposed compression strategy is thus established by compressing the observation error ${\xb}_i-\xb_{i,c}^i$ between the solution state ${\xb}_i$ and the corresponding observer state $\xb_{i,c}^i$ of agent $i$, as message for communication with neighbors.

 \begin{mybox}{Observer-based ST Compression Consensus Flow (\cite{ZR-TAC})}

          
          {\bf Initialize}: $\mathbf{x}_i(0) \in \mathbb{R}^m$ for all $i\in\mathrm{V}$, $\alpha>0$ is a gain parameter, and  $\xb^j_{i,c}(0)=\xb^{j'}_{i,c}(0),\forall 
j,j'\in \mathrm{N}_i$, $i\in\mathrm{V}$

             \medskip
          
      {\bf Flow}: For each $i\in \mathrm{V}$ and all $t\geq 0$, the $\mathbf{x}_i(t)$ is governed by  
      \begin{equation}
\begin{aligned}\label{eq:AC.b}
\dot{{\xb}}_i &= -\alpha\sum_{j\in\mathrm{N}_i} \Lb_{ij}   {\xb}^i_{j,c}, \\
  \dot{\xb}^i_{j,c}&={\xb}_{j,c} ,\quad j\in\mathrm{N}_i\\
{\xb}_{i,c}&=\mathbf{C}({\xb}_i-\xb_{i,c}^i,t),
\end{aligned}
\end{equation}
\end{mybox}

\begin{theorem}\label{thm-AC.b}
 For the flow \eqref{eq:AC.b} with an {ST compressor} $\mathbf{C}$,  there exists $\alpha^\ast=\mathrm{min}\{\frac{2c_3}{9\lambda_nc_4\sqrt{n}},\frac{2c_3}{3\lambda_n}\}$ such that for all $\alpha\leq \alpha^\ast$, there holds
$
\|\xb_i(t) - {\xb}^\ast\|^2 = \mathcal{O}(e^{-\gamma t})\,,
$ 
for some $\gamma=\mathrm{min}\{\frac{
\alpha\lambda_2}{2},\frac{ c_3}{3c_1}\}$.  
\end{theorem}
\noindent{\it Proof}. From the  flow \eqref{eq:AC.b} and its initial condition, we can obtain that for every 
$i\in \mathrm{V}$, $\xb^i_{j,c}(0)=\xb^{j'}_{i,c}(0),\forall 
j,j'\in \mathrm{V}$, i.e. the stored value of $\xb_i$ is same in every node. Thus the stored value of each node can be written as $\xb_c:=[\xb_{1,c}^\top,...,\xb_{n,c}^\top]^\top$. Then  \eqref{eq:AC.b} can be written in a tight form as
\begin{equation}\label{eq:AC.b.1}
 \begin{aligned}
    \dot{\xb}&=-\alpha\mathcal{L} \xb_c,
    \\\dot{\xb}_c&=\mathcal{C}(\xb-\xb_c, t),
    \end{aligned}
\end{equation}
where $\mathcal{C}(\xb-\xb_c,t):=[\mathbf{C}^\top(\xb_{1}-\xb_{1,c}, t)...\mathbf{C}^\top(\xb_{n}-\xb_{n,c}, t)]^\top.$

Similarly, we decompose $\xb$  by defining $\xb_\perp:=\mathbb{S}^\top\xb$ and $\xb_\parallel:=\mathbb{I}^\top\xb$, still $\dot{\xb}_\parallel=\mathbf{0}_d $ and we will prove the convergence of $\xb_\perp$. By \eqref{eq:AC.b.1}, we have 
\begin{equation}\label{eq:AC.b.2}
 \begin{aligned}
    \dot{\xb}_\perp&=-\alpha\mathbb{S}^\top\mathcal{L} \xb_c,
    \\\dot{\xb}_c&=\mathcal{C}(\xb-\xb_c, t).
 \end{aligned}
\end{equation}
We choose $V_1(\xb_\perp):=\frac{1}{2}\|\xb_\perp\|^2$, then we have
\begin{equation}\label{eq:AC.b.V1}
    \begin{aligned}
    \dot{V}_1\leq \frac{\alpha}{2}(-\lambda_2\|\xb_\perp\|^2+\lambda_n\|\xb-\xb_c\|^2).
    \end{aligned}
\end{equation}
As $\dot{\xb}_e=-\mathbf{C}(\xb_e,t)$ is exponentially convergent at the zero equilibrium, where $\xb_e\in\mathbb{R}^m$, then there exists a Lyapunov function $V_e(\xb_e,t):\mathbb{R}^{m}\times\mathbb{R}_+\rightarrow\mathbb{R}$ which satisfies 
\begin{equation}
 \begin{aligned}\label{eq:AC.b.Ve}
c_1\|\xb_e\|^2 &\leq V_{e}(\xb_e,t)\leq c_2\|\xb_e\|^2,\\
\frac{\partial V_{e}}{\partial t} - \frac{\partial V_{e}}{\partial \xb_e} \mathbf{C}(\xb_e,t)  &\leq -c_3\|\xb_e\|^2,\\
\|\frac{\partial V_{e}}{\partial \xb_e}\|&\leq c_4 \|\xb_e\|,
 \end{aligned}
\end{equation}
for some $c_1,c_2,c_3,c_4>0$.

We choose $V_2(\xb-\xb_c,t):=\sum_{i=1}^n V_e(\xb_i-\xb_{i,c}, t)$, then we have
\begin{equation}\label{eq:AC.b.V2}
 \begin{aligned}
    \dot{V}_2&\leq -c_3\|\xb-\xb_c\|^2+\frac{\alpha}{2}\lambda_nc_4\sqrt{n} \|\xb-\xb_c\|^2 + \frac{\alpha}{2} c_4\sqrt{n} \|\xb_c\|_L^2
    \\
    &\leq -(c_3-\frac{3\alpha}{2}\lambda_nc_4)\|\xb-\xb_c\|^2+\alpha \lambda_n c_4\sqrt{n}\|\xb_\perp\|^2,
 \end{aligned}
\end{equation}
where the first inequality is obtained by \eqref{eq:AC.b.Ve} and the second inequality is obtained by the fact
\[
\begin{aligned}
\|\xb_c\|_L^2\leq2\lambda_n\|\xb-\xb_c\|^2 + 2\lambda_n\|\xb_\perp\|^2.
\end{aligned}
\]
Define the Lypanuov function of \eqref{eq:AC.b.2} $V:=\chi_0V_1+V_2$ with $\chi_0=\frac{4\lambda_nc_4\sqrt{n}}{\lambda_2}$. If we let $\alpha\leq\mathrm{min}\{\frac{2c_3}{9\lambda_nc_4\sqrt{n}},\frac{2c_3}{3\lambda_n}\}$ then with \eqref{eq:AC.b.V1} and \eqref{eq:AC.b.V2}, we have
\begin{equation}\label{eq:AC.b.V}
\begin{aligned}
\dot{V}\leq -\frac{\alpha}{4}\chi_0\lambda_2\|\xb_\perp\|^2-\frac{c_3}{3}\|\xb-\xb_c\|^2.
\end{aligned}
\end{equation}
With \eqref{eq:AC.b.Ve}, we have
\[
V\geq \frac{\chi_0}{2}\|\xb_\perp\|^2+c_1\|\xb-\xb_c\|^2,
\]
then  $\|\xb_\perp(t)\|^2=\mathcal{O}(e^{-\gamma t})$, where $\gamma=\mathrm{min}\{\frac{
\alpha\lambda_2}{2},\frac{ c_3}{3c_1}\}$. The theorem has been proven. \hfill$\square$

\subsection{SST Compressed Primal-Dual Flows}

An SST Compressor can be applied to a distributed primal-dual flow to reduce the communication complexity for any fixed time in distributed optimization. 

 \begin{mybox}{SST Compressed Primal-Dual Flow (\cite{ZR-CDC})}

          
          {\bf Initialize}: $\mathbf{x}_i(0),\mathbf{v}_i(0) \in \mathbb{R}^m$ for all $i\in\mathrm{V}$, $\sum_{i=1}^n \mathbf{v}_i(0)=\mathbf{0}_m$, $\beta,\eta>0$ are gain parameters

             \medskip
          
      {\bf Flow}: For each $i\in \mathrm{V}$ and all $t\geq 0$, the $\mathbf{x}_i(t),\mathbf{v}_i(t)$ is governed by   
\begin{equation}
\label{eq:CPD.a}
 \begin{aligned}
\dot{\xb}_i&=-\sum^{n}_{j=1}\Lb_{ij} \mathbf{C}(\xb_j,t)-\beta \vb_i-\eta \nabla f_i(\xb_i), \\
\dot{\vb}_i&={\beta\sum^{n}_{j=1}\Lb_{ij}\mathbf{C}(\xb_j,t)},
 \end{aligned}
\end{equation}
\end{mybox}

\begin{theorem}\label{thm-CPD.a}
Let Assumptions \ref{six.ass} hold. Suppose    $f=\sum_{i=1}^n f_i(\cdot)$ is $\mu$-strongly convex and $f_i$ is Lipschitz continuous for each $i\in\mathrm{V }$.  Let $\mathbf{C}$ be an SST compressor. Then there exist some $\beta,\eta>0$ such that the flow \eqref{eq:CPD.a} converges to the optimal solution $$
s^\ast=\arg\min_\mathbf{x} f(\mathbf{x})
$$ at an exponential rate. 
\end{theorem}
\noindent{\it Proof}. The flow \eqref{eq:CPD.a} can be written in a tight form as 
\begin{equation}
 \label{eq:CPD.a.1}
  \begin{aligned}
\dot{\xb}&= -\mathcal{L}{\xb_c}-\beta \vb-\eta \mathbf{F}(\xb), \\
\dot{\vb}&={\beta \mathcal{L}\xb_c},\\
\xb_c&= \mathcal{C}(\xb,t),\\
 \end{aligned}
\end{equation}
where $\vb:=[\vb_{1}^\top,...\vb_{n}^\top]^\top
$ and $\mathbf{F}(\xb):=[\nabla f_1^\top(\xb_{1})...\nabla f_n^\top(\xb_{n})]^\top
$.

As $f(x)$ is strongly convex, there exists a unique $s^\ast\in\mathbb{R}^m$ that $\nabla f(s^\ast)=\mathbf{0}_m$, i.e. $\mathbb{I}^\top \mathbf{F}(\mathbf{s})=\mathbf{0}_d$, where $\mathbf{s}:=\sqrt{n}\mathbb{I} s^\ast$. It can be noticed that $\xb^\ast=\mathbf{s}$, and  $\vb^\ast=-\frac{\eta \mathbf{F}(\xb^\ast)}{\beta}$ is the equilibrium point of system \eqref{eq:CPD.a.1}. 
We introduce the state error by defining $\overline{\xb}:=\xb-\mathbf{s}$, $\overline{\vb}:=\vb-\vb^\ast$
.

Taking the time derivative of the state errors along \eqref{eq:CPD.a.1} yields 
\begin{equation}
 \label{eq:CPD.a.2}
  \begin{aligned}
\dot{\xl}&=-\mathcal{L}\xb_c-\beta \vl-\eta \Fl(\xl), \\
\dot{\vl}&=\beta \mathcal{L}\xb_c,\\
\xb_c&=\mathcal{C}(\xb,t),
 \end{aligned}
\end{equation}
where $\Fl(\xl):=\mathbf{F}(\xl+\mathbf{s})-\mathbf{F}(\mathbf{s})$.

We decompose $\xl$ and $\vl$ by defining $\xchc:=\mathbb{S}^\top\xl$, $\xpic:=\mathbb{I}^\top\xl$, $\vchc:=\mathbb{S}^\top\vl$ and  $\vpic:=\mathbb{I}^\top\vl$.

It can be noticed that the convergence of $\xl$ and $\vl$ can be shown as if $\xpic$, $\xchc$, $\vchc$ and $\vchc$ converge to the zero equilibrium by \eqref{eq:HK}. By the initial condition we know that $\mathbb{I}^\top\vb(0)=\mathbf{0}_{m}$. With system \eqref{eq:CPD.a.1} and \eqref{eq:HL}, we conclude that $\mathbb{I}^\top\vb(t)=\mathbf{0}_{m}$, then 
\begin{equation}
\label{eq:Hv}
    \begin{aligned}
\vpic(t)=\mathbb{I}^\top\vl(t)=\mathbb{I}^\top(\vb(t)-\frac{\eta\mathbf{F}(\mathbf{s})}{\beta})=\mathbf{0}_{d}.
    \end{aligned}
\end{equation}
By \eqref{eq:HL} and \eqref{eq:Hv},
the system \eqref{eq:CPD.a.2} becomes 
\begin{equation}
 \label{eq:CPD.a.3}
  \begin{aligned}
\mathbf{\dot{\overline{x}}}_{\perp}&=-\mathbb{S}^\top \mathcal{L} \xb_c-\beta \vchc -\eta\mathbb{S}^\top \Fl(\xl),\\
\mathbf{\dot{\overline{x}}}_{\parallel}&=-\eta\mathbb{I}^\top\Fl(\xl),\\
\mathbf{\dot{\tilde{v}}}_{\perp}&=\beta\mathbb{S}^\top \mathcal{L} \xb_c,\\
\xb_c&=\mathcal{C} (\xb,t)-\mathcal{C}(\mathbb{I}\xpic+\mathbf{s},t),
 \end{aligned}
\end{equation}
where the fact $\mathcal{L}\mathcal{C}(\mathbb{I}\xl+\mathbf{s},t)=\mathbf{0}_{nd}$ is used.



Let $\zb:=\frac{1}{\beta}\vchc+\xchc$.
The system  \eqref{eq:CPD.a.3} then becomes
\begin{equation}
\label{eq:CPD.a.4}
 \begin{aligned}
\mathbf{\dot{\overline{x}}}_{\perp}&=-\mathbb{S}^\top \mathcal{L} \xb_c+\beta^2\xchc-\beta^2 \zb -\eta\mathbb{S}^\top \Fl(\xl),\\
\mathbf{\dot{\overline{x}}}_{\parallel}&=-\eta\mathbb{I}^\top\Fl(\xl),\\
    \dot{\zb}&=-\beta^2 \zb +\beta^2\xchc- \eta\mathbb{S}^\top \Fl(\xl),\\
    \xb_c&=\mathcal{C} (\xb,t)-\mathcal{C}(\mathbb{I}\xpic+\mathbf{s},t) .
 \end{aligned}
\end{equation}
It can be noticed that the exponential stability of the system $\eqref{eq:CPD.a.3}$ and the system $\eqref{eq:CPD.a.4}$ are equal.

Define $V_{1}(\xchc,\zb)=\frac{1}{2}(\|\xchc\|^2+\|\zb\|^2)$. Then   we have
\begin{equation}
    \label{eq:CPD.a.V1}
 \begin{aligned}
\dot{V}_{1} &\leq 
-\xchc^\top\mathbb{S}\mathcal{L}\xb_c
-\beta^2 \|\zb\|^2
+\beta^2 \|\xchc\|^2
 \\
&\qquad -\eta \zb^\top\mathbb{S}^\top \Fl(\xl)-\eta\xch^\top\mathbb{S}^\top\Fl(\xl)]\\
&\leq L_c\lambda_n\|\xchc\|^2-(\beta^2-\frac{\eta}{2}) \|\zb\|^2 \\
&\qquad +(\beta^2+\frac{\eta}{2}+{\eta}L_f^2) \|\xchc\|^2
+\eta L_f^2\|\xpic\|^2
 \end{aligned}
\end{equation}
where the second inequality is obtained by the fact
 \begin{align*}
\|\xb_c\|&=\|\mathcal{C} (\xb,t)-\mathcal{C}(\mathbb{I}\xpic+\mathbf{s},t)\|\\
&\leq L_c\|\xb-\mathbb{I}\xpic-\mathbf{s}\|\\
&\leq L_c\|\xchc\|
 \end{align*}
from property of $\mathbf{C}$ and
\begin{equation}
    \label{eq:Fl}
    \begin{aligned}
    \|\Fl(\xl)\|^2\leq L^2_f(\|\xchc\|^2+\|\xpic\|^2).
    \end{aligned}
\end{equation}
Define $V_2(\xchc,t):=V_e(\xchc,t)$, where $V_e$ is defined in \eqref{eq:Ve}. We can obtain
\begin{equation}
\label{eq:CPD.a.V2}
 \begin{aligned}
\dot{V}_2&=\frac{\partial V}{\partial t} - \frac{\partial V}{\partial \xchc} \Lambda \mathcal{C}(\xchc,t)+\frac{\partial V}{\partial \xchc}[\Lambda \mathcal{C}(\xchc,t)\\
&\qquad -\mathbb{S}^\top\mathcal{L}\mathbf{\mathcal{C}}(\xb,t)] +\frac{\partial V_2}{\partial \xb_\perp}(\beta^2\xchc-\beta^2 \zb -\eta\mathbb{S}^\top \Fl(\xl))\\
&\leq -(c'_3-c_4\beta^2-c_4\beta^2/r-c_4\eta/r-c_4\eta L_f^2r)\|\xchc\|^2\\
&\qquad +c_4\beta^2r\|\zb\|^2+c_{4}\eta rL_f^2\|\xpic\|^2,
 \end{aligned}
\end{equation}
where we let $\delta\leq\frac{c_3}{c_4\lambda_n}$ and then $c'_3:=c_3-c_4\delta\lambda_n>0$, and the last inequality is obtained by \eqref{eq:AC.a.V} with the fact $\mathbb{S}^\top\xb=\mathbb{S}^\top\xl=\xchc$, \eqref{eq:Fl} and Young's Inequality, with $r>0$ being a parameter to be determined later.

Define $V_{3}(\xpic):=\frac{1}{2}\|\xpic\|^2$. As $f(x)$ is $\mu$-strongly convex, we have 
\begin{equation}
    \label{eq:CPD.a.V3}
 \begin{aligned}
    \dot {V}_{3}
    &= -\eta \xpi^\top\mathbb{I}^\top \Fl(\xl)\\
    &=-\eta\xpic^\top\mathbb{I}^\top[\mathbf{F}(\xl+\mathbf{s})-\mathbf{F}(\mathbb{S}\xchc+\mathbf{s})\\
    &+\mathbf{F}(\mathbb{S}\xchc+\mathbf{s})-\mathbf{F}(\mathbf{s})]\\&\leq -\frac{\eta\mu_n}{2} \|\xpic\|^2+\frac{\eta}{2\mu_n}L_f^2 \|\xchc\|^2,
 \end{aligned}
\end{equation}
where the last inequality is obtained by  property i). and ii). of $f(x)$ with $\mu_n:=\frac{\mu}{n}$.

We introduce some positive parameters that are independent of $\beta$, $r$ and $\eta$:
\[
\begin{aligned}
&&\chi_0=2L_c\lambda_n/c'_3,\quad
\chi_1=\frac{4L_f^2}{\mu_n}+\frac{4\chi_0c_4L_f^2}{\mu_n},\\
&&\xi_1=\frac{3}{2}+L_f^2+\chi_0(c_4+c_4L_f^2)+\chi_1\frac{L_f^2}{2\mu_n},\\
&&\xi_2=2\chi_0c_4,\quad
\xi_3=\chi_0c_4,\quad
\xi_4=\frac{1}{2}.
\end{aligned}
\]
We define the Lyapunov functions of system \eqref{eq:CPD.a.4} as $ V: = V_{1}+\chi_0V_{2}+\chi_1V_{3}$.  It is easy to prove that $V$ is positive definite satisfying 
\begin{equation}
\begin{aligned}\label{eq:CPD.a.Vp}
V\geq (\frac{1}{2}+\chi_0c_1)\|\xchc\|^2+\frac{1}{2}\|\zb\|^2+ \frac{\chi_1}{2}\|\xpic\|^2.
\end{aligned}
\end{equation}

By \eqref{eq:CPD.a.V1}, \eqref{eq:CPD.a.V2},   \eqref{eq:CPD.a.V3},
we know $\dot{V}$ is negative when we choose $r=\mathrm{min}\{\frac{1}{4\xi_3},1\}$, $\beta^2\leq \mathrm{min}\{\frac{\chi_0c'_{3}}{8\xi_1}, \frac{\chi_0c'_{3}r}{8\xi_2}\}$, $\eta\leq \mathrm{min}\{\beta^2,\frac{\beta^2}{4\xi_4}\}$. With  \eqref{eq:CPD.a.Vp}, we have
\[
\dot{V}\leq -\gamma V,\quad \gamma = \mathrm{min}\{\frac{\chi_0c'_3}{2(1+2\chi_0c_1)},\beta^2,\eta\frac{\mu_n}{2}\}.
\]
With the definition of $V$, we have $\|\xl(t)\|^2=\mathcal{O}(e^{-\gamma t})$. With $\xl=\xb-\mathbf{s}$ before, we know that $\xb_i(t)$ in the flow \eqref{eq:CPD.a} converges exponentially to the optimal solution $s^\ast$  with the SST compressor.

\subsection{Observer-based ST Compression Primal-Dual Flow}

We finally apply the ST compressor to the primal-dual flow where an observer-based structure is exploited for distributed optimization.  

 \begin{mybox}{Observer-based ST Compressed Primal-Dual Flow (\cite{ZR-TAC})}

          
          {\bf Initialize}: $\mathbf{x}_i(0),\mathbf{v}_i(0) \in \mathbb{R}^m$ for all $i\in\mathrm{V}$, $\sum_{i=1}^n \mathbf{v}_i(0)=\mathbf{0}_m$, $\alpha,\beta,\eta>0$ are gain parameters, and  $\xb^j_{i,c}(0)=\xb^{j'}_{i,c}(0),\forall 
j,j'\in \mathrm{N}_i$, $i\in\mathrm{V}$

             \medskip
          
      {\bf Flow}: For each $i\in \mathrm{V}$ and all $t\geq 0$, the $\mathbf{x}_i(t)$ are governed by   
\begin{equation}
 \label{eq:CPD.b}
  \begin{aligned}
\dot{\xb}_i&=-\alpha\sum^{n}_{j=1}\Lb_{ij} \xb^i_{j,c}-\beta \vb_i-\eta \nabla f_i(\xb_i), \\
\dot{\vb}_i&={\beta\sum^{n}_{j=1}\Lb_{ij}\xb^i_{j,c}},\\
  \dot{\xb}^i_{j,c}&= {\xb}_{j,c} ,\quad j\in\mathrm{N}_i\\
{\xb}_{i,c}&=\mathbf{C}({\xb}_i-\xb_{i,c}^i,t).
 \end{aligned}
\end{equation}
\end{mybox}

\begin{theorem}\label{thm-CPD.b}
 Suppose $f=\sum_{i=1}^n f_i(\cdot)$ is $\mu$-strongly convex and $f_i$ is Lipschitz continuous for each $i\in\mathrm{V }$.   Let $\mathbf{C}$ be an ST compressor. Then there exist $\alpha,\beta,\eta>0$ such that the flow \eqref{eq:CPD.b} converges to  the optimal solution $$
s^\ast=\arg\min_\mathbf{x} f(\mathbf{x})
$$ at an exponential rate.  
\end{theorem}
\noindent{\it Proof}. The flow \eqref{eq:CPD.b} satisfies that for every 
$i\in \mathrm{V}$, $\xb^j_{i,c}(0)=\xb^{j'}_{i,c}(0),\forall 
j,j'\in \mathrm{V}$. Then the flow \eqref{eq:CPD.b} can be written as 
\begin{equation}\label{eq:CPD.b.1}
 \begin{aligned}
    \dot{\xb}&= -\alpha\mathcal{L}{\xb_c}-\beta \vb-\eta \mathbf{F}(\xb), \\
\dot{\vb}&={\beta \mathcal{L}\xb_c},\\\dot{\xb}_c&=\mathcal{C}(\xb-\xb_c,t).
 \end{aligned}
\end{equation}
We carry out a similar analysis process as in consensus flow with $\zb:=\frac{\alpha}{\beta}\vchc+\xchc$, and the system \eqref{eq:CPD.b.1} becomes
\begin{equation}
\label{eq:CPD.b.2}
 \begin{aligned}
\mathbf{\dot{\tilde{x}}}_{\perp}&=-\alpha\mathbb{S}^\top \mathcal{L} \xhl+\beta^2_\alpha\xchc-\beta^2_\alpha \zb -\eta\mathbb{S}^\top \Fl(\xl),\\
\mathbf{\dot{\tilde{x}}}_{\parallel}&=-\eta\mathbb{I}^\top\Fl(\xl),\\
    \dot{\zb}&=-\beta^2_\alpha \zb +\beta^2_\alpha\xchc- \eta\mathbb{S}^\top \Fl(\xl),\\
    \dot{\tilde{\xb}}_c&=\mathcal{C}(\xl-\xhl,t), 
    \end{aligned}
\end{equation}
where $\xhl:=\xb_c-\mathbf{s}$ and $\beta^2_\alpha:=\beta^2/\alpha$.

Defining $V_{1}(\xchc,\zb)=\frac{1}{2}(\|\xchc\|^2+\|\zb\|^2)$, we have
\begin{equation}
    \label{eq:CPD.b.V1}
 \begin{aligned}
\dot{V}_{1} &\leq
-\alpha\xchc^\top\mathbb{S}\mathcal{L}\xhl
-\beta^2_\alpha \|\zb\|^2
+\beta^2_\alpha \|\xchc\|^2
 \\
&\qquad -\eta \zb^\top\mathbb{S}^\top \Fl(\xl)-\eta\xch^\top\mathbb{S}^\top\Fl(\xl)]\\
&\leq -\frac{\alpha\lambda_2}{2}\|\xchc\|^2-(\beta^2_\alpha-\frac{\eta}{2}) \|\zb\|^2 \\
&\qquad +(\beta^2_\alpha+\frac{\eta}{2}+{\eta}L_f^2) \|\xchc\|^2
+\eta L_f^2\|\xpic\|^2  +\frac{\alpha\lambda_n}{2}\|\xl-\xhl\|^2
 \end{aligned}
\end{equation}
where the second inequality is obtained by the fact
\begin{align*}
    -\xchc^\top\mathbb{S}^\top\mathcal{L} \xhl&\leq -\frac{1}{2}\lambda_2
    (\|\xchc\|^2)+\frac{1}{2}\lambda_n(\|\xl-\xhl\|^2).
\end{align*}
For $V_2(\xl-\xhl,t)$, defined in Section \ref{sec.obser} and satisfying \eqref{eq:AC.b.Ve}, then
we have
\begin{equation}
    \label{eq:CPD.b.V2}
\begin{aligned}
    \dot{V}_{2}
    &\leq-c_3\|\xl-\xhl\|^2\\
    &\qquad + c_4\sqrt{n}\|\xl-\xhl\|\|\alpha \mathcal{L}\xhl+\beta^2_\alpha \mathbb{S}\zb_{k}-\beta_\alpha^2\mathbb{S}\xchc+\eta \Fl(\xl)\|
    \\
    &\leq-[ c_3- c_4\sqrt{n}\big( \frac{ \alpha}{r}+\frac{2
 \beta_\alpha^2}{r}+\frac{\eta}{r}+2 \alpha r\lambda_n^2 \big)]\|\xl-\xhl\|^2 \\
& \qquad +c_4\sqrt{n} \beta^2_\alpha r\|\zb\|^2+(2c_4\sqrt{n} \alpha r\lambda_n^2+c_4\beta^2_\alpha r)\|\xchc\|^2\\
&\qquad +c_4\sqrt{n} \eta rL_f^2\|\xchc\|^2+c_4\sqrt{n} \eta rL_f^2\|\xpic\|^2,
\end{aligned}
\end{equation}
where the first inequality is obtained by $\vl=\mathbb{S}\vchc$ and \eqref{eq:AC.b.Ve}, and the last inequality is obtained by \eqref{eq:Fl}, the fact 
\[
\begin{aligned}
\|\xb_c\|_{L^2}^2&\leq&2\lambda_n^2\|\xl-\xhl\|^2 + 2\lambda_n^2\|\xchc\|^2,
\end{aligned}
\]
and Young's Inequality, with $r>0$ being a parameter to be determined later.

Define $V_{3}(\xpic):=\frac{1}{2}\|\xpic\|^2$. The inequality \eqref{eq:CPD.a.V3} still holds. We introduce some positive parameters that are independent of $\alpha$, $\beta$, $r$ and $\eta$:
\[
\begin{aligned}
&\chi_1=\frac{4L_f^2}{\mu_n}+\frac{4c_4\sqrt{n}L_f^2}{\mu_n},\quad\xi_1=\frac{\lambda_2}{2},\\
&\xi_2=\frac{3}{2}+L_f^2+c_4\sqrt{n}+c_4\sqrt{n}L_f^2+\chi_1\frac{L_f^2}{2\mu_n},\\
&\xi_3=2c_4\sqrt{n} \lambda_n^2,\quad
\xi_4=\frac{1}{2},\quad
\xi_5=c_4\sqrt{n},\\&
\xi_6=4c_4\sqrt{n},\quad
\xi_7=\frac{\lambda_n}{2}+2c_4\sqrt{n}\lambda_n^2.
\end{aligned}
\]
We define the Lyapunov functions of system \eqref{eq:CPD.b.2} $ V: = V_{1}+V_{2}+\chi_1V_{3}$.  It then can be easily proven that $V$ is positive definite. In fact 
\begin{equation}
\begin{aligned}\label{eq:CPD.b.Vp}
V\geq \frac{1}{2}\|\xchc\|^2+\frac{1}{2}\|\zb\|^2+ \frac{\chi_1}{2}\|\xpic\|^2+c_1\|\xl-\xhl\|.
\end{aligned}
\end{equation}
By \eqref{eq:CPD.b.V1}, \eqref{eq:CPD.b.V2}, \eqref{eq:CPD.a.V3},we know $\dot{V}$ is negative when we choose $r=\mathrm{min}\{\frac{\xi_1}{4\xi_3},\frac{1}{4\xi_5},1\}$,  $\alpha\leq \mathrm{min}\{\frac{c_3r}{4\xi_6}, \frac{c_3}{4\xi_7}\}$, $\beta^2\leq \mathrm{min}\{{\alpha^2},\frac{\xi_1\alpha^2}{4\xi_2}\}$, $\eta\leq \mathrm{min}\{\beta_\alpha^2,\frac{1}{4\xi_4}\}$. With  \eqref{eq:CPD.b.Vp}, we have
\[
\dot{V}\leq -\gamma V,\quad \gamma = \mathrm{min}\{\xi_1\alpha,\beta^2_\alpha,\eta\frac{\mu_n}{2},\frac{c_3}{2c_1}\}.
\]
This imediately implies  $\|\xl(t)\|^2=\mathcal{O}(e^{-\gamma t})$. 
By recalling  $\xl=\xb-\mathbf{s}$, we thus conclude that $\xb_i(t)$ in the flow \eqref{eq:CPD.b} converges exponentially to the optimal solution $s^\ast$ with the ST compressor.

\section{Bibliographic Remarks}
Theorem \ref{prop6-1}  and Theorem \ref{thm-CPD.a} are collected from the results in \cite{ZR-CDC}. Theorem \ref{thm-sccf1} and Theorem \ref{thm-sccf2} are taken from  \cite{LW-TAC}, and Theorem \ref{thm-AC.a},  Theorem \ref{thm-AC.b}, and  Theorem \ref{thm-CPD.b} are from  \cite{ZR-TAC}. The  distributed flows with communication compressors admit new challenges in the convergence analysis. Namely, a scalarization compressor spreads the information over time, leading to time-varying dynamics for the overall algorithm; the contraction compressors induce errors and/or biases on the agent states that are shared over the communication network. The ST and SST compressors establish a unified framework for various compressors in the literature from a Lyapunov stability perspective; while the observer-based compressed flows show that by borrowing insights from classical observer theory, one can indeed construct new algorithms that overcome the errors and biases introduced by compressors in distributed algorithms. 

In the literature of optimization and machine learning, various data compressors have been proposed and adopted in large-scale optimization, particularly in training neural networks over decentralized datasets. Typical compressors include the quantizer (see, \eg, \cite{seide20141, bernstein2018signsgd}), sparsification (see, \eg, \cite{aji2017sparse,stich2018sparsified}), or their combinations with sometimes randomization techniques involved (see, \eg, \cite{jiang2018sketchml,lim20193lc,basu2019qsparse}). The Scalarization Compressed LAE Flow presented in this chapter is consistent with the extrapolation compression method, where agents  compress the extrapolation between   two local states directly.   The Observer-based ST Compressed Primal-Dual Flow is more in line with the difference compression  \cite{koloskova2019decentralized} or innovation compression  \cite{zhang2021innovation}, which agents store and update estimations of neighboring states and compress the state-difference. There have been several important efforts in establishing distributed optimization algorithms with data compressors in the literature, see e.g.,    \cite{tang2018communication},  \cite{liao2021compressed}, \cite{singh2022sparq},   \cite{Beznosikov2020Onbiased}.

\backmatter
\printbibliography
\end{document}